\documentclass[11pt]{amsart}
\usepackage[margin=1.15in]{geometry}
\usepackage{amsmath,amssymb,amsthm,mathtools,mathrsfs}
\usepackage{booktabs,array,enumitem}
\usepackage[T1]{fontenc}
\usepackage{lmodern}
\usepackage{microtype}
\usepackage[dvipsnames]{xcolor}
\usepackage[colorlinks=true,linkcolor=MidnightBlue,citecolor=OliveGreen,urlcolor=MidnightBlue]{hyperref}

\numberwithin{equation}{section}
\theoremstyle{plain}
\newtheorem{theorem}{Theorem}[section]
\newtheorem{proposition}[theorem]{Proposition}
\newtheorem{lemma}[theorem]{Lemma}
\newtheorem{corollary}[theorem]{Corollary}
\theoremstyle{definition}
\newtheorem{definition}[theorem]{Definition}
\newtheorem{example}[theorem]{Example}
\newtheorem{assumption}[theorem]{Assumption}
\newtheorem{openproblem}{Open problem}
\theoremstyle{remark}
\newtheorem{remark}[theorem]{Remark}

\newcommand{\R}{\mathbb{R}}
\newcommand{\C}{\mathbb{C}}

\newcommand{\cP}{\mathcal{P}}
\newcommand{\cS}{\mathcal{S}}
\newcommand{\cD}{\mathcal{D}}
\newcommand{\cM}{\mathcal{M}}
\newcommand{\cL}{\mathcal{L}}
\newcommand{\cH}{\mathcal{H}}
\newcommand{\cA}{\mathcal{A}}
\newcommand{\cF}{\mathcal{F}}
\newcommand{\cY}{\mathcal{Y}}
\newcommand{\cV}{\mathcal{V}}
\newcommand{\cU}{\mathcal{U}}
\newcommand{\E}{\mathbb{E}}
\newcommand{\PP}{\mathbb{P}}
\newcommand{\dd}{\,\mathrm{d}}
\newcommand{\di}{\mathrm{d}}
\newcommand{\tr}{\operatorname{tr}}
\newcommand{\Law}{\operatorname{Law}}
\newcommand{\Var}{\operatorname{Var}}
\newcommand{\Ad}{\operatorname{Ad}}
\newcommand{\ad}{\operatorname{ad}}
\newcommand{\diag}{\operatorname{diag}}
\newcommand{\sgn}{\operatorname{sgn}}
\newcommand{\conv}{\operatorname{conv}}

\newcommand{\id}{\mathrm{id}}
\newcommand{\Id}{\mathrm{Id}}
\newcommand{\T}{\top}
\newcommand{\hatt}[1]{\widehat{#1}}
\newcommand{\fd}[2]{\frac{\delta #1}{\delta #2}}
\newcommand{\ip}[2]{\langle #1,#2\rangle}
\newcommand{\nrm}[1]{\lVert #1\rVert}
\newcommand{\ket}[1]{|#1\rangle}
\newcommand{\bra}[1]{\langle #1|}
\newcommand{\proj}[1]{|#1\rangle\langle #1|}
\newcommand{\Xt}{\widetilde{X}}

\begin{document}

\title[Hamilton--Jacobi theory in commutative and non-commutative spaces]{Hamilton--Jacobi theory in commutative\\ and non-commutative spaces}
\author{Sivaguru S. Sritharan}
\address{Go.AI, Inc.\\ Phone: 831-333-6595}
\email{provostsritharan@gmail.com}
\date{November 2026}

\begin{abstract}
The Hamilton--Jacobi equation began in geometrical optics, became the central equation of analytical mechanics, guided the discovery of wave mechanics, and reappeared in the 1950s as the Bellman equation of optimal control. We recount this history and then follow the equation to the state spaces on which measurement and control of physical systems take place: Lie groups, separable Hilbert spaces, spaces of probability and finite measures, and state spaces of $C^*$-algebras. By the Gelfand--Naimark theorem, the last two are the commutative and the non-commutative instances of one object, the state space of an algebra of observables; the information state of a partially observed system takes values there.

All settings are handled by one abstract verification theorem for controlled information-state systems, stated in terms of what we call Dynkin pairs. It is a stochastic, infinite-dimensional form of Carath\'eodory's sufficiency argument in the calculus of variations. In each setting the remaining work is to identify the information state, its generator and the appropriate derivative. Examples worked out in full include minimum-energy attitude steering on $SO(3)$, where the value function is explicit and is a viscosity solution across the cut locus; a closed-form linear--quadratic mean-field problem; partially observed control through the Zakai and Kushner--Stratonovich equations; and quantum feedback control. We show that the Wonham filter is the restriction of the Belavkin filter to a commutative subalgebra, and that flat derivatives on $\cP(X)$ correspond to observable-valued costates on $\cS(C(X))$. Open problems are listed at the end.
\end{abstract}

\maketitle
\setcounter{tocdepth}{1}
\tableofcontents

\section{Introduction}

\subsection{One equation for a whole family of motions}
In 1834 William Rowan Hamilton announced that the dynamics of a conservative mechanical system is encoded in a single function of the initial and final configurations, and three years later Carl Gustav Jacob Jacobi showed that it suffices for that function to satisfy one first-order partial differential equation,
\begin{equation}\label{eq:HJ}
\partial_t S(t,q) + H\bigl(q,\nabla_q S(t,q),t\bigr) = 0 .
\end{equation}
The point of \eqref{eq:HJ} is that the integration of a family of trajectories is replaced by the solution of one scalar equation on configuration space: the trajectories are recovered as the characteristics of the equation, and the momenta as the gradient of its solution. The equation was conceived in optics (Hamilton's characteristic function of a system of rays, 1828), formulated for mechanics (1834--1837), supplied the sufficiency theory of the calculus of variations (Weierstrass, Hilbert, Carath\'eodory), guided Schr\"odinger to wave mechanics (1926), and became, in Bellman's hands, the equation of dynamic programming: for the value function $V(t,x)=\inf_u\{\int_t^T \ell(x_s,u_s)\dd s+\Phi(x_T)\}$ of the control system $\dot x=f(x,u)$,
\begin{equation}\label{eq:Bellman}
-\partial_t V(t,x) = \inf_{u\in U}\bigl\{\ell(x,u)+\nabla V(t,x)\cdot f(x,u)\bigr\},\qquad V(T,\cdot)=\Phi ,
\end{equation}
and the optimal control is a feedback read off from the derivative of $V$. When $\dot x=u$ and $\ell=L$ is a Lagrangian with Legendre transform $H(x,p)=\sup_v\{p\cdot v-L(x,v)\}$, one has $\inf_u\{L(x,u)+p\cdot u\}=-H(x,-p)$, so that $S:=-V$ satisfies \eqref{eq:HJ}: the Bellman equation is the Hamilton--Jacobi equation, with the principal function of mechanics reinterpreted as (minus) a cost-to-go. With noise a second-order term $\frac12\tr(a\nabla^2V)$ appears, and smooth solutions break down at caustics (Jacobi's conjugate points), where the correct weak notion is that of viscosity solutions (Crandall--Lions, 1983).

\subsection{Changing the state space}
In this paper we keep Jacobi's idea and change the space on which it is formulated. Measurement and control of physical systems lead to four classes of state spaces:
\begin{enumerate}[label=(\Roman*),leftmargin=3em]
\item Lie groups $G$: rigid bodies, vehicles and swarms ($SO(3)$, $SE(3)$, $SE(3)^N$), and closed quantum systems ($U(N)$) \cite{Brockett72,JurdjevicSussmann,Jurdjevic,AgrachevSachkov};
\item Hilbert spaces $H$: stochastic partial differential equations such as the Navier--Stokes equations, and the Zakai equation of nonlinear filtering \cite{DaPratoZabczyk,FabbriGozziSwiech,Sritharan91,Sritharan98};
\item spaces of measures $\cP(X)$ and $\cM_+(E)$: laws of controlled diffusions and McKean--Vlasov systems, conditional laws (nonlinear filters), and superprocesses \cite{LionsCdF,CarmonaDelarue,CDLL,Dawson};
\item state spaces of $C^*$-algebras $\cS(\cA)$: open and continuously monitored quantum systems \cite{GKS,Lindblad,Belavkin92,BvHJ}.
\end{enumerate}
The title refers to a distinction that organises these four cases. By the Gelfand--Naimark theorem \cite{GelfandNaimark}, a compact Hausdorff space $X$ is determined by the commutative $C^*$-algebra $C(X)$, and by the Riesz--Markov theorem the state space of $C(X)$ is the space $\cP(X)$ of Radon probability measures (Proposition~\ref{prop:commstates}). We call a space \emph{commutative} if its algebra of observables is commutative: configuration manifolds and Lie groups (including non-abelian ones), Hilbert spaces, and spaces of measures over them. A \emph{non-commutative} space is the state space $\cS(\cA)$ of a non-commutative algebra, the setting of quantum mechanics. Probability theory and quantum theory are the commutative and non-commutative instances of the same formalism, and their filters, the Kushner--Stratonovich (or Wonham) filter and the Belavkin filter, are related by restriction to a commutative subalgebra (Proposition~\ref{prop:wonham}).

In each case the controller does not observe the physical state. It observes a measurement record, conditions on it, and acts on the resulting \emph{information state}. The information state is itself a Markov process, and dynamic programming is carried out on its state space. Table~\ref{tab:settings} summarises the four settings.

\begin{table}[ht]
\centering\small
\begin{tabular}{@{}llll@{}}
\toprule
Section & State space & Information state & Costate (derivative of $V$)\\
\midrule
\ref{sec:lie} & Lie group $G$ & $g_t$, or $\pi_t\in\cP(G)$ & $\di V(g)\in T^*_gG\cong\mathfrak g^*$\\
\ref{sec:hilbert} & Hilbert space $H$ & $X_t\in H$; unnormalised filter $\rho_t$ & $DV(x)\in H$\\
\ref{sec:measures} & $\cP_2(\R^d)$, $\cP(X)$, $\cM_+(E)$ & $\mu_t$, $\pi_t$, $Z_t$ & $\fd V\mu(\mu,\cdot)$, $\partial_\mu V(\mu)(\cdot)$\\
\ref{sec:cstar} & $\cS(\cA)$, $\cD_N$ & $\omega_t$, $\rho_t$ & $D_\omega V\in\cA_{\mathrm{sa}}$\\
\bottomrule
\end{tabular}
\caption{The four settings. The last column shows the form taken by the costate of Hamiltonian mechanics in each geometry.}
\label{tab:settings}
\end{table}

\subsection{Contributions}
Each setting is reduced to a single abstract verification theorem (Theorem~\ref{thm:abstract}) by establishing the corresponding Dynkin formula. The theorem is a direct descendant of Carath\'eodory's sufficiency argument (Proposition~\ref{prop:caratheodory}); Section~\ref{sec:history} explains how it arose. Within this framework we prove the following.
\begin{itemize}[leftmargin=1.5em]
\item \emph{Classical theory} (Section~\ref{sec:history}): Jacobi's theorem on complete integrals, Carath\'eodory's sufficiency lemma, the Madelung--WKB decomposition linking the Schr\"odinger equation to \eqref{eq:HJ}, and the logarithmic transformation of Hopf, Cole and Fleming linking linear parabolic equations to \eqref{eq:Bellman}.
\item \emph{Generalities} (Section~\ref{sec:abstract}): the abstract verification theorem and feedback synthesis; the costate identity $p_s=\nabla V(s,x^*_s)$; a lemma showing that the minimum of two classical solutions of a convex first-order Hamilton--Jacobi equation is a viscosity solution; and an explicit example of non-uniqueness of almost-everywhere solutions.
\item \emph{Lie groups} (Section~\ref{sec:lie}): generators of Stratonovich equations on matrix groups; a verification theorem on compact groups with quadratic-cost feedback; minimum-energy attitude steering on $SO(3)$ (explicit value function, optimal feedback, viscosity property on the cut locus; Theorem~\ref{thm:attitude}); and autonomy of invariant errors.
\item \emph{Hilbert spaces} (Section~\ref{sec:hilbert}): Ladyzhenskaya's inequality and a local monotonicity estimate with explicit constant $27/(64\nu^3)$; positive homogeneity and concavity of the value function of the separated Zakai problem.
\item \emph{Measures} (Section~\ref{sec:measures}): convexity of $W_2^2$ under mixtures; the identity relating flat and Lions derivatives; a verification theorem for mean-field control; a closed-form solution of a linear--quadratic mean-field problem, valid for all open-loop controls; the Kushner--Stratonovich equation from the Zakai equation, an It\^o formula for cylindrical functionals of the filter and a verification theorem for partially observed control.
\item \emph{Non-commutative state spaces} (Section~\ref{sec:cstar}): $\cS(C(X))=\cP(X)$; the Bloch ball; uniqueness of the conditional expectation onto the diagonal of $M_n$ and its state-preservation criterion; normalisation of the linear Belavkin--Zakai equation; quantum state reduction under continuous non-demolition measurement; and a verification theorem for quantum feedback control.
\item \emph{Commutative reductions} (Section~\ref{sec:reductions}): the Wonham filter is the Belavkin filter restricted to a commutative subalgebra, and flat derivatives on $\cP(X)$ are observable-valued costates on $\cS(C(X))$.
\end{itemize}
Several of these statements are known in some form. In that case the source is indicated, and a proof is given in the form used here.

\subsection{Conventions}
A statement whose heading carries a citation and which is not followed by a proof is quoted from the literature. All other statements are proved in the paper; where a heading carries a citation and a proof follows, the proof is included to keep the argument self-contained. Formal computations are not stated as propositions: whenever a Hamilton--Jacobi--Bellman equation is derived, it appears in a verification theorem with explicit regularity hypotheses. Open problems are collected in Section~\ref{sec:open}.

Throughout, $T>0$ is a finite horizon, $(\Omega,\cF,(\cF_t)_{t\in[0,T]},\PP)$ is a filtered probability space satisfying the usual conditions, and Brownian motions are $(\cF_t)$-Brownian motions. For a metric space $M$, $C_b(M)$ denotes the bounded continuous functions on $M$. For a matrix $a$, $a^\T$ is its transpose, and $[A,B]=AB-BA$, $\{A,B\}=AB+BA$.

\subsection{Organisation}
Section~\ref{sec:history} is a historical introduction to Hamilton--Jacobi theory, from Fermat's principle to quantum feedback control, written to motivate the mathematical choices made later; it contains the four classical results listed above. Section~\ref{sec:abstract} contains the abstract verification theorem and the viscosity-solution lemmas. Sections~\ref{sec:lie}--\ref{sec:cstar} treat the four classes of state spaces, Section~\ref{sec:reductions} establishes the commutative reductions, and Section~\ref{sec:open} lists open problems.

\section{A historical introduction to Hamilton--Jacobi theory}\label{sec:history}

Several ideas used later in the paper entered the subject at identifiable moments in its history: the duality between rays and wavefronts; the reduction of a system of ordinary differential equations to one partial differential equation; the sufficiency of a single inequality for optimality; the replacement of a classical phase space by an algebra of operators; the observation that a controller acts on conditional information; and the need for a notion of solution that survives the formation of caustics. We trace them in roughly chronological order. Standard historical sources are Goldstine \cite{Goldstine}, Nakane and Fraser \cite{NakaneFraser} for the years 1834--1837, Rund \cite{Rund} and Lanczos \cite{Lanczos} for the classical theory, and Pesch and Plail \cite{PeschPlail} for the origins of optimal control.

\subsection{Rays and wavefronts: Fermat, Huygens and Bernoulli}
The prehistory of the subject lies in geometrical optics. In 1662 Fermat proposed that light travels between two points along the path of least time, and derived Snell's law of refraction from this minimum principle. In his \emph{Trait\'e de la lumi\`ere} (1690) Huygens described light instead as a disturbance propagating by wavefronts, each point of a front acting as a source of secondary wavelets whose envelope is the next front. The two pictures are dual. Rays are the curves orthogonal (in the appropriate metric) to the wavefronts, and the wavefronts are the level sets of the optical distance, or travel time, from a source. In modern language the travel time $\tau(x)$ in a medium of refractive index $n(x)$ satisfies the eikonal equation
\begin{equation}\label{eq:eikonal}
|\nabla\tau(x)| = n(x),
\end{equation}
and the rays are the integral curves of $\nabla\tau$. Equation \eqref{eq:eikonal} is the first Hamilton--Jacobi equation, and the ray--wavefront duality is the first instance of the correspondence between characteristics and solutions.

Johann Bernoulli used this duality in his 1697 solution of the brachistochrone problem. He treated the falling particle as a light ray in a medium whose velocity varies with depth like $\sqrt{2gy}$ and applied Snell's law layer by layer, obtaining the cycloid. His brother Jakob's solution of the same problem was more general, and it contained the germ of the variational calculus.

\subsection{Euler, Lagrange and the variational form of mechanics}
Euler's \emph{Methodus inveniendi lineas curvas} (1744) systematised the search for curves extremising integrals $\int L(q,\dot q,t)\dd t$ and derived the differential equation now named after Euler and Lagrange. In the same year Maupertuis formulated his principle of least action. Lagrange's $\delta$-calculus (1755--1760) freed the method from geometric constructions, and his \emph{M\'ecanique analytique} (1788) recast mechanics as the analysis of the equations
\begin{equation}\label{eq:EL}
\frac{\di}{\di t}\frac{\partial L}{\partial\dot q}(q,\dot q,t)=\frac{\partial L}{\partial q}(q,\dot q,t).
\end{equation}
In his memoirs of 1808--1810 on the variation of arbitrary constants Lagrange came close to the canonical formalism: he introduced the brackets that now carry his name, and Poisson introduced the dual brackets in 1809. Neither, however, described mechanics through a single generating function.

\subsection{Hamilton: from the characteristic function of optics to the principal function of dynamics}
Hamilton's first major paper, \emph{Theory of Systems of Rays} \cite{Hamilton1828}, was read to the Royal Irish Academy in 1827, when he was twenty-one. In it he showed that the properties of an optical instrument are encoded in one function, the \emph{characteristic function} $V$: the optical length of the ray joining an initial point to a final point. The partial derivatives of $V$ with respect to the endpoints give the direction cosines of the ray, multiplied by the refractive index, at those endpoints. A single function thus describes the whole system of rays, and the eikonal equation \eqref{eq:eikonal} expresses the fact that the gradient of $V$ has length $n$. In supplements written in 1830--1832 he used the method to predict conical refraction in biaxial crystals, which Humphrey Lloyd then observed.

In two essays of 1834 and 1835 in the \emph{Philosophical Transactions} \cite{Hamilton1834,Hamilton1835} Hamilton transferred the method to dynamics, so that mechanics became formally analogous to optics; the analogy would be taken up again a century later. For a system with Lagrangian $L$ he introduced the momenta $p=\partial L/\partial\dot q$ and the function $H(q,p,t)=p\cdot\dot q-L$, and wrote the equations of motion in the canonical form
\begin{equation}\label{eq:Hamilton}
\dot q=\frac{\partial H}{\partial p},\qquad \dot p=-\frac{\partial H}{\partial q}.
\end{equation}
His central object was the \emph{principal function}: the action $S(t,q;t_0,q_0)=\int_{t_0}^t L\dd s$ evaluated along the true motion joining $(t_0,q_0)$ to $(t,q)$. The following statement summarises his result in modern form. We quote it, since a version with complete hypotheses is a special case of Proposition~\ref{prop:costate} below.

\begin{theorem}[Hamilton \cite{Hamilton1834,Hamilton1835}; see {\cite[Ch.~2]{Rund}}]\label{thm:hamilton}
Let $L$ be $C^2$ with $\partial^2_{\dot q\dot q}L$ nonsingular, and suppose that the extremals issuing from $(t_0,q_0)$ cover a neighbourhood $O$ of $(t,q)$ simply and smoothly, with no conjugate points. Then the principal function is $C^1$ on $O$ and
\[
\frac{\partial S}{\partial q}=p,\qquad \frac{\partial S}{\partial t}=-H\Bigl(q,\frac{\partial S}{\partial q},t\Bigr),\qquad \frac{\partial S}{\partial q_0}=-p_0 .
\]
\end{theorem}
Thus $S$ satisfies the Hamilton--Jacobi equation \eqref{eq:HJ} in the final variables and an analogous equation in the initial variables, and the motion is obtained from the algebraic relations $\partial S/\partial q_0=-p_0$ without further integration. Hamilton required both equations, and therefore had to know $S$ as a function of both endpoints. This made the method elegant but hard to use.

\subsection{Jacobi: one equation, complete integrals, and conjugate points}
Jacobi's contribution, in two papers of 1837 in Crelle's Journal \cite{Jacobi1837a,Jacobi1837b} and in his K\"onigsberg lectures of 1842--43, published by Clebsch in 1866 \cite{JacobiVorlesungen}, was decisive. He observed that one partial differential equation suffices, and that one need not know Hamilton's particular solution: any complete integral will do. This reverses the logic of mechanics. Instead of solving the equations of motion in order to find $S$, one finds a solution of \eqref{eq:HJ} by any available means (separation of variables, symmetry, an inspired guess) and reads off the motions. In this way Jacobi solved the problem of geodesics on the triaxial ellipsoid by separating variables in elliptic coordinates (1839). The following is Jacobi's theorem in its modern form; the proof is short enough to include.

\begin{theorem}[Jacobi \cite{Jacobi1837b,JacobiVorlesungen}]\label{thm:jacobi}
Let $H\in C^2(\R^n\times\R^n\times\R)$ and let $S(t,q,\alpha)$, $\alpha\in A\subset\R^n$ open, be a $C^2$ family of solutions of $\partial_tS+H(q,\partial_qS,t)=0$ on an open set, with $\det\partial^2S/\partial q\,\partial\alpha\neq0$ (a complete integral). Fix $\alpha\in A$, $\beta\in\R^n$, and let $t\mapsto q(t)$ be a $C^1$ curve with $\partial_\alpha S(t,q(t),\alpha)=\beta$ for all $t$. Then $(q(t),p(t))$ with $p(t):=\partial_qS(t,q(t),\alpha)$ solves Hamilton's equations \eqref{eq:Hamilton}.
\end{theorem}
\begin{proof}
Differentiating $\partial_{\alpha_k}S(t,q(t),\alpha)=\beta_k$ in $t$ gives $\partial_t\partial_{\alpha_k}S+\sum_i\partial_{q_i}\partial_{\alpha_k}S\,\dot q_i=0$. Differentiating the Hamilton--Jacobi equation with respect to $\alpha_k$ gives $\partial_{\alpha_k}\partial_tS+\sum_i\partial_{p_i}H\,\partial_{q_i}\partial_{\alpha_k}S=0$. Subtracting,
\[
\sum_i\frac{\partial^2S}{\partial q_i\partial\alpha_k}\Bigl(\dot q_i-\frac{\partial H}{\partial p_i}\Bigr)=0,\qquad k=1,\dots,n,
\]
and nonsingularity of the mixed Hessian yields $\dot q=\partial_pH(q,p,t)$. Next, $\dot p_j=\partial_t\partial_{q_j}S+\sum_i\partial_{q_i}\partial_{q_j}S\,\dot q_i$, whereas differentiating the Hamilton--Jacobi equation with respect to $q_j$ gives $\partial_{q_j}\partial_tS+\partial_{q_j}H+\sum_i\partial_{p_i}H\,\partial_{q_i}\partial_{q_j}S=0$. Using $\dot q=\partial_pH$ we obtain $\dot p_j=-\partial_{q_j}H$.
\end{proof}

In the same volume of Crelle's Journal \cite{Jacobi1837a} Jacobi settled a second problem left open by Legendre: when is an extremal actually a minimum? Legendre's condition $\partial^2_{\dot q\dot q}L>0$ is necessary but not sufficient. Jacobi showed that the second variation is positive as long as no \emph{conjugate point} occurs, that is, no point at which neighbouring extremals from the same initial point intersect the given one again. The envelope of the family of extremals, the caustic of optics, is where Hamilton's principal function ceases to be smooth. A century and a half later, viscosity solutions were introduced to deal with exactly this obstruction (Section~\ref{subsec:viscosityhistory}).

\subsection{Characteristics, contact geometry and integrability}
Underlying Jacobi's theorem is a general fact about first-order equations. Following work of Lagrange, Charpit (1784), Monge and Pfaff (1815), Cauchy (1819) showed that a nonlinear first-order equation $F(x,u,\nabla u)=0$ is solved, locally and away from caustics, by integrating the \emph{characteristic system}, an ordinary differential system on the space of $(x,u,p)$. For the Hamilton--Jacobi equation the characteristic system is exactly Hamilton's system \eqref{eq:Hamilton}, supplemented by $\dot u=p\cdot\partial_pH-H$. So the passage from \eqref{eq:Hamilton} to \eqref{eq:HJ} and back is the passage between a partial differential equation and its characteristics. We quote the local result.

\begin{theorem}[Method of characteristics; Cauchy; see {\cite[\S3.2]{Evans}}]\label{thm:characteristics}
Let $H\in C^2$ and $g\in C^2(\R^n)$. For every bounded open set $K\subset\R^n$ there is $t_*>0$ such that the Cauchy problem $\partial_tS+H(q,\nabla S)=0$, $S(0,\cdot)=g$, has a unique $C^2$ solution on $(-t_*,t_*)\times K$, obtained by transporting $(q,\nabla g(q),g(q))$ along the characteristic flow. In general the solution cannot be continued as a $C^1$ function past the first time at which characteristics cross.
\end{theorem}

Sophus Lie, in the 1870s, placed the theory in the setting of contact transformations, maps of the space of $(x,u,p)$ that preserve the contact form $\di u-p\cdot\di x$, and in his work with Engel on transformation groups (1888--1893) he connected integrability with symmetry. Jacobi had already shown how first integrals in involution reduce the order of the system. Liouville's theorem on integrable systems, in its modern form due to Arnold, describes the complete integrals of \eqref{eq:HJ} that exist when the system has $n$ independent first integrals in involution. Poincar\'e, in \emph{Les M\'ethodes nouvelles de la m\'ecanique c\'eleste} (1892--1899), showed that such integrals generally do not exist: near an integrable system, generic perturbations destroy all analytic first integrals other than the energy, as in the restricted three-body problem. The Hamilton--Jacobi equation is therefore generically not integrable, and its solutions, when they exist globally, must be understood in a generalised sense. In the symplectic geometry of the twentieth century \cite{Arnold}, a solution of \eqref{eq:HJ} is a Lagrangian submanifold of phase space that projects diffeomorphically onto configuration space; caustics are the singularities of this projection, and generating functions of Lagrangian submanifolds play the role of Hamilton's characteristic function.

\subsection{Fields of extremals and Carath\'eodory's royal road}
In the second half of the nineteenth century Weierstrass, in his Berlin lectures (from 1879), founded the sufficiency theory of the calculus of variations on the notion of a \emph{field of extremals}: a family of extremals covering a region simply. In his 1900 Paris lecture, in the discussion of his twenty-third problem, Hilbert introduced the \emph{invariant integral}, a line integral independent of path whose integrand is built from the slope function of a field; its potential is a solution of the Hamilton--Jacobi equation. Carath\'eodory, in his book of 1935 \cite{Caratheodory}, reversed the order of the argument and reduced the sufficiency theory to a single inequality. The approach became known as Carath\'eodory's \emph{royal road} (K\"onigsweg) to the calculus of variations. In its simplest form it reads as follows.

\begin{proposition}[Carath\'eodory \cite{Caratheodory}]\label{prop:caratheodory}
Let $L\in C(\R\times\R^n\times\R^n)$ be such that $v\mapsto L(t,q,v)$ is convex, and let $H(t,q,p)=\sup_v\{p\cdot v-L(t,q,v)\}$ be finite. Let $S\in C^1(O)$, $O\subset\R\times\R^n$ open, satisfy
\begin{equation}\label{eq:carineq}
\partial_tS(t,q)+H\bigl(t,q,\nabla_qS(t,q)\bigr)\le0\qquad\text{on }O.
\end{equation}
Then for every absolutely continuous curve $q:[t_0,t_1]\to\R^n$ with graph in $O$ and $L(\cdot,q,\dot q)\in L^1$,
\[
\int_{t_0}^{t_1}L(t,q(t),\dot q(t))\dd t\ \ge\ S(t_1,q(t_1))-S(t_0,q(t_0)),
\]
with equality if and only if, for almost every $t$, equality holds in \eqref{eq:carineq} at $(t,q(t))$ and $\dot q(t)$ attains the supremum defining $H(t,q(t),\nabla_qS(t,q(t)))$. In particular, a curve along which both equalities hold minimises the action among all curves in $O$ with the same endpoints.
\end{proposition}
\begin{proof}
By the definition of $H$ (the Fenchel--Young inequality), $L(t,q,v)\ge p\cdot v-H(t,q,p)$ for every $p$, with equality if and only if $v$ attains the supremum. Take $p=\nabla_qS(t,q(t))$ and $v=\dot q(t)$, and use \eqref{eq:carineq}:
\[
L(t,q(t),\dot q(t))\ \ge\ \nabla_qS\cdot\dot q-H(t,q,\nabla_qS)\ \ge\ \nabla_qS\cdot\dot q+\partial_tS=\frac{\di}{\di t}S(t,q(t))
\]
for almost every $t$, by the chain rule for $C^1$ functions composed with absolutely continuous curves. Integrating gives the inequality, and equality holds if and only if both pointwise inequalities are equalities almost everywhere. If two curves share their endpoints the right-hand side is the same for both, which gives the final assertion.
\end{proof}

The argument has three steps, and Section~\ref{sec:abstract} repeats them in every setting. One does not need to know in advance that $S$ is the value function, only that it satisfies an inequality; the inequality, integrated along an arbitrary admissible path, gives a lower bound; and a path achieving equality is optimal. In Section~\ref{sec:abstract}, integration along a path is replaced by Dynkin's formula in expectation, and the result is the abstract verification theorem.

\subsection{Waves and quanta: Schr\"odinger, Dirac and Feynman}
Hamilton's optical--mechanical analogy was not developed further for about ninety years. In 1924 de Broglie proposed that matter has wave properties. In 1926 Schr\"odinger, in the second communication of \emph{Quantisierung als Eigenwertproblem} \cite{Schrodinger}, took Hamilton's analogy explicitly as his starting point: if classical mechanics is the geometrical optics of some wave, then the Hamilton--Jacobi equation is its eikonal equation, and the true dynamics should be a wave equation whose short-wavelength limit returns \eqref{eq:HJ}. In the same year Wentzel, Kramers and Brillouin developed the corresponding asymptotic method, and shortly afterwards Madelung \cite{Madelung} wrote the Schr\"odinger equation in hydrodynamic form. The exact relation is the following elementary identity.

\begin{proposition}[Madelung \cite{Madelung}; WKB]\label{prop:madelung}
Let $O\subset\R\times\R^n$ be open, $m,\hbar>0$, $U\in C(\R^n)$, and let $\psi=\sqrt\rho\,e^{iS/\hbar}$ with $\rho>0$ and $\sqrt\rho,S\in C^{1,2}(O)$ real. Then $\psi$ solves the Schr\"odinger equation $i\hbar\,\partial_t\psi=-\frac{\hbar^2}{2m}\Delta\psi+U\psi$ in $O$ if and only if
\begin{equation}\label{eq:madelung}
\partial_tS+\frac1{2m}|\nabla S|^2+U-\frac{\hbar^2}{2m}\frac{\Delta\sqrt\rho}{\sqrt\rho}=0,\qquad
\partial_t\rho+\operatorname{div}\Bigl(\rho\,\frac{\nabla S}{m}\Bigr)=0.
\end{equation}
\end{proposition}
\begin{proof}
Write $A=\sqrt\rho$ and $e=e^{iS/\hbar}$. Then $\partial_t\psi=(\partial_tA+iA\,\partial_tS/\hbar)e$ and
\[
\Delta\psi=\Bigl(\Delta A+\frac{2i}{\hbar}\nabla A\cdot\nabla S+\frac{i}{\hbar}A\Delta S-\frac1{\hbar^2}A|\nabla S|^2\Bigr)e.
\]
Since $e\neq0$ and $A,S$ are real, the Schr\"odinger equation is equivalent to the equality of the real and imaginary parts of the bracketed coefficients. The real parts give $-A\,\partial_tS=-\frac{\hbar^2}{2m}\Delta A+\frac1{2m}A|\nabla S|^2+UA$, which after division by $-A$ is the first equation in \eqref{eq:madelung}. The imaginary parts give $\hbar\,\partial_tA=-\frac{\hbar}{2m}(2\nabla A\cdot\nabla S+A\Delta S)$; multiplying by $2A/\hbar$ yields $\partial_t\rho=-\frac1m(\nabla\rho\cdot\nabla S+\rho\Delta S)$, the second equation.
\end{proof}

As $\hbar\to0$ the quantum potential $-\frac{\hbar^2}{2m}\Delta\sqrt\rho/\sqrt\rho$ formally disappears and the phase $S$ satisfies the classical Hamilton--Jacobi equation, while $\rho$ is transported by the velocity field $\nabla S/m$. This is the continuity equation on the space of densities, which reappears in Section~\ref{sec:measures}. Proposition~\ref{prop:madelung} is a first link between the commutative and the non-commutative settings: the Schr\"odinger equation is a linear evolution on Hilbert space, the Hamilton--Jacobi equation a nonlinear evolution on configuration space, and the two are related through the exponential $e^{iS/\hbar}$.

The non-commutative side was developed at the same time. Dirac (1925) \cite{Dirac1925} observed that Heisenberg's matrix mechanics is obtained from the Hamiltonian form of classical mechanics by replacing the Poisson bracket $\{f,g\}$ by $(i\hbar)^{-1}[f,g]$. Hamilton's equations thereby become the Heisenberg equations $\dot X=\frac{i}{\hbar}[H,X]$, an evolution on a non-commutative algebra of observables. In 1933 Dirac \cite{Dirac1933} asked what plays the role of Hamilton's principal function in quantum mechanics, and suggested that the transition amplitude between configurations ``corresponds to'' $e^{iS/\hbar}$. Feynman's path integral (1948) \cite{Feynman} made this precise: the amplitude is a sum over all paths of $e^{iS[\text{path}]/\hbar}$, and the classical paths of stationary action dominate as $\hbar\to0$. Von Neumann's \emph{Mathematische Grundlagen} (1932) \cite{vonNeumann} supplied the Hilbert-space framework, density operators, and the theory of measurement; the last of these is central to Section~\ref{sec:cstar}.

\subsection{Dynamic programming: Bellman, Isaacs, Pontryagin and Kalman}
After the Second World War, problems of guidance, resource allocation and inventory control created a demand for a theory of optimal decisions in time. Richard Bellman, at the RAND Corporation, formulated the \emph{principle of optimality}: an optimal policy has the property that, whatever the initial state and decision, the remaining decisions constitute an optimal policy with respect to the state resulting from the first decision \cite{Bellman52,Bellman57}. Applied to a continuous-time system, the principle yields \eqref{eq:Bellman} by an infinitesimal argument, with the value function in place of the principal function and the infimum over controls in place of the Legendre transform. Bellman was aware of the connection with Hamilton and Jacobi. What was new was the interpretation of $V$ as a cost-to-go defined for every initial condition, which makes the feedback form of the optimal control,
\[
u^*(t,x)\in\arg\min_{u\in U}\bigl\{\ell(x,u)+\nabla V(t,x)\cdot f(x,u)\bigr\},
\]
the natural output of the theory. Also at RAND, Isaacs developed the corresponding theory for two-player pursuit--evasion games, with a min--max ``main equation'' (reports of 1951--1954; book \cite{Isaacs}).

At almost the same time Pontryagin, Boltyanskii, Gamkrelidze and Mishchenko in Moscow (announced in 1956; book \cite{Pontryagin}) proved the maximum principle, a necessary condition for optimality valid for controls with values in arbitrary sets, including the bang--bang controls for which the classical calculus of variations had no answer. The costate of the maximum principle satisfies the adjoint equation, and along an optimal trajectory it equals the gradient of the value function whenever the latter is differentiable. This identity (Proposition~\ref{prop:costate}) makes the maximum principle the method of characteristics for the Bellman equation \cite{PeschPlail}. The two theories have complementary strengths: the maximum principle gives necessary conditions without any regularity of $V$, whereas dynamic programming gives sufficient conditions and feedback, provided one can make sense of \eqref{eq:Bellman}. Boltyanskii's sufficiency theory (1966) and the later verification theorems belong to the dynamic-programming side, and so does this paper.

In 1960 Kalman \cite{Kalman60} showed that for linear dynamics and quadratic cost the Hamilton--Jacobi--Bellman equation is solved by a quadratic form whose matrix satisfies a Riccati equation, and that the optimal control is a linear feedback. The computation is the simplest instance of the verification argument.

\begin{example}[Linear--quadratic regulator]\label{ex:lqr}
Let $\dot x=Ax+Bu$ on $[t,T]$, with cost $\int_t^T\frac12(x^\T Qx+u^\T Ru)\dd s+\frac12x_T^\T Gx_T$, where $Q,G\ge0$ and $R>0$ are symmetric. Let $P\in C^1([t,T];\R^{n\times n})$ be the symmetric solution of $-\dot P=A^\T P+PA-PBR^{-1}B^\T P+Q$, $P(T)=G$; it exists on all of $[t,T]$ by the standard comparison $0\le P(s)$ together with the bound $x^\T P(s)x\le$ (cost of the zero control from $(s,x)$). For any square-integrable control and $W(s,x)=\frac12x^\T P(s)x$, differentiating $W(s,x_s)$ and completing the square gives
\[
\frac{\di}{\di s}W(s,x_s)+\tfrac12\bigl(x_s^\T Qx_s+u_s^\T Ru_s\bigr)=\tfrac12\bigl(u_s+R^{-1}B^\T P(s)x_s\bigr)^\T R\bigl(u_s+R^{-1}B^\T P(s)x_s\bigr)\ \ge\ 0.
\]
Integrating, the cost is at least $\frac12x^\T P(t)x$, with equality exactly for the feedback $u^*=-R^{-1}B^\T Px$. This is Proposition~\ref{prop:caratheodory} with a Riccati ansatz, and it is the deterministic prototype of Corollary~\ref{cor:quadratic}, Theorem~\ref{thm:lqmf} and Theorem~\ref{thm:quantumverif}.
\end{example}

\subsection{Noise, filtering and the information state}
Filtering theory began in the same years. Kalman (1960) and Kalman and Bucy (1961) \cite{KalmanBucy} found the recursive optimal estimator for linear systems observed in white noise; its error covariance satisfies a Riccati equation dual to that of Example~\ref{ex:lqr}. For nonlinear systems the conditional distribution of the state given the observations is itself the object to be propagated. Stratonovich \cite{Stratonovich} (1960) and Kushner \cite{Kushner64} (1964) derived the nonlinear evolution equation for the conditional density, and Wonham \cite{Wonham65} gave the finite-state version. Mortensen \cite{Mortensen} and Duncan \cite{DuncanThesis} in their dissertations, and Zakai \cite{Zakai} in 1969, found the linear equation satisfied by an unnormalised conditional density, now called the Duncan--Mortensen--Zakai equation. Fujisaki, Kallianpur and Kunita \cite{FKK} established the innovation approach in full generality.

For control, the decisive step was the recognition that a controller acting on partial observations must use the conditional distribution as its state. Wonham's separation theorem \cite{Wonham68} treated the linear--Gaussian case, where the conditional distribution is Gaussian and parametrised by the Kalman filter. Mortensen formulated dynamic programming on the space of conditional densities. Fleming and Pardoux \cite{FlemingPardoux}, Bensoussan \cite{Bensoussan92} and Mitter developed the theory of the \emph{separated problem}, in which the unnormalised conditional measure is the information state; the discrete-time precursor is \AA str\"om's treatment of incomplete state information \cite{Astrom}. In parallel, the theory of fully observed stochastic control was developed by Fleming, Kushner, Krylov and many others \cite{FlemingRishel,Krylov,FlemingSoner}. The Bellman equation acquired a second-order term, and the corresponding equation for the information state is posed on an infinite-dimensional space of measures. This is why Hilbert spaces and spaces of measures appear in Sections~\ref{sec:hilbert} and~\ref{sec:measures}.

Fleming \cite{Fleming78} found a link between stochastic control and linear equations by extending the transformation that Hopf \cite{Hopf50} and Cole \cite{Cole} used to linearise Burgers' equation.

\begin{proposition}[Logarithmic transformation; Hopf \cite{Hopf50}, Cole \cite{Cole}, Fleming \cite{Fleming78}]\label{prop:logtransform}
Let $\varepsilon>0$, $b\in C(\R^n;\R^n)$, $q\in C(\R^n)$, and let $\varphi\in C^{1,2}(O)$ be positive on an open set $O\subset\R\times\R^n$. Then $\varphi$ solves the linear equation
\[
\partial_t\varphi+\tfrac\varepsilon2\Delta\varphi+b\cdot\nabla\varphi-\tfrac1\varepsilon q\,\varphi=0
\]
if and only if $V:=-\varepsilon\log\varphi$ solves the Hamilton--Jacobi--Bellman equation
\[
-\partial_tV=\tfrac\varepsilon2\Delta V+\inf_{u\in\R^n}\bigl\{\tfrac12|u|^2+q+(b+u)\cdot\nabla V\bigr\},
\]
which is the dynamic-programming equation for the control of $\di X=(b(X)+u)\dd t+\sqrt\varepsilon\dd W$ with running cost $\frac12|u|^2+q(X)$. The infimum is attained at $u^*=-\nabla V=\varepsilon\nabla\log\varphi$.
\end{proposition}
\begin{proof}
With $\varphi=e^{-V/\varepsilon}$ one has $\partial_t\varphi=-\varepsilon^{-1}\partial_tV\,\varphi$, $\nabla\varphi=-\varepsilon^{-1}\nabla V\,\varphi$ and $\Delta\varphi=(-\varepsilon^{-1}\Delta V+\varepsilon^{-2}|\nabla V|^2)\varphi$. Substituting and multiplying by $-\varepsilon/\varphi$, the linear equation becomes $\partial_tV+\frac\varepsilon2\Delta V-\frac12|\nabla V|^2+b\cdot\nabla V+q=0$. Since $\inf_u\{\frac12|u|^2+u\cdot p\}=-\frac12|p|^2$, attained at $u=-p$, this is the stated equation.
\end{proof}

Proposition~\ref{prop:logtransform} is the stochastic counterpart of Proposition~\ref{prop:madelung}: there the exponential $e^{iS/\hbar}$ relates the Hamilton--Jacobi equation to the linear Schr\"odinger equation, here the exponential $e^{-V/\varepsilon}$ relates the Bellman equation to a backward Kolmogorov equation, and the two are related formally by $\varepsilon=i\hbar$ (``imaginary time''). By the Feynman--Kac formula, $V(t,x)=-\varepsilon\log\E\exp\{-\varepsilon^{-1}(\int_t^Tq(X^0_s)\dd s+\Phi(X^0_T))\}$, where $X^0$ is the uncontrolled diffusion; this variational representation of a free energy underlies large-deviation theory. Fleming and Mitter \cite{FlemingMitter} used the same transformation to turn the Zakai equation of filtering into a Bellman equation of stochastic control, a duality between estimation and control that recurs in Section~\ref{sec:measures}. As $\varepsilon\downarrow0$ the viscous Bellman equation formally reduces to the first-order one, and this vanishing-viscosity limit is one of the roots of the viscosity-solution concept to which we now turn.

\subsection{Caustics and weak solutions: viscosity solutions}\label{subsec:viscosityhistory}
Because of Jacobi's conjugate points, value functions are in general not differentiable. For the forward equation $\partial_tu+H(\nabla u)=0$ with convex $H$ and initial datum $g$, Hopf \cite{Hopf65} and Lax \cite{Lax57} found the explicit formula
\[
u(t,x)=\min_y\Bigl\{g(y)+t\,L\Bigl(\frac{x-y}t\Bigr)\Bigr\},
\]
which is precisely the value function of the corresponding problem in the calculus of variations. It is Lipschitz but not $C^1$, and Lipschitz functions satisfying the equation almost everywhere are far from unique (Example~\ref{ex:nonunique}). Kru\v{z}kov in the 1960s, and Fleming through the vanishing-viscosity method, identified the correct solutions in special cases. The general answer came in 1983, when Crandall and Lions \cite{CrandallLions83} introduced \emph{viscosity solutions}, defined by testing the equation against smooth functions touching the solution from above or below (Definition~\ref{def:viscosity}). Crandall, Evans and Lions \cite{CEL84} gave the equivalent formulation now in use; Lions \cite{LionsPitman,LionsCPDE83} proved that value functions of deterministic and stochastic control problems are the unique viscosity solutions of their Bellman equations; Ishii \cite{Ishii87} adapted Perron's method; and Jensen \cite{Jensen88} proved uniqueness for second-order equations, a key step towards the Crandall--Ishii lemma. The \emph{User's guide} of Crandall, Ishii and Lions \cite{CIL}, published in this Bulletin, made the theory standard.

Crandall and Lions also began the infinite-dimensional theory, in a series of papers starting in 1985 \cite{CrandallLionsI,CrandallLionsIV,CrandallLionsVII}, motivated by the control of partial differential equations and of the Zakai equation \cite{LionsZakai}. For fluids, dynamic programming for the Navier--Stokes equations was initiated in \cite{Sritharan91}. The value function was characterised as the unique viscosity solution of the first- and second-order Bellman equations in \cite{GSS02,GSS05}, and for the separated problem of filtering in \cite{GozziSwiech00}. The monograph of Fabbri, Gozzi and \'Swi\k{e}ch \cite{FabbriGozziSwiech} surveys the field. The two ingredients of finite-dimensional comparison proofs, local compactness and the Crandall--Ishii lemma, are not available in infinite dimension, and much of the theory consists of substitutes for them.

\subsection{Hamilton--Jacobi equations on spaces of measures}
A third line of development led to Hamilton--Jacobi equations whose state is a probability measure. Benamou and Brenier \cite{BenamouBrenier} showed that the squared quadratic Wasserstein distance is the minimal kinetic energy of a flow of densities transporting one measure to another. The optimal velocity field is the gradient of a solution of the Hamilton--Jacobi equation $\partial_t\phi+\frac12|\nabla\phi|^2=0$, and the Kantorovich potentials are given by its Hopf--Lax solution; optimal transport is thus Hamilton--Jacobi theory on configuration space, viewed as acting on measures. Jordan, Kinderlehrer and Otto \cite{JKO} and Otto \cite{Otto} showed that the Fokker--Planck and porous-medium equations are gradient flows on this space, which carries a formal Riemannian structure in which tangent vectors are gradients $\nabla\phi$ and curves are described by the continuity equation. Proposition~\ref{prop:madelung} already exhibits the same pairing of a density and a phase in quantum mechanics.

In 2006 Lasry and Lions \cite{LasryLions} and, independently, Huang, Malham\'e and Caines \cite{HMC} introduced the theory of mean-field games. Lions's lectures at the Coll\`ege de France \cite{LionsCdF,CardaliaguetNotes} introduced a notion of derivative with respect to a measure, obtained by lifting functions of measures to functions of random variables. With this calculus the value function of a mean-field control problem solves a Hamilton--Jacobi--Bellman equation on $\cP_2(\R^d)$, the master equation \cite{CDLL,CarmonaDelarue}. The filter of Section~\ref{sec:measures} is a process on the same kind of space, driven by common noise. The Lions derivative and the older flat (linear functional) derivative are two representations of the same costate; the relation is made precise in Section~\ref{sec:reductions}.

\subsection{Non-commutative state spaces}
The last strand concerns quantum systems that are measured and controlled continuously. Gelfand and Naimark \cite{GelfandNaimark} (1943) characterised commutative $C^*$-algebras as algebras of continuous functions and gave the abstract characterisation of operator algebras. Segal \cite{Segal} (1947) showed that every state defines a representation (the GNS construction). Together these results allow classical and quantum probability to be treated in one framework: a ``space'' is an algebra, a probability measure is a state, and a non-commutative algebra describes a ``quantum space'' without points, an idea later developed by Connes into non-commutative geometry \cite{Connes}. The dynamics of open quantum systems was described in the 1970s by Davies \cite{Davies} and, through the classification of generators of completely positive semigroups, by Gorini, Kossakowski and Sudarshan \cite{GKS} and Lindblad \cite{Lindblad}. Hudson and Parthasarathy \cite{HudsonParthasarathy} introduced quantum stochastic calculus in 1984.

Belavkin, in a series of papers beginning in 1980 \cite{Belavkin80,Belavkin83,Belavkin89,Belavkin92}, derived the quantum analogue of the nonlinear filtering equations, formulated the theory of feedback control of continuously observed quantum systems, and carried dynamic programming over to the quantum information state \cite{Belavkin89}. The non-demolition principle, which requires the observation process to commute with all future system observables, makes conditioning possible in a non-commutative setting. In physics the same equations were found as quantum trajectory and stochastic master equations \cite{WisemanMilburn93,DohertyJacobs,WisemanMilburnBook}. Bouten, van Handel and James \cite{BvHJ} gave a rigorous and accessible account, and Gough, Belavkin and Smolyanov \cite{GBS} studied the resulting Hamilton--Jacobi--Bellman equations. Carlen and Maas \cite{CarlenMaas14,CarlenMaas17} constructed a non-commutative analogue of the Wasserstein geometry, in which quantum Markov semigroups with detailed balance are gradient flows of relative entropy. Hamilton--Jacobi theory on non-commutative spaces had thus become a natural, if scattered, subject.

\subsection{Consequences for what follows}
Three features of this history determine the structure of the rest of the paper.

First, the verification argument (Carath\'eodory's royal road) needs only a chain rule along admissible evolutions and a pointwise inequality, and it requires no regularity of the true value function. It therefore applies on every state space on which a chain rule (an It\^o or Dynkin formula) is available. This is the content of Theorem~\ref{thm:abstract}, which the later sections apply.

Second, the costate, Hamilton's momentum $p=\nabla S$, must be reinterpreted in each geometry: as an element of the dual of a Lie algebra, of a Hilbert space, of a space of functions on the underlying space of a measure, or of the self-adjoint part of an operator algebra (Table~\ref{tab:settings}). Identifying the correct derivative is the main technical step in each setting.

Third, caustics cannot be avoided, so a theory of weak solutions is necessary. Where such a theory exists we use it. Where it does not, in particular on infinite-dimensional non-commutative state spaces, its absence is the main open problem (Section~\ref{sec:open}).

\section{An abstract verification principle}\label{sec:abstract}

This section isolates the part of Carath\'eodory's argument that does not depend on the geometry of the state space. The dynamics enter only through a single identity, the Dynkin formula, and the optimality criterion is the same inequality in every setting. The later sections establish this identity, under explicit hypotheses, on Lie groups, Hilbert spaces, spaces of measures and state spaces of $C^*$-algebras.

\subsection{Controlled information-state systems}

\begin{definition}[Controlled information-state system]\label{def:system}
Let $(S,\mathscr S)$ and $(U,\mathscr U)$ be measurable spaces (the state space and the control space). For every $(t,z)\in[0,T]\times S$ let $\cA(t,z)$ be a nonempty set of admissible pairs $(u,Z)$, where $u:[t,T]\times\Omega\to U$ and $Z:[t,T]\times\Omega\to S$ are progressively measurable and $Z_t=z$. Let $\ell:S\times U\to\R$ and $\Phi:S\to\R$ be measurable, and assume that for all admissible pairs
\[
\E\int_t^T|\ell(Z_s,u_s)|\dd s+\E|\Phi(Z_T)|<\infty .
\]
The cost and the value function are
\[
J(t,z;u,Z)=\E\Bigl[\int_t^T\ell(Z_s,u_s)\dd s+\Phi(Z_T)\Bigr],\qquad V(t,z)=\inf_{(u,Z)\in\cA(t,z)}J(t,z;u,Z).
\]
\end{definition}

This definition includes deterministic problems (take $\Omega$ to be a point), diffusions in $\R^n$ or on manifolds, stochastic evolution equations, flows of measures and conditional states. The admissible pairs may be defined on different probability spaces (weak or wide-sense formulations), in which case $\E$ refers to the space carrying the pair. The dynamics enter only through the following property.

\begin{definition}[Dynkin pair]\label{def:dynkin}
A pair $(W,G)$ of measurable functions $W:[0,T]\times S\to\R$ and $G:[0,T]\times S\times U\to\R$ is a \emph{Dynkin pair} for the system of Definition~\ref{def:system} if for every $(t,z)$ and every $(u,Z)\in\cA(t,z)$,
\[
\E\int_t^T|G(s,Z_s,u_s)|\dd s<\infty\quad\text{and}\quad \E\bigl[W(T,Z_T)\bigr]-W(t,z)=\E\int_t^TG(s,Z_s,u_s)\dd s .
\]
\end{definition}

In every application below, $G(s,z,a)=\partial_tW(s,z)+\cL^aW(s,z)$, where $\cL^a$ is the generator of the information state under the constant control $a$, and the Dynkin property follows from an It\^o (or chain-rule) formula together with integrability.

\begin{theorem}[Abstract verification]\label{thm:abstract}
Let $(W,G)$ be a Dynkin pair with $W(T,\cdot)=\Phi$ and
\begin{equation}\label{eq:verifineq}
G(s,z,a)+\ell(z,a)\ge0\qquad\text{for all }(s,z,a)\in[0,T]\times S\times U .
\end{equation}
Then $W(t,z)\le V(t,z)$ for every $(t,z)$. If, in addition, $(u^*,Z^*)\in\cA(t,z)$ satisfies $G(s,Z^*_s,u^*_s)+\ell(Z^*_s,u^*_s)=0$ for $\di s\otimes\di\PP$-almost every $(s,\omega)$, then $W(t,z)=V(t,z)=J(t,z;u^*,Z^*)$; that is, $(u^*,Z^*)$ is optimal.
\end{theorem}
\begin{proof}
Let $(u,Z)\in\cA(t,z)$. By the Dynkin property and $W(T,\cdot)=\Phi$,
\begin{align*}
J(t,z;u,Z)&=\E\int_t^T\ell(Z_s,u_s)\dd s+W(t,z)+\E\int_t^TG(s,Z_s,u_s)\dd s\\
&=W(t,z)+\E\int_t^T(\ell+G)(s,Z_s,u_s)\dd s,
\end{align*}
where all integrals are finite by assumption. By \eqref{eq:verifineq} the last integral is nonnegative, so $J\ge W(t,z)$, and taking the infimum gives $W\le V$. For $(u^*,Z^*)$ the last integrand vanishes almost everywhere, so $J(t,z;u^*,Z^*)=W(t,z)\le V(t,z)\le J(t,z;u^*,Z^*)$.
\end{proof}

\begin{remark}[Hamilton--Jacobi--Bellman form]\label{rem:HJBform}
If $G(s,z,a)=\partial_tW(s,z)+\cL^aW(s,z)$, condition \eqref{eq:verifineq} together with the existence of a minimiser is the Hamilton--Jacobi--Bellman equation
\[
-\partial_tW(s,z)=\inf_{a\in U}\bigl\{\ell(z,a)+\cL^aW(s,z)\bigr\},\qquad W(T,\cdot)=\Phi .
\]
The first-order part of $\cL^a$ describes prediction by the model; the second-order part describes noise or measurement.
\end{remark}

\begin{remark}[Relation with Carath\'eodory's argument]\label{rem:caratheodory}
Take $\Omega$ a point, $S=U=\R^n$, $\dot x=u$, $\ell(x,u)=L(x,u)$ and $G(s,x,a)=\partial_tW+\nabla W\cdot a$. Then \eqref{eq:verifineq} reads $\partial_tW+\inf_a\{L+\nabla W\cdot a\}=\partial_tW-H(x,-\nabla W)\ge0$. With $S=-W$ this is \eqref{eq:carineq}, and Theorem~\ref{thm:abstract} reduces to Proposition~\ref{prop:caratheodory} (run from the terminal rather than the initial point). Theorem~\ref{thm:abstract} retains exactly the two ingredients of Carath\'eodory's argument, a chain rule and a pointwise inequality; in the stochastic setting the chain rule holds in expectation.
\end{remark}

\begin{corollary}[Feedback synthesis]\label{cor:feedback}
In the setting of Theorem~\ref{thm:abstract}, let $k:[0,T]\times S\to U$ be measurable with $G(s,z,k(s,z))+\ell(z,k(s,z))=0$ for all $(s,z)$. If for some $(t,z)$ there is $(u^*,Z^*)\in\cA(t,z)$ with $u^*_s=k(s,Z^*_s)$, then $(u^*,Z^*)$ is optimal and $V(t,z)=W(t,z)$.
\end{corollary}
\begin{proof}
Along $(u^*,Z^*)$ one has $G(s,Z^*_s,u^*_s)+\ell(Z^*_s,u^*_s)=0$ identically; apply Theorem~\ref{thm:abstract}.
\end{proof}

\subsection{The deterministic finite-dimensional case and the costate}
We now show how Hamilton's identity $p=\nabla S$ (Theorem~\ref{thm:hamilton}) appears in the language of control. Let $U$ be a metric space, let $f:\R^n\times U\to\R^n$ and $\ell:\R^n\times U\to\R$ be continuous, with $f$ bounded and Lipschitz in $x$ uniformly in $u$, and $\ell$ bounded, and let $\Phi\in C_b(\R^n)$. Admissible pairs are measurable controls $u:[t,T]\to U$ and the corresponding absolutely continuous solutions of $\dot x=f(x,u)$, $x_t=x$.

\begin{proposition}[Classical verification]\label{prop:classicalverif}
Let $W\in C^1([0,T]\times\R^n)$ with $W(T,\cdot)=\Phi$ satisfy $\partial_tW+\nabla W\cdot f(x,a)+\ell(x,a)\ge0$ for all $(s,x,a)$. Then $(W,G)$ with $G=\partial_tW+\nabla W\cdot f$ is a Dynkin pair, and the conclusions of Theorem~\ref{thm:abstract} hold.
\end{proposition}
\begin{proof}
Along an admissible trajectory, $s\mapsto W(s,x_s)$ is absolutely continuous with derivative $\partial_tW(s,x_s)+\nabla W(s,x_s)\cdot f(x_s,u_s)$ for almost every $s$ (chain rule for $C^1$ functions composed with absolutely continuous curves). This derivative is bounded on $[t,T]$ because $x$ stays in a compact set and $f$ is bounded. Integrating gives the Dynkin identity.
\end{proof}

\begin{proposition}[The costate is the gradient of the value function]\label{prop:costate}
In addition to the hypotheses above, assume that $f(\cdot,a)$ and $\ell(\cdot,a)$ are $C^1$ with $\nabla_xf$, $\nabla_x\ell$ continuous on $\R^n\times U$, that $V\in C^2([0,T]\times\R^n)$ satisfies the HJB equation \eqref{eq:Bellman} with $V(T,\cdot)=\Phi$, and that $(u^*,x^*)$ is optimal for the initial condition $(t,x)$. Then $p_s:=\nabla V(s,x^*_s)$ is absolutely continuous and, for almost every $s\in[t,T]$,
\begin{gather*}
\dot p_s=-\nabla_x\bigl[\ell(x,u^*_s)+p_s\cdot f(x,u^*_s)\bigr]_{x=x^*_s},\qquad p_T=\nabla\Phi(x^*_T),\\
\ell(x^*_s,u^*_s)+p_s\cdot f(x^*_s,u^*_s)=\min_{a\in U}\bigl\{\ell(x^*_s,a)+p_s\cdot f(x^*_s,a)\bigr\}.
\end{gather*}
That is, $(x^*,p)$ is an extremal of Pontryagin's maximum principle (in minimum form) whose costate is the gradient of the value function.
\end{proposition}
\begin{proof}
By Proposition~\ref{prop:classicalverif} with $W=V$ and the identity in the proof of Theorem~\ref{thm:abstract}, $0=J(t,x;u^*)-V(t,x)=\int_t^T\Psi_s(x^*_s)\dd s$, where
\[
\Psi_s(y):=\partial_tV(s,y)+\nabla V(s,y)\cdot f(y,u^*_s)+\ell(y,u^*_s)\ \ge\ 0
\]
by the HJB equation. Hence $\Psi_s(x^*_s)=0$ for almost every $s$. For such $s$ the function $y\mapsto\Psi_s(y)$ is $C^1$, nonnegative and vanishes at $y=x^*_s$, so $\nabla\Psi_s(x^*_s)=0$:
\[
\partial_t\nabla V+\nabla^2V\,f(x^*_s,u^*_s)+(\nabla_xf)^\T\nabla V+\nabla_x\ell=0\qquad\text{at }(s,x^*_s).
\]
Since $V\in C^2$ and $x^*$ is absolutely continuous with $\dot x^*_s=f(x^*_s,u^*_s)$ a.e., $p_s=\nabla V(s,x^*_s)$ is absolutely continuous with $\dot p_s=\partial_t\nabla V+\nabla^2V\,f(x^*_s,u^*_s)$; substituting gives the adjoint equation. The terminal condition follows from $V(T,\cdot)=\Phi$. Finally, $\Psi_s(x^*_s)=0$ and the HJB equation give $\ell(x^*_s,u^*_s)+p_s\cdot f(x^*_s,u^*_s)=-\partial_tV(s,x^*_s)=\inf_a\{\ell(x^*_s,a)+p_s\cdot f(x^*_s,a)\}$.
\end{proof}

Proposition~\ref{prop:costate} is the modern form of the link between Hamilton and Pontryagin: the characteristics of the Bellman equation are the extremals of the maximum principle, and the costate is Hamilton's momentum. In later sections the role of $\nabla V$ is played successively by a left-trivialised gradient on a Lie group, a Fr\'echet derivative on a Hilbert space, a flat or Lions derivative on a space of measures, and an observable on a state space.

\subsection{Viscosity solutions: two lemmas and an example}
We use the notion of viscosity solution of Crandall and Lions \cite{CrandallLions83,CIL}. Let $O\subset\R\times\R^n$ be open and $H:O\times\R^n\to\R$ continuous.

\begin{definition}\label{def:viscosity}
A continuous $w:O\to\R$ is a \emph{viscosity subsolution} (resp.\ \emph{supersolution}) of $-\partial_tw+H(t,x,\nabla w)=0$ in $O$ if for every $\varphi\in C^1(O)$ and every local maximum (resp.\ minimum) point $P_0=(t_0,x_0)$ of $w-\varphi$,
\[
-\partial_t\varphi(P_0)+H(P_0,\nabla\varphi(P_0))\le0\qquad(\text{resp. }\ge0).
\]
A \emph{viscosity solution} is both. On a manifold $M$ the definition is applied in local charts; since a change of chart acts linearly on $\nabla\varphi$, convexity of $H$ in $p$ does not depend on the chart.
\end{definition}

\begin{lemma}[Superdifferential of a minimum]\label{lem:superdiff}
Let $w_1,w_2$ be $C^1$ near $P_0\in\R^m$ with $w_1(P_0)=w_2(P_0)$, and $w=\min(w_1,w_2)$. If $\varphi\in C^1$ and $w-\varphi$ has a local maximum at $P_0$, then $\nabla\varphi(P_0)\in\conv\{\nabla w_1(P_0),\nabla w_2(P_0)\}$.
\end{lemma}
\begin{proof}
For $v\in\R^m$ and small $s>0$,
\[
\varphi(P_0+sv)-\varphi(P_0)\ \ge\ w(P_0+sv)-w(P_0)=\min_i\{w_i(P_0+sv)-w_i(P_0)\}.
\]
Dividing by $s$ and letting $s\downarrow0$ yields $\ip{\nabla\varphi(P_0)}{v}\ge\min_i\ip{\nabla w_i(P_0)}{v}$ for every $v$. If $\nabla\varphi(P_0)$ did not belong to the compact convex set $K=\conv\{\nabla w_1(P_0),\nabla w_2(P_0)\}$, the separation theorem would give $v$ with $\ip{\nabla\varphi(P_0)}{v}<\min_{c\in K}\ip cv=\min_i\ip{\nabla w_i(P_0)}v$, a contradiction.
\end{proof}

\begin{proposition}[Minimum of classical solutions]\label{prop:minclassical}
Assume $p\mapsto H(t,x,p)$ is convex. If $w_1,w_2\in C^1(O)$ are classical solutions of $-\partial_tw+H(t,x,\nabla w)=0$ in $O$, then $w=\min(w_1,w_2)$ is a viscosity solution in $O$. The same holds on $\R\times M$ for a manifold $M$.
\end{proposition}
\begin{proof}
At points where $w_1\neq w_2$, $w$ coincides near the point with one of the classical solutions, and there is nothing to prove. Let $w_1(P_0)=w_2(P_0)$.

\emph{Subsolution.} If $w-\varphi$ has a local maximum at $P_0$, Lemma~\ref{lem:superdiff} applied in $\R^{1+n}$ gives $\lambda\in[0,1]$ with $(\partial_t\varphi,\nabla\varphi)(P_0)=\lambda(\partial_tw_1,\nabla w_1)(P_0)+(1-\lambda)(\partial_tw_2,\nabla w_2)(P_0)$. By convexity of $H$ in $p$,
\[
-\partial_t\varphi+H(P_0,\nabla\varphi)\le\lambda\bigl(-\partial_tw_1+H(P_0,\nabla w_1)\bigr)+(1-\lambda)\bigl(-\partial_tw_2+H(P_0,\nabla w_2)\bigr)=0 .
\]

\emph{Supersolution.} If $w-\varphi$ has a local minimum at $P_0$, then near $P_0$, $\varphi-\varphi(P_0)\le w-w(P_0)\le w_i-w_i(P_0)$ for $i=1,2$, so $w_i-\varphi$ has a local minimum at $P_0$ and $(\partial_t\varphi,\nabla\varphi)(P_0)=(\partial_tw_i,\nabla w_i)(P_0)$; the supersolution inequality then holds with equality. The manifold case follows by working in a chart.
\end{proof}

The next example makes concrete the remark in Section~\ref{subsec:viscosityhistory} that almost-everywhere solutions are not unique.

\begin{example}[Non-uniqueness of almost-everywhere solutions]\label{ex:nonunique}
Consider $\partial_tu+\frac12|\partial_xu|^2=0$ on $(0,\infty)\times\R$ with $u(0,x)=|x|$. This is the forward form $\partial_tu+H(\partial_xu)=0$, $H(p)=\frac12p^2$, whose viscosity solutions are defined as in Definition~\ref{def:viscosity} with $-\partial_t$ replaced by $\partial_t$.
\begin{enumerate}[label=(\alph*)]
\item $u_1(t,x)=|x|-t/2$ satisfies the equation at every point with $x\neq0$ but is not a viscosity solution.
\item $u_2(t,x)=\min_{y\in\R}\{|y|+\frac{(x-y)^2}{2t}\}$ equals $\frac{x^2}{2t}$ for $|x|\le t$ and $|x|-\frac t2$ for $|x|>t$. It belongs to $C^1((0,\infty)\times\R)$ and is a classical, hence viscosity, solution.
\end{enumerate}
\end{example}
\begin{proof}
(a) Away from $x=0$, $\partial_tu_1=-\frac12$ and $|\partial_xu_1|=1$. At $(t_0,0)$ the test function $\varphi(t,x)=-t/2$ satisfies $\varphi\le u_1$ with equality on $\{x=0\}$, so $u_1-\varphi$ has a local minimum at $(t_0,0)$; but $\partial_t\varphi+\frac12|\partial_x\varphi|^2=-\frac12<0$, violating the supersolution inequality.

(b) By symmetry take $x\ge0$. The minimiser satisfies $y\ge0$ (replacing $y$ by $|y|$ does not increase the objective), and on $y\ge0$ the objective $y+\frac{(x-y)^2}{2t}$ is strictly convex with derivative $1-\frac{x-y}t$. If $x\le t$ the minimum over $y\ge0$ is at $y=0$, with value $\frac{x^2}{2t}$; if $x>t$ it is at $y=x-t$, with value $x-\frac t2$. At $|x|=t$ the two expressions and their derivatives $(\partial_t,\partial_x)$, namely $(-\frac{x^2}{2t^2},\frac xt)$ and $(-\frac12,\sgn x)$, agree, so $u_2\in C^1$. In $|x|<t$: $-\frac{x^2}{2t^2}+\frac12\frac{x^2}{t^2}=0$; in $|x|>t$: $-\frac12+\frac12=0$. A $C^1$ classical solution is a viscosity solution, since if $u_2-\varphi$ has a local extremum at $P_0$ then $\nabla\varphi(P_0)=\nabla u_2(P_0)$.
\end{proof}

By the Hopf--Lax formula \cite[\S\S3.3, 10.3]{Evans}, $u_2$ is the value function of $\inf\{\int_0^t\frac12|\dot y|^2\dd s+|y(0)|:y(t)=x\}$ and the unique Lipschitz viscosity solution. The viscosity notion thus selects the value function among the many almost-everywhere solutions. The function $u_1$ fails because it has a convex kink; the kinks of value functions with convex Hamiltonians are concave, as in Proposition~\ref{prop:minclassical}. In infinite dimension the recurring obstacle is that the two ingredients of the comparison proof, local compactness and the Crandall--Ishii lemma, are no longer available \cite{CrandallLionsI,FabbriGozziSwiech}.

\section{Hamilton--Jacobi theory on Lie groups}\label{sec:lie}

Lie groups are the first departure from Euclidean space. The configuration space of a rigid body is $SO(3)$, that of a vehicle $SE(3)$, that of a formation of $N$ vehicles $SE(3)^N$, and that of a closed $N$-level quantum system $U(N)$. The group structure is non-abelian, but the algebra of functions on the group is commutative; in the terminology of this paper a Lie group is a commutative space. Left translation identifies every tangent space with the Lie algebra, so the costate is an element of $\mathfrak g^*$, and Jacobi's conjugate points become the cut locus of the group.

Throughout this section $G$ is a matrix Lie group, i.e.\ a closed subgroup of $GL(n,\R)$ or $GL(n,\C)$, with Lie algebra $\mathfrak g=\{X:e^{tX}\in G\ \forall t\}$. For $X\in\mathfrak g$ the left-invariant vector field is $\Xt(g)=gX$, and for $f\in C^1(G)$
\[
\Xt f(g)=\frac{\di}{\di s}f\bigl(g\,e^{sX}\bigr)\Big|_{s=0}.
\]
We write $\Ad_gX=gXg^{-1}$ and $\ad_XY=[X,Y]$.

\subsection{Kinematics}
The hat map $\hatt\cdot:\R^3\to\mathfrak{so}(3)$ is defined by $\hatt a\,b=a\times b$, with inverse $\vee$.

\begin{lemma}\label{lem:hat}
For $a,b\in\R^3$ and $R\in SO(3)$: (i) $[\hatt a,\hatt b]=\widehat{a\times b}$; (ii) $R\hatt aR^\T=\widehat{Ra}$; (iii) if $|n|=1$ and $\theta\in\R$, then $\exp(\theta\hatt n)=I+\sin\theta\,\hatt n+(1-\cos\theta)\hatt n^2$ (Rodrigues' formula); (iv) $\tr(\hatt a\hatt b)=-2\,a\cdot b$.
\end{lemma}
\begin{proof}
(i) $[\hatt a,\hatt b]c=a\times(b\times c)-b\times(a\times c)=(a\times b)\times c$ by the Jacobi identity for the cross product. (ii) $R\hatt aR^\T c=R(a\times R^\T c)=(Ra)\times c$, because $R$ preserves the cross product ($\det R=1$). (iii) For $|n|=1$, $\hatt n^3c=n\times(n\times(n\times c))=-n\times c$, so $\hatt n^{2k+1}=(-1)^k\hatt n$ and $\hatt n^{2k+2}=(-1)^k\hatt n^2$ for $k\ge0$; summing the exponential series gives the sine and cosine series. (iv) $\hatt a\hatt b\,c=a\times(b\times c)=b(a\cdot c)-c(a\cdot b)$, whose trace is $a\cdot b-3a\cdot b=-2a\cdot b$.
\end{proof}

Every $R\in SO(3)$ is of the form $\exp(\theta\hatt n)$ with $\theta\in[0,\pi]$ and $|n|=1$ (Euler's theorem). By Lemma~\ref{lem:hat}(iii), $\tr R=1+2\cos\theta$, so the rotation angle
\begin{equation}\label{eq:angle}
\theta(R)=\arccos\frac{\tr R-1}2\in[0,\pi]
\end{equation}
is well defined and continuous. For $\theta(R)\in(0,\pi)$ the axis $n$ is unique and $\log R:=\theta\hatt n$; for $\theta(R)=\pi$ exactly two axes $\pm n$ occur.

Non-commuting control directions generate motion in new directions.

\begin{lemma}[Commutator motion]\label{lem:commutator}
For $X,Y\in\mathfrak g$, $e^{tX}e^{tY}e^{-tX}e^{-tY}=I+t^2[X,Y]+O(t^3)$ as $t\to0$.
\end{lemma}
\begin{proof}
Write each factor as $I+ta_i+\frac{t^2}2a_i^2+O(t^3)$ with $(a_1,a_2,a_3,a_4)=(X,Y,-X,-Y)$. The product equals $I+t\sum_ia_i+t^2\bigl(\frac12\sum_ia_i^2+\sum_{i<j}a_ia_j\bigr)+O(t^3)$. Here $\sum_ia_i=0$, $\frac12\sum_ia_i^2=X^2+Y^2$, and $\sum_{i<j}a_ia_j=XY-X^2-XY-YX-Y^2+XY=XY-YX-X^2-Y^2$. The $t^2$-coefficient is therefore $[X,Y]$.
\end{proof}

Lemma~\ref{lem:commutator} is the mechanism by which brackets of control directions become directions of motion. The following classical results are used only for orientation.

\begin{theorem}[Chow \cite{Chow}, Rashevskii \cite{Rashevskii}; Jurdjevic--Sussmann \cite{JurdjevicSussmann}]\label{thm:chow}
Consider $\dot g=g\bigl(f+\sum_{j=1}^mu_jX_j\bigr)$ on a connected matrix Lie group with $f,X_j\in\mathfrak g$, $u\in\R^m$. \textup{(i)} If $f=0$ and the Lie algebra generated by $X_1,\dots,X_m$ is $\mathfrak g$, the system is controllable. \textup{(ii)} If $G$ is compact and the Lie algebra generated by $f,X_1,\dots,X_m$ is $\mathfrak g$, the system is controllable.
\end{theorem}

\subsection{Stochastic dynamics on matrix Lie groups}
Let $\xi_0:G\times U\to\mathfrak g$ be bounded, measurable, and Lipschitz in $g$ uniformly in $a$ (with respect to the matrix norm), and let $\sigma_1,\dots,\sigma_m\in\mathfrak g$ be constant. For a progressively measurable $U$-valued control $u$, consider the Stratonovich equation in $M_n$:
\begin{equation}\label{eq:groupSDE}
\di g_s=g_s\,\xi_0(g_s,u_s)\dd s+\sum_{k=1}^mg_s\sigma_k\circ\di W^k_s,\qquad g_t=g\in G .
\end{equation}
It is equivalent to the It\^o equation $\di g=g\bigl(\xi_0(g,u)+\frac12\sum_k\sigma_k^2\bigr)\di s+\sum_kg\sigma_k\dd W^k$, whose coefficients are Lipschitz on bounded subsets of $M_n$. When $G$ is compact (or, more generally, when the solution stays in $G$) it has a unique strong solution, and the solution stays in $G$ because the vector fields are tangent to $G$ \cite[Ch.~1]{Hsu}, \cite[Ch.~V]{IkedaWatanabe}.

\begin{proposition}[Generator]\label{prop:generator}
Let $G$ be compact and $F\in C^{1,2}([0,T]\times G)$. Along a solution of \eqref{eq:groupSDE},
\[
\di F(s,g_s)=\Bigl(\partial_sF+\widetilde{\xi_0}F+\frac12\sum_k\widetilde{\sigma_k}^{\,2}F\Bigr)(s,g_s)\dd s+\sum_k\widetilde{\sigma_k}F(s,g_s)\dd W^k_s,
\]
where $\widetilde{\xi_0}F(s,g):=\frac{\di}{\di r}F\bigl(s,g\,e^{r\xi_0(g,u_s)}\bigr)\big|_{r=0}$.
\end{proposition}
\begin{proof}
Since $G$ is a closed embedded submanifold of $M_n$, $F$ extends to $\bar F\in C^{1,2}_c([0,T]\times M_n)$ with $\bar F=F$ on $[0,T]\times G$ (extension lemma for closed submanifolds, e.g.\ via a tubular neighbourhood). The It\^o form of \eqref{eq:groupSDE} follows from $g\sigma_k\circ\di W^k=g\sigma_k\dd W^k+\frac12\di\ip{g\sigma_k}{W^k}$ and $\di\ip{g\sigma_k}{W^k}_s=g_s\sigma_k\sigma_k\dd s$. By It\^o's formula in $M_n$,
\[
\di\bar F=\Bigl(\partial_s\bar F+D\bar F[g\xi_0]+\tfrac12\sum_kD\bar F[g\sigma_k^2]+\tfrac12\sum_kD^2\bar F[g\sigma_k,g\sigma_k]\Bigr)\di s+\sum_kD\bar F[g\sigma_k]\dd W^k .
\]
For $X\in\mathfrak g$ and $g\in G$, $r\mapsto ge^{rX}\in G$, so $\Xt F(g)=D\bar F(g)[gX]$ and $\Xt^2F(g)=\frac{\di^2}{\di r^2}\bar F(ge^{rX})|_{r=0}=D^2\bar F(g)[gX,gX]+D\bar F(g)[gX^2]$. Substituting gives the claim.
\end{proof}

\subsection{Verification on compact groups}
Let $G$ be compact and let $\ell:G\times U\to\R$ and $\Phi:G\to\R$ be bounded and measurable. Admissible pairs are progressively measurable controls $u$ with the strong solution of \eqref{eq:groupSDE}. For $W\in C^{1,2}([0,T]\times G)$ define
\begin{gather*}
G(s,g,a)=\partial_sW(s,g)+\widetilde{\xi_0(\cdot,a)}W(s,g)+\frac12\sum_k\widetilde{\sigma_k}^{\,2}W(s,g),\\
\widetilde{\xi_0(\cdot,a)}W(s,g)=\frac{\di}{\di r}W\bigl(s,ge^{r\xi_0(g,a)}\bigr)\Big|_{r=0}.
\end{gather*}

\begin{theorem}[Verification on compact Lie groups]\label{thm:compactverif}
$(W,G)$ is a Dynkin pair. Consequently, if $W(T,\cdot)=\Phi$ and
\[
-\partial_tW=\inf_{a\in U}\Bigl\{\ell(g,a)+\widetilde{\xi_0(\cdot,a)}W+\frac12\sum_k\widetilde{\sigma_k}^{\,2}W\Bigr\}\qquad\text{on }[0,T]\times G,
\]
then $W\le V$; and if a measurable selection $k(s,g)$ of the minimiser yields an admissible closed loop, then the feedback $u^*_s=k(s,g_s)$ is optimal and $W=V$.
\end{theorem}
\begin{proof}
By Proposition~\ref{prop:generator}, $W(T,g_T)-W(t,g)=\int_t^TG(s,g_s,u_s)\dd s+\sum_k\int_t^T\widetilde{\sigma_k}W(s,g_s)\dd W^k_s$. On the compact set $[0,T]\times G$, $\widetilde{\sigma_k}W$ is bounded, so the stochastic integrals are martingales with zero mean, and $G$ is bounded because $\xi_0$ and $DW$ are bounded. Taking expectations gives the Dynkin identity. The remaining claims are Theorem~\ref{thm:abstract} and Corollary~\ref{cor:feedback}.
\end{proof}

For quadratic costs the minimisation can be carried out explicitly, which gives the group analogue of the linear--quadratic regulator (Example~\ref{ex:lqr}).

\begin{corollary}[Quadratic cost and geometric feedback]\label{cor:quadratic}
Let $U=\R^m$, $\xi_0(g,a)=f+\sum_ja_jX_j$ with $f,X_j\in\mathfrak g$, $\ell(g,a)=q(g)+\frac12a^\T Ra$ with $R$ symmetric positive definite and $q$ bounded and continuous, and let admissible controls be progressively measurable with $\E\int_t^T|u_s|^2\dd s<\infty$. \textup{(}For such $u$, \eqref{eq:groupSDE} has a unique strong solution, its coefficients being Lipschitz in $g$ with a square-integrable random Lipschitz constant, and Proposition~\ref{prop:generator} applies with the same proof.\textup{)} Let $W\in C^{1,2}([0,T]\times G)$, $W(T)=\Phi$, solve
\[
\partial_tW+\widetilde fW+\frac12\sum_k\widetilde{\sigma_k}^{\,2}W+q-\frac12(\Xt W)^\T R^{-1}(\Xt W)=0,\qquad \Xt W:=(\Xt_1W,\dots,\Xt_mW)^\T .
\]
Then $W=V$ and $u^*(s,g)=-R^{-1}\Xt W(s,g)$ is an optimal feedback.
\end{corollary}
\begin{proof}
The Dynkin property holds as in Theorem~\ref{thm:compactverif}: now $G(s,g,a)=\partial_sW+\widetilde fW+\sum_ja_j\Xt_jW+\frac12\sum_k\widetilde{\sigma_k}^{\,2}W$ is affine in $a$ with bounded coefficients, so $\E\int|G|<\infty$ for square-integrable controls. Completing the square and using the equation,
\[
G(s,g,a)+\ell(g,a)=\tfrac12\bigl(a-u^*(s,g)\bigr)^\T R\bigl(a-u^*(s,g)\bigr)\ \ge\ 0,
\]
with equality if and only if $a=u^*(s,g)$. Since $W\in C^{1,2}$, $u^*(s,\cdot)$ is $C^1$ on the compact group $G$, hence Lipschitz uniformly in $s$, so the closed-loop equation has a unique strong solution and the resulting control is bounded, hence admissible. Theorem~\ref{thm:abstract} concludes the proof.
\end{proof}

\subsection{Sub-Riemannian geometry}
The simplest group in which brackets generate new directions is the Heisenberg group $\mathbb H^1$, i.e.\ $\R^3$ with horizontal fields $X_1=\partial_x-\frac y2\partial_z$, $X_2=\partial_y+\frac x2\partial_z$ and $[X_1,X_2]=\partial_z$. A horizontal curve from the origin to $(0,0,z)$ projects to a closed planar curve enclosing algebraic area $z$, so by the isoperimetric inequality the sub-Riemannian distance is $d_{SR}\bigl(0,(0,0,z)\bigr)=2\sqrt{\pi|z|}$, attained by lifts of circles: Dido's problem reappears as a problem of optimal control. The normal extremals of the maximum principle project to circles, which are the characteristics of the degenerate Hamilton--Jacobi equation $\partial_tS+\frac12(X_1S)^2+\frac12(X_2S)^2=0$ \cite{Montgomery,ABB}.

\subsection{Minimum-energy attitude steering on \texorpdfstring{$SO(3)$}{SO(3)}}
We now solve completely a Hamilton--Jacobi problem on a compact non-abelian group, including the cut locus, where the value function fails to be differentiable. Equip $SO(3)$ with the left-invariant (in fact bi-invariant) Riemannian metric $\ip{R\hatt\omega_1}{R\hatt\omega_2}=\omega_1\cdot\omega_2$. The length of an absolutely continuous curve with $\dot R=R\hatt\omega$ is $\int|\omega|$. For $F\in C^1$ the left-trivialised gradient $\nabla F(R)\in\R^3$ is defined by $\frac{\di}{\di s}F(Re^{s\hatt\eta})|_{s=0}=\nabla F(R)\cdot\eta$, and $|\nabla F|$ is the Riemannian norm of the gradient.

\begin{lemma}[Smoothness and gradient of the rotation angle]\label{lem:angle}
\textup{(i)} On $\{0<\theta(R)<\pi\}$, $\theta$ is smooth and $\nabla\theta(R)=n(R)$, the unit rotation axis; in particular $|\nabla\theta|=1$ and $\nabla(\frac12\theta^2)=\log(R)^\vee$. \textup{(ii)} $\theta^2$ is real-analytic on $\{\theta<\pi\}$, including at $R=I$. \textup{(iii)} Let $R_0$ satisfy $\theta(R_0)=\pi$. There are a neighbourhood $\mathcal N$ of $R_0$ and smooth functions $\Theta_1,\Theta_2$ on $\mathcal N$ with $\theta=\min(\Theta_1,\Theta_2)$, $\Theta_1+\Theta_2=2\pi$, $\Theta_i(R_0)=\pi$ and $|\nabla\Theta_i|=1$ on $\mathcal N$. \textup{(iv)} $\theta$ is Lipschitz, and for every absolutely continuous curve $R(\cdot)$ with $\dot R=R\hatt\omega$, $\omega\in L^1$, one has $|\frac{\di}{\di s}\theta(R(s))|\le|\omega(s)|$ for a.e.\ $s$.
\end{lemma}
\begin{proof}
(i) Write $c(R)=\frac{\tr R-1}2=\cos\theta$. For $R=\exp(\theta\hatt n)$ and $\eta\in\R^3$, $\frac{\di}{\di s}\tr(Re^{s\hatt\eta})|_0=\tr(R\hatt\eta)$. By Lemma~\ref{lem:hat}(iii),(iv), $\tr(R\hatt\eta)=\sin\theta\,\tr(\hatt n\hatt\eta)+(1-\cos\theta)\tr(\hatt n^2\hatt\eta)=-2\sin\theta\,n\cdot\eta$, because $\tr\hatt\eta=0$ and $\hatt n^2$ is symmetric while $\hatt\eta$ is antisymmetric. Since $\arccos$ is smooth on $(-1,1)$ with derivative $-1/\sin\theta$ at $\cos\theta$, $\nabla\theta\cdot\eta=-\frac1{\sin\theta}\cdot\frac{-2\sin\theta\,n\cdot\eta}2=n\cdot\eta$. Smoothness of $n$ follows from $\hatt n=(R-R^\T)/(2\sin\theta)$.

(ii) $\theta^2=h(c)$ with $h(c)=\arccos(c)^2$, and $h'(c)=-2\theta/\sin\theta$ with $c=\cos\theta$. The function $\theta\mapsto\theta/\sin\theta$ is even and analytic on $(-\pi,\pi)$, hence an analytic function of $\theta^2$; and $\theta^2\mapsto c=\cos\theta=\sum_k(-1)^k(\theta^2)^k/(2k)!$ is analytic with nonzero derivative $-\frac12$ at $\theta^2=0$, hence analytically invertible near $c=1$. Thus $h'$, and so $h$, is analytic near $c=1$; analyticity for $c\in(-1,1)$ is clear. Composition with the polynomial $c(R)$ gives (ii).

(iii) Let $\varpi:S^3\to SO(3)$ be the double covering by unit quaternions $q=(q_0,\vec q)$; it is a local diffeomorphism and $\tr\varpi(q)=4q_0^2-1$ \cite[\S2.3]{MLS}. Then $\cos\theta=2q_0^2-1$, i.e.\ $\theta(\varpi(q))=2\arccos|q_0|$. Choose $\bar q$ with $\varpi(\bar q)=R_0$ (so $\bar q_0=0$), a neighbourhood $\mathcal N$ of $R_0$ and a smooth local inverse $\varsigma:\mathcal N\to S^3$ with $\varsigma(R_0)=\bar q$ and $|q_0\circ\varsigma|<1$ on $\mathcal N$. Put $\Theta_1=2\arccos(q_0\circ\varsigma)$ and $\Theta_2=2\arccos(-q_0\circ\varsigma)=2\pi-\Theta_1$. Both are smooth on $\mathcal N$, equal $\pi$ at $R_0$, and $\min(\Theta_1,\Theta_2)=2\arccos|q_0\circ\varsigma|=\theta$. Shrinking $\mathcal N$ we may assume $0<\theta$ and $0<\Theta_i<2\pi$ on $\mathcal N$. On the open set $\{q_0\circ\varsigma>0\}$ we have $\Theta_1=\theta\in(0,\pi)$, hence $|\nabla\Theta_1|=1$ by (i); on $\{q_0\circ\varsigma<0\}$, $\Theta_1=2\pi-\theta$ with $\theta\in(0,\pi)$, and again $|\nabla\Theta_1|=1$. The complement of these two sets is $\mathcal N\cap\{\theta=\pi\}$, and $\{\theta=\pi\}=\{2nn^\T-I:|n|=1\}$ is the image of $S^2$ under a smooth map, hence has empty interior in the three-dimensional manifold $SO(3)$. By continuity of $\nabla\Theta_1$, $|\nabla\Theta_1|=1$ on all of $\mathcal N$; the same holds for $\Theta_2=2\pi-\Theta_1$.

(iv) Near any $R$ with $0<\theta(R)<\pi$, $\theta$ is smooth with unit gradient; near $\theta=\pi$ it is the minimum of two smooth functions with unit gradient; near $R=I$, $\theta(R)=|\log(R)^\vee|$ with $\log$ a local diffeomorphism. Hence $\theta$ is locally Lipschitz, and Lipschitz by compactness, so $s\mapsto\theta(R(s))$ is absolutely continuous. Let $s$ be a point where $\theta\circ R$ and $R$ are differentiable and $\dot R(s)=R(s)\hatt\omega(s)$. If $0<\theta(R(s))<\pi$, the chain rule gives $|(\theta\circ R)'(s)|=|n\cdot\omega(s)|\le|\omega(s)|$. If $\theta(R(s))=\pi$, then $\theta\circ R\le\Theta_i\circ R$ near $s$ with equality at $s$, and $\Theta_i\circ R$ is differentiable at $s$; a differentiable function lying above another differentiable function and touching it at $s$ has the same derivative there, so $(\theta\circ R)'(s)=(\Theta_i\circ R)'(s)=\nabla\Theta_i\cdot\omega(s)$, which is bounded by $|\omega(s)|$. On the set $\{s:\theta(R(s))=0\}$ the absolutely continuous function $\theta\circ R$ attains its minimum, so its derivative vanishes wherever it exists.
\end{proof}

\begin{theorem}[Minimum-energy attitude steering]\label{thm:attitude}
For $t<T$ and $R\in SO(3)$ let
\[
V(t,R)=\inf\Bigl\{\int_t^T\tfrac12|\omega_s|^2\dd s:\ \omega\in L^2(t,T;\R^3),\ \dot R_s=R_s\hatt\omega_s,\ R_t=R,\ R_T=I\Bigr\}.
\]
Then:
\begin{enumerate}[label=\textup{(\roman*)}]
\item $V(t,R)=\dfrac{\theta(R)^2}{2(T-t)}$, and the Riemannian distance satisfies $d(R,I)=\theta(R)$.
\item On $\{(t,R):t<T,\ \theta(R)<\pi\}$, $V$ is real-analytic and a classical solution of $-\partial_tV+\frac12|\nabla V|^2=0$. The feedback $\omega^*(t,R)=-\nabla V(t,R)=-\frac{\log(R)^\vee}{T-t}$ is optimal: from $(t,R)$ it generates $R_s=R\exp\bigl(-\frac{s-t}{T-t}\log R\bigr)$.
\item $V$ is a viscosity solution of $-\partial_tV+\frac12|\nabla V|^2=0$ on $(-\infty,T)\times SO(3)$. On the cut locus $\{\theta=\pi\}$, $V$ is not differentiable.
\end{enumerate}
\end{theorem}
\begin{proof}
(i) \emph{Lower bound.} For admissible $\omega$, Lemma~\ref{lem:angle}(iv) gives $\theta(R)=\theta(R_t)-\theta(R_T)\le\int_t^T|\omega_s|\dd s$; so $d(R,I)\ge\theta(R)$ and, by Cauchy--Schwarz, $\theta(R)^2\le(T-t)\int_t^T|\omega|^2$, i.e.\ $\int_t^T\frac12|\omega|^2\ge\frac{\theta^2}{2(T-t)}$. \emph{Upper bound.} Write $R=\exp(\theta\hatt n)$ with $|n|=1$, $\theta=\theta(R)$ (possible for every $R$, including $\theta=\pi$). The constant control $\omega\equiv-\theta n/(T-t)$ yields $R_s=\exp\bigl((1-\frac{s-t}{T-t})\theta\hatt n\bigr)$, since $\exp(a\hatt n)\exp(b\hatt n)=\exp((a+b)\hatt n)$; thus $R_T=I$, the cost is $\frac{\theta^2}{2(T-t)}$ and the length is $\theta$. Hence $V=\frac{\theta^2}{2(T-t)}$ and $d(R,I)=\theta(R)$.

(ii) Analyticity follows from Lemma~\ref{lem:angle}(ii). By Lemma~\ref{lem:angle}(i), $\nabla V=\frac{\log(R)^\vee}{T-t}$, so $|\nabla V|^2=\frac{\theta^2}{(T-t)^2}=2\partial_tV$ (also at $R=I$, where both vanish). Along $R_s=R\exp(-\tau\log R)$, $\tau=\frac{s-t}{T-t}$, one has $\log R_s=(1-\tau)\log R$ and therefore $\omega^*(s,R_s)=-\frac{(1-\tau)\log(R)^\vee}{T-s}=-\frac{\log(R)^\vee}{T-t}$, which is exactly the constant optimal control of (i). Equivalently, this is Corollary~\ref{cor:feedback} with the Dynkin pair of Proposition~\ref{prop:classicalverif} on the invariant set $\{\theta<\pi\}$.

(iii) On $\{\theta<\pi\}$, $V$ is a classical solution. Let $\theta(R_0)=\pi$, $t_0<T$, and take $\mathcal N,\Theta_1,\Theta_2$ from Lemma~\ref{lem:angle}(iii). On $(-\infty,T)\times\mathcal N$, $V=\min(V_1,V_2)$ with $V_i=\frac{\Theta_i^2}{2(T-t)}$ smooth (note that $\Theta_i>0$ on $\mathcal N$ after shrinking it), and
\[
-\partial_tV_i+\tfrac12|\nabla V_i|^2=-\frac{\Theta_i^2}{2(T-t)^2}+\frac{\Theta_i^2|\nabla\Theta_i|^2}{2(T-t)^2}=0 .
\]
The Hamiltonian $H(R,p)=\frac12|p|^2$ is convex in $p$, so Proposition~\ref{prop:minclassical} shows that $V$ is a viscosity solution near $(t_0,R_0)$. Finally, at $R_0$ the gradients $\nabla V_i=\frac{\Theta_i\nabla\Theta_i}{T-t}=\frac{\pi\nabla\Theta_i}{T-t}$ are opposite and nonzero ($\nabla\Theta_2=-\nabla\Theta_1$, $|\nabla\Theta_1|=1$). If $V(t_0,\cdot)$ were differentiable at $R_0$, then, since $V_i-V\ge0$ with equality at $R_0$, we would have $\nabla V=\nabla V_1=\nabla V_2$ there, a contradiction.
\end{proof}

\begin{remark}\label{rem:attitude}
By the comparison principle for first-order equations on compact Riemannian manifolds \cite{AzagraFerreraLopez}, for every $t_0<T$ the function $V$ is the unique viscosity solution on $(-\infty,t_0]\times SO(3)$ with terminal datum $V(t_0,\cdot)$. Theorem~\ref{thm:attitude} illustrates on a compact group the phenomenon seen in Example~\ref{ex:nonunique} and anticipated by Jacobi: the value function is smooth away from the cut locus (the set of points joined to $I$ by more than one minimising geodesic, here the rotations by $\pi$), and the viscosity notion governs it there.
\end{remark}

\subsection{Filtering on Lie groups}
When the attitude is not measured directly, the information state is the conditional law of $g_t$ on the group. Let the signal solve \eqref{eq:groupSDE} and let $\di Y_s=h(g_s)\dd s+\di B_s$ in $\R^d$, with $h\in C(G;\R^d)$ and $B$ a Brownian motion independent of $W$; let $\cY_s=\sigma(Y_r:r\le s)$.

\begin{theorem}[Duncan \cite{Duncan77}; see \cite{BainCrisan} for the general Markov case]\label{thm:duncan}
For $f\in C^2(G)$ and $\cY$-adapted controls, the conditional expectation $\pi_s(f)=\E[f(g_s)\mid\cY_s]$ satisfies the Kushner--Stratonovich equation
\[
\di\pi_s(f)=\pi_s(\cL^{u_s}f)\dd s+\bigl(\pi_s(hf)-\pi_s(h)\pi_s(f)\bigr)\cdot\bigl(\di Y_s-\pi_s(h)\dd s\bigr),
\]
with $\cL^af=\widetilde{\xi_0(\cdot,a)}f+\frac12\sum_k\widetilde{\sigma_k}^{\,2}f$.
\end{theorem}

The group structure also makes estimation errors autonomous, which is the basis of invariant filtering.

\begin{proposition}[Autonomy of invariant errors]\label{prop:invariant}
Let $\dot g=g\xi_t$ and $\dot{\hat g}=\hat g\xi_t$ with a common known input $\xi_t\in\mathfrak g$. Then the left error $\eta=g^{-1}\hat g$ satisfies $\dot\eta=\eta\xi_t-\xi_t\eta$, and the right error $\eta^r=\hat gg^{-1}$ is constant. Neither depends on the trajectory $g$.
\end{proposition}
\begin{proof}
$\frac{\di}{\di t}g^{-1}=-g^{-1}\dot gg^{-1}=-\xi_tg^{-1}$. Hence $\dot\eta=-\xi_tg^{-1}\hat g+g^{-1}\hat g\xi_t=\eta\xi_t-\xi_t\eta$, and $\dot\eta^r=\hat g\xi_tg^{-1}-\hat g\xi_tg^{-1}=0$.
\end{proof}

Barrau and Bonnabel \cite{BarrauBonnabel} showed that for group-affine dynamics the invariant error is autonomous and the logarithm of the error evolves exactly linearly, which yields local stability of the invariant extended Kalman filter around arbitrary trajectories; see also \cite{BonnabelMartinRouchon,MahonyHamelPflimlin} and, for the feedback particle filter on matrix Lie groups, \cite{ZhangTaghvaeiMehta,YangMehtaMeyn}.
\subsection{Notes and literature}
Geometric control on Lie groups originates with Brockett \cite{Brockett72,Brockett82,Brockett83} and Jurdjevic--Sussmann \cite{JurdjevicSussmann}; see \cite{Jurdjevic,AgrachevSachkov,Coron,BulloLewis}. Sub-Riemannian geometry is treated in \cite{Montgomery,ABB}; Gaveau \cite{Gaveau} computed the heat kernel on $\mathbb H^1$. Viscosity solutions on the Heisenberg group, defined through horizontal jets, are studied in \cite{Bieske}, and Hopf--Lax formulas in Carnot--Carath\'eodory spaces in \cite{Dragoni}. Partially observed control on $G$ lifts dynamic programming to $\cP(G)$, which is treated in Section~\ref{sec:measures}; the corresponding comparison theory is open (Open problem~\ref{op:group}). Unitary quantum control is control on $U(N)$ \cite{KhanejaBrockettGlaser,DAlessandro}; see Section~\ref{sec:cstar}.

\section{Hamilton--Jacobi theory in Hilbert spaces}\label{sec:hilbert}

The second departure is to infinite dimension. The state of a fluid is a velocity field and the information state of a filter is a measure or a density, so the Hamilton--Jacobi--Bellman equation becomes a nonlinear partial differential equation in infinitely many variables. In this setting the gap between necessary and sufficient conditions, already visible to Jacobi, is widest, and it is here that Crandall and Lions began the infinite-dimensional theory of viscosity solutions.

\subsection{Setting and quoted results}
Let $H,K$ be separable Hilbert spaces, $A:D(A)\subset H\to H$ the generator of a $C_0$-semigroup $e^{tA}$, $W$ a cylindrical Wiener process on $K$, and $U$ a metric space. We consider
\begin{equation}\label{eq:SEE}
\di X_s=\bigl(AX_s+F(X_s,u_s)\bigr)\di s+\Sigma(X_s,u_s)\dd W_s,\qquad X_t=x\in H,
\end{equation}
with mild solutions $X_s=e^{(s-t)A}x+\int_t^se^{(s-r)A}F(X_r,u_r)\dd r+\int_t^se^{(s-r)A}\Sigma(X_r,u_r)\dd W_r$.

If $F$ is Lipschitz in $x$ uniformly in $u$ and $\Sigma$ is Lipschitz from $H$ into the Hilbert--Schmidt operators $L_2(K,H)$ uniformly in $u$, then for every progressively measurable control \eqref{eq:SEE} has a unique mild solution with $\sup_s\E|X_s|^p<\infty$ for all $p\ge2$ \cite[Ch.~7]{DaPratoZabczyk}.

The formal Hamilton--Jacobi--Bellman equation is
\begin{equation}\label{eq:HJBhilbert}
-\partial_tV=\inf_{u\in U}\Bigl\{\ell(x,u)+\ip{Ax+F(x,u)}{DV}+\tfrac12\tr\bigl(\Sigma\Sigma^*(x,u)D^2V\bigr)\Bigr\},\qquad V(T)=\Phi .
\end{equation}
Its difficulties are the unbounded term $\ip{Ax}{DV}$, the lack of local compactness of $H$, the trace term, and, for fluid models, the non-Lipschitz nonlinearity. Crandall and Lions \cite{CrandallLionsI,CrandallLionsIV,CrandallLionsVII} introduced $B$-continuous viscosity solutions to handle the unbounded term. With $B$ bounded, positive and self-adjoint, $A^*B$ bounded and $-A^*B+c_0B\ge I$, one uses the weaker norm $|x|_{-1}^2=\ip{Bx}x$, test functions $\varphi+h(|x|)$ with $D\varphi\in D(A^*)$, and the inequality $\ip{Ax}x\le0$ in place of the undefined term.

Under standard Lipschitz and continuity hypotheses on $F,\Sigma,\ell,\Phi$, with $\Sigma\Sigma^*$ of trace class in the second-order case, the value function of \eqref{eq:SEE} is the unique $B$-continuous viscosity solution of \eqref{eq:HJBhilbert} in the class of functions with prescribed growth (Crandall--Lions; \'Swi\k{e}ch \cite{Swiech94}; see \cite[Ch.~3]{FabbriGozziSwiech}).

Mild solutions through smoothing semigroups \cite{CannarsaDaPrato,Gozzi95} and backward SDEs \cite{FuhrmanTessitore} provide differentiable value functions and feedback laws under nondegeneracy or structure conditions. The linear--quadratic case is governed by an operator Riccati equation \cite{BDDM}, the infinite-dimensional form of Example~\ref{ex:lqr}.

\subsection{The Navier--Stokes equations: estimates}
The Navier--Stokes nonlinearity is neither Lipschitz nor monotone, and the estimates of this subsection take the place of those properties. Let $O\subset\R^2$ be a bounded Lipschitz domain. Let $H$ be the closure in $L^2(O)^2$ of $\cV=\{v\in C_c^\infty(O)^2:\operatorname{div}v=0\}$ and $V$ the closure of $\cV$ in $H^1_0(O)^2$, with norms $|v|=\nrm v_{L^2}$ and $\nrm v=\nrm{\nabla v}_{L^2}$; $V^*$ is the dual of $V$, and $V\subset H\subset V^*$. Let $A$ be the Stokes operator, $\ip{Au}v=\int\nabla u:\nabla v$, and
\[
b(u,v,w)=\sum_{i,j=1}^2\int_Ou_i\,\partial_iv_j\,w_j\dd x,\qquad \ip{B(u,v)}w=b(u,v,w).
\]

\begin{lemma}[Ladyzhenskaya]\label{lem:ladyzhenskaya}
For $f\in H^1_0(O)$, $\nrm f_{L^4}^4\le2|f|^2\nrm{\nabla f}^2$; for $v\in H^1_0(O)^2$, $\nrm v_{L^4}^2\le2|v|\,\nrm{\nabla v}$.
\end{lemma}
\begin{proof}
Extending by zero we may take $f\in C_c^\infty(\R^2)$; the general case follows by density, since both sides are continuous on $H^1(\R^2)$ (the left side by the inequality itself applied to differences). For each $(x_1,x_2)$, $f^2(x_1,x_2)\le\int_\R|\partial_1(f^2)|(s,x_2)\dd s=:g_1(x_2)$ and $f^2(x_1,x_2)\le g_2(x_1):=\int_\R|\partial_2(f^2)|(x_1,s)\dd s$. Hence
\[
\int f^4\le\iint g_1(x_2)g_2(x_1)\dd x_1\dd x_2=\nrm{\partial_1(f^2)}_{L^1}\nrm{\partial_2(f^2)}_{L^1}\le4|f|^2\nrm{\partial_1f}\,\nrm{\partial_2f}\le2|f|^2\nrm{\nabla f}^2 .
\]
For $v=(v_1,v_2)$: $\int(v_1^2+v_2^2)^2\le2\int(v_1^4+v_2^4)\le4\bigl(|v_1|^2\nrm{\nabla v_1}^2+|v_2|^2\nrm{\nabla v_2}^2\bigr)\le4|v|^2\nrm{\nabla v}^2$.
\end{proof}

\begin{lemma}[Trilinear form]\label{lem:trilinear}
For $u\in V$ and $v,w\in H^1_0(O)^2$: \textup{(i)} $b(u,v,w)=-b(u,w,v)$, in particular $b(u,v,v)=0$; \textup{(ii)} $|b(u,v,w)|\le\nrm u_{L^4}\nrm v\,\nrm w_{L^4}$; \textup{(iii)} $\nrm{B(u,u)}_{V^*}\le2|u|\,\nrm u$.
\end{lemma}
\begin{proof}
(i) For $u\in\cV$ and smooth compactly supported $v,w$, $b(u,v,w)+b(u,w,v)=\int u_i\partial_i(v_jw_j)=-\int(\operatorname{div}u)\,v\cdot w=0$; both sides are continuous on $V\times H^1_0\times H^1_0$ by (ii) and $H^1_0\subset L^4$, so the identity extends. (ii) is H\"older's inequality with exponents $(4,2,4)$. (iii) By (i), (ii) and Lemma~\ref{lem:ladyzhenskaya}, $|b(u,u,w)|=|b(u,w,u)|\le\nrm u_{L^4}^2\nrm w\le2|u|\,\nrm u\,\nrm w$.
\end{proof}

\begin{lemma}[Local monotonicity]\label{lem:localmonotone}
Let $\mathcal F(u)=-\nu Au-B(u,u)$, $\nu>0$, $\rho>0$. For $u\in V$ and $v\in V$ with $\nrm v_{L^4}\le\rho$, and $w=u-v$,
\[
\ip{\mathcal F(u)-\mathcal F(v)}w\ \le\ \frac{27\rho^4}{64\nu^3}\,|w|^2 .
\]
\end{lemma}
\begin{proof}
By trilinearity, $b(u,u,w)-b(v,v,w)=b(w,u,w)+b(v,w,w)=b(w,v,w)+b(w,w,w)=b(w,v,w)$, using Lemma~\ref{lem:trilinear}(i) twice. Hence $\ip{\mathcal F(u)-\mathcal F(v)}w=-\nu\nrm w^2-b(w,v,w)$ and, by Lemmas~\ref{lem:trilinear} and~\ref{lem:ladyzhenskaya},
\[
|b(w,v,w)|=|b(w,w,v)|\le\nrm w_{L^4}\nrm w\,\rho\le\sqrt2\,\rho\,|w|^{1/2}\nrm w^{3/2}.
\]
Young's inequality $\alpha\beta\le\frac34\alpha^{4/3}+\frac14\beta^4$ with $\alpha=(\frac{4\nu}3)^{3/4}\nrm w^{3/2}$ and $\beta=(\frac{4\nu}3)^{-3/4}\sqrt2\,\rho\,|w|^{1/2}$ gives $|b(w,v,w)|\le\nu\nrm w^2+\frac14\cdot\frac{27}{64\nu^3}\cdot4\rho^4|w|^2$, which proves the claim.
\end{proof}

The local monotonicity property is due to Menaldi and Sritharan \cite{MenaldiSritharan}; Lemma~\ref{lem:localmonotone} gives it with an explicit constant. It replaces global monotonicity, which fails for $\mathcal F$, in the Minty--Browder argument: with the weight $\exp(-\frac{27}{64\nu^3}\int_0^s\nrm{v_r}_{L^4}^4\dd r)$ it identifies the limit of the nonlinear term in Galerkin approximations of the stochastic Navier--Stokes equations.

\begin{theorem}[Menaldi--Sritharan \cite{MenaldiSritharan}]\label{thm:menaldisritharan}
Let $u_0\in H$, $f\in L^2(0,T;V^*)$, and $\Sigma:H\to L_2(K,H)$ Lipschitz. Then $\di u+(\nu Au+B(u,u))\dd t=f\dd t+\Sigma(u)\dd W$ has a unique strong solution with paths in $C([0,T];H)\cap L^2(0,T;V)$ and $\E\sup_t|u_t|^2+\E\int_0^T\nrm{u_t}^2\dd t<\infty$.
\end{theorem}

\begin{remark}[Dynamic programming for the Navier--Stokes equations]\label{rem:NSliterature}
Dynamic programming for the Navier--Stokes equations was initiated in \cite{Sritharan91}; see also the collection \cite{Sritharan98}. Existence of optimal controls and necessary conditions for viscous flow problems were obtained by Fattorini and Sritharan \cite{FattoriniSritharan92,FattoriniSritharan94}, and $H^\infty$-control and flow-invariance-preserving feedback by Barbu and Sritharan \cite{BarbuSritharan98,BarbuSritharan01}. Gozzi, Sritharan and \'Swi\k{e}ch proved that the value function is the unique viscosity solution of the first-order \cite{GSS02} and second-order \cite{GSS05} HJB equations for the control of the (stochastic) 2D Navier--Stokes equations. Da Prato and Debussche \cite{DaPratoDebussche} obtained smooth solutions for a model 2D stochastic problem, and Manca \cite{Manca} treated the 3D case. Large deviations for the stochastic Navier--Stokes equations, whose rate function is the value of a deterministic control problem for the skeleton equation, were proved by Sritharan and Sundar \cite{SritharanSundar}, and filtering of stochastic Navier--Stokes signals was studied by Fernando and Sritharan \cite{FernandoSritharan}. Ergodicity under degenerate noise \cite{HairerMattingly} rests on a bracket-generating mechanism that parallels Theorem~\ref{thm:chow}; on the control side see \cite{AgrachevSarychev}.
\end{remark}

\subsection{The separated problem in unnormalised form}
We now formulate partially observed control in the reference-probability framework of Bensoussan \cite{Bensoussan92}, with the unnormalised conditional measure as information state. This formulation is linear in the information state, and the linearity becomes concavity of the value function.

\begin{assumption}\label{ass:filter}
$U$ is a compact metric space; $b:\R^n\times U\to\R^n$ is bounded, continuous, and Lipschitz in $x$ uniformly in $a$; $\sigma:\R^n\to\R^{n\times m}$ is bounded and Lipschitz; $h:\R^n\to\R^d$ is bounded and Lipschitz; $\ell:\R^n\times U\to\R$ and $\Phi:\R^n\to\R$ are bounded and continuous. We write $\cL^a\varphi=b(\cdot,a)\cdot\nabla\varphi+\frac12\tr(\sigma\sigma^\T\nabla^2\varphi)$.
\end{assumption}

On a filtered space $(\Omega,\cF,(\cF_s),\tilde\PP)$ let $W$ ($m$-dimensional) and $Y$ ($d$-dimensional) be independent Brownian motions and $\cF^Y_s$ the augmented filtration of $Y$. Admissible controls on $[t,T]$ are $(\cF^Y_s)$-progressively measurable $U$-valued processes; this set, denoted $\cU_t$, does not depend on the initial state. For $x\in\R^n$ and $u\in\cU_t$ let $X^x$ solve $\di X=b(X,u)\dd s+\sigma(X)\dd W$, $X_t=x$, and
\[
\Lambda^x_s=\exp\Bigl(\int_t^sh(X^x_r)\cdot\di Y_r-\frac12\int_t^s|h(X^x_r)|^2\dd r\Bigr).
\]
For a finite nonnegative Borel measure $\rho\in\cM_+(\R^n)$ define the unnormalised filter
\begin{equation}\label{eq:unnormalised}
\rho_s(\varphi)=\int_{\R^n}\rho(\di x)\,\tilde\E\bigl[\varphi(X^x_s)\Lambda^x_s\,\big|\,\cF^Y_s\bigr],\qquad\varphi\in C_b(\R^n),
\end{equation}
and the cost and value
\[
\hat J(t,\rho;u)=\tilde\E\Bigl[\int_t^T\rho_s\bigl(\ell(\cdot,u_s)\bigr)\dd s+\rho_T(\Phi)\Bigr],\qquad \hat V(t,\rho)=\inf_{u\in\cU_t}\hat J(t,\rho;u).
\]

\begin{theorem}[Zakai \cite{Zakai}; Kurtz--Ocone \cite{KurtzOcone}; see {\cite[Chs.~3, 4, 7]{BainCrisan}}]\label{thm:zakai}
Under Assumption~\ref{ass:filter}, for $\varphi\in C^2_b(\R^n)$,
\[
\rho_s(\varphi)=\rho(\varphi)+\int_t^s\rho_r(\cL^{u_r}\varphi)\dd r+\sum_{k=1}^d\int_t^s\rho_r(h_k\varphi)\dd Y^k_r,
\]
and this measure-valued Zakai equation has a unique solution.
\end{theorem}

The relation with the original partially observed problem is as follows. Let $\rho=\mu$ be a probability measure, take $X_t\sim\mu$ independent of $(W,Y)$, write $\Lambda_s$ for the corresponding exponential, and define $\PP^u$ by $\di\PP^u/\di\tilde\PP=\Lambda_T$. By Girsanov's theorem, under $\PP^u$ the process $B=Y-\int_t^\cdot h(X_r)\dd r$ is a Brownian motion independent of $W$, so $(X,Y)$ is the controlled signal--observation pair $\di X=b(X,u)\dd s+\sigma(X)\dd W$, $\di Y=h(X)\dd s+\di B$ with $\cY$-adapted control $u$ (the weak formulation of partially observed control).

\begin{lemma}[Cost identity]\label{lem:costidentity}
In this situation, $\hat J(t,\mu;u)=\E^{\PP^u}\bigl[\int_t^T\ell(X_s,u_s)\dd s+\Phi(X_T)\bigr]$.
\end{lemma}
\begin{proof}
Fix $s$. For $\psi:\R^n\times U\to\R$ of the form $\psi(x,a)=\varphi(x)\chi(a)$ with $\varphi,\chi$ bounded and continuous, $\rho_s(\psi(\cdot,u_s))=\chi(u_s)\rho_s(\varphi)=\tilde\E[\psi(X_s,u_s)\Lambda_s\mid\cF^Y_s]$, because $u_s$ is $\cF^Y_s$-measurable (here we used \eqref{eq:unnormalised} and the independence of $X_t$ from $(W,Y)$ to integrate over the initial point). Both sides are linear in $\psi$ and stable under bounded pointwise convergence, so by the monotone class theorem the identity holds for all bounded measurable $\psi$, in particular for $\ell$. Taking expectations, $\tilde\E[\rho_s(\ell(\cdot,u_s))]=\tilde\E[\ell(X_s,u_s)\Lambda_s]=\tilde\E[\ell(X_s,u_s)\Lambda_T]=\E^{\PP^u}[\ell(X_s,u_s)]$, since $\Lambda$ is a $\tilde\PP$-martingale ($h$ bounded, Novikov). The same argument applies to $\Phi(X_T)$; integrate in $s$ (Fubini).
\end{proof}

\begin{proposition}[Homogeneity and concavity]\label{prop:concave}
For every $t$, the map $\rho\mapsto\hat V(t,\rho)$ on $\cM_+(\R^n)$ satisfies $|\hat V(t,\rho)|\le(T\nrm\ell_\infty+\nrm\Phi_\infty)\rho(\R^n)$, is positively homogeneous, $\hat V(t,\lambda\rho)=\lambda\hat V(t,\rho)$ for $\lambda\ge0$, and is concave:
\[
\hat V\bigl(t,s\rho_1+(1-s)\rho_2\bigr)\ \ge\ s\hat V(t,\rho_1)+(1-s)\hat V(t,\rho_2),\qquad s\in[0,1].
\]
\end{proposition}
\begin{proof}
Fix $u\in\cU_t$. By \eqref{eq:unnormalised}, $\rho\mapsto\rho_s(\varphi)$ is additive and positively homogeneous on $\cM_+$ for every $s$ and $\varphi$, because the integrand does not depend on $\rho$ (the control $u$ depends only on $Y$). Hence $\rho\mapsto\hat J(t,\rho;u)$ is additive and positively homogeneous. Since $\tilde\E[\Lambda^x_s\mid\cF^Y_s]$ has expectation $1$, $\tilde\E\rho_s(\R^n)=\rho(\R^n)$, which yields the bound. The set $\cU_t$ does not depend on $\rho$, so $\hat V(t,\cdot)$ is an infimum of a family of additive, positively homogeneous functions, and such an infimum is positively homogeneous and concave: for each $u$, $\hat J(t,s\rho_1+(1-s)\rho_2;u)=s\hat J(t,\rho_1;u)+(1-s)\hat J(t,\rho_2;u)\ge s\hat V(t,\rho_1)+(1-s)\hat V(t,\rho_2)$, and we take the infimum over $u$.
\end{proof}

Concavity expresses the value of information: the optimal cost for a mixture of priors is never larger than the corresponding mixture of the optimal costs. It is the continuous-time analogue of the concavity of value functions of partially observed Markov decision processes \cite{Astrom}, and homogeneity shows that the unnormalised problem is equivalent to the normalised one on $\cP(\R^n)$ (Section~\ref{subsec:filtering}).

\begin{remark}[Verification for the separated problem]\label{rem:zakaiviscosity}
For cylindrical functionals $W(s,\rho)=F(s,\rho(\varphi_1),\dots,\rho(\varphi_J))$, It\^o's formula applied to the Zakai equation of Theorem~\ref{thm:zakai} produces a Dynkin pair whose generator involves the flat derivatives $\frac{\delta W}{\delta\rho}=\sum_j\partial_jF\,\varphi_j$ and $\frac{\delta^2W}{\delta\rho^2}=\sum_{j,l}\partial^2_{jl}F\,\varphi_j\otimes\varphi_l$, and Theorem~\ref{thm:abstract} then gives a verification theorem for the separated problem; we carry this out for the normalised filter in Section~\ref{subsec:filtering} (Theorem~\ref{thm:POverif}), which is equivalent by homogeneity. Gozzi and \'Swi\k{e}ch \cite{GozziSwiech00} proved that the value function of the optimal control of the Duncan--Mortensen--Zakai equation (with densities in a weighted $L^2$ space) is the unique viscosity solution of the corresponding HJB equation on a Hilbert space; see also \cite{FlemingPardoux,Bensoussan92,LionsZakai}.
\end{remark}

\section{Hamilton--Jacobi theory on spaces of measures}\label{sec:measures}

The third setting is the space of probability measures, the state space of the commutative algebra $C(X)$. Measures arise as information states in three distinct ways: as the law of a population controlled by a central planner (mean-field control), as the conditional law of a hidden state given observations (filtering), and as the empirical distribution of interacting particles such as the tokens of a Transformer. In all three, Hamilton's costate is a function on the underlying space. The two derivatives on $\cP(X)$, the flat derivative $\delta V/\delta\mu$ and its spatial gradient (the Lions derivative), correspond to the two ways in which a measure can change: by reweighting mass, or by transporting it.

\subsection{Wasserstein space}
$\cP_2=\cP_2(\R^d)$ denotes the Borel probability measures with finite second moment, with
\[
W_2^2(\mu,\nu)=\inf_{\gamma\in\Pi(\mu,\nu)}\iint|x-y|^2\,\gamma(\di x,\di y),
\]
where $\Pi(\mu,\nu)$ is the set of couplings. $(\cP_2,W_2)$ is a complete separable metric space, optimal couplings exist, and $W_2$-convergence is weak convergence together with convergence of second moments \cite[Ch.~6]{Villani}, \cite{AGS}. We write $\mu(\varphi)=\int\varphi\dd\mu$.

\begin{lemma}[Convexity of $W_2^2$ under mixtures]\label{lem:W2convex}
For $\mu_0,\mu_1,\nu\in\cP_2$ and $s\in[0,1]$, $W_2^2\bigl((1-s)\mu_0+s\mu_1,\nu\bigr)\le(1-s)W_2^2(\mu_0,\nu)+sW_2^2(\mu_1,\nu)$.
\end{lemma}
\begin{proof}
Let $\gamma_i\in\Pi(\mu_i,\nu)$ be optimal. Then $(1-s)\gamma_0+s\gamma_1$ has marginals $(1-s)\mu_0+s\mu_1$ and $\nu$, and its cost is $(1-s)W_2^2(\mu_0,\nu)+sW_2^2(\mu_1,\nu)$.
\end{proof}

\subsection{Derivatives on \texorpdfstring{$\cP_2$}{P2}}

\begin{definition}[Flat derivative]\label{def:flat}
$V:\cP_2\to\R$ has a \emph{flat derivative} if there is a continuous $\frac{\delta V}{\delta\mu}:\cP_2\times\R^d\to\R$, with $|\frac{\delta V}{\delta\mu}(\mu,y)|\le C_K(1+|y|^2)$ for $\mu$ in $W_2$-bounded sets $K$, such that for all $\mu,\nu\in\cP_2$
\[
V(\nu)-V(\mu)=\int_0^1\!\!\int_{\R^d}\frac{\delta V}{\delta\mu}\bigl(\mu+s(\nu-\mu),y\bigr)\,(\nu-\mu)(\di y)\dd s .
\]
It is unique up to an additive function of $\mu$; we normalise $\int\frac{\delta V}{\delta\mu}(\mu,y)\,\mu(\di y)=0$ when convenient.
\end{definition}

\begin{definition}[Lions derivative \cite{LionsCdF,CardaliaguetNotes,CarmonaDelarue}]\label{def:lions}
Let $(\Omega,\cF,\PP)$ be atomless and $\tilde V(\xi)=V(\Law\xi)$ on $L^2(\Omega;\R^d)$. $V$ is \emph{L-differentiable} at $\mu$ if $\tilde V$ is Fr\'echet differentiable at some $\xi$ with $\Law\xi=\mu$; then there is $\partial_\mu V(\mu)\in L^2(\mu;\R^d)$, independent of $\xi$, with $D\tilde V(\xi)=\partial_\mu V(\mu)(\xi)$ a.s.
\end{definition}

\begin{assumption}[D1]\label{ass:D1}
$V$ has a flat derivative, $y\mapsto\frac{\delta V}{\delta\mu}(\mu,y)$ is $C^1$ for every $\mu$, and $\nabla_y\frac{\delta V}{\delta\mu}$ is bounded and jointly continuous on $\cP_2\times\R^d$.
\end{assumption}

\begin{proposition}[Flat derivative and lift]\label{prop:flatlift}
Under \textup{(D1)}, for $\xi,\eta\in L^2(\Omega;\R^d)$,
\[
\lim_{\varepsilon\to0}\frac{\tilde V(\xi+\varepsilon\eta)-\tilde V(\xi)}\varepsilon=\E\Bigl[\nabla_y\frac{\delta V}{\delta\mu}(\Law\xi,\xi)\cdot\eta\Bigr].
\]
Thus the G\^ateaux derivative of the lift is represented by $\nabla_y\frac{\delta V}{\delta\mu}(\mu,\cdot)$, which coincides with $\partial_\mu V(\mu)$ whenever $V$ is L-differentiable.
\end{proposition}
\begin{proof}
Let $\mu=\Law\xi$, $\mu_\varepsilon=\Law(\xi+\varepsilon\eta)$ and $m_s=\mu+s(\mu_\varepsilon-\mu)$. By Definition~\ref{def:flat} and Fubini,
\begin{align*}
V(\mu_\varepsilon)-V(\mu)&=\int_0^1\E\Bigl[\frac{\delta V}{\delta\mu}(m_s,\xi+\varepsilon\eta)-\frac{\delta V}{\delta\mu}(m_s,\xi)\Bigr]\di s\\
&=\varepsilon\int_0^1\!\!\int_0^1\E\Bigl[\nabla_y\frac{\delta V}{\delta\mu}(m_s,\xi+r\varepsilon\eta)\cdot\eta\Bigr]\di r\dd s,
\end{align*}
the expectations being finite by the growth condition. By Lemma~\ref{lem:W2convex}, $W_2^2(m_s,\mu)\le sW_2^2(\mu_\varepsilon,\mu)\le\varepsilon^2\E|\eta|^2\to0$, and $\xi+r\varepsilon\eta\to\xi$ pointwise. Joint continuity, boundedness of $\nabla_y\frac{\delta V}{\delta\mu}$ and dominated convergence (with dominating function $C|\eta|\in L^1$) give the limit. If $V$ is L-differentiable at $\mu$, the Fr\'echet and G\^ateaux derivatives coincide, so $\partial_\mu V(\mu)(\xi)=\nabla_y\frac{\delta V}{\delta\mu}(\mu,\xi)$ a.s.
\end{proof}

\begin{lemma}[Examples]\label{lem:flatexamples}
Let $m(\mu)=\int x\,\mu(\di x)$. The following functions have flat derivatives \textup{(}up to additive constants\textup{)}: \textup{(i)} $V=\mu(\varphi)$, $\varphi$ continuous with quadratic growth: $\frac{\delta V}{\delta\mu}=\varphi$; \textup{(ii)} $V=F(m(\mu))$, $F\in C^1$: $\frac{\delta V}{\delta\mu}=\nabla F(m)\cdot y$; \textup{(iii)} $V=\Var(\mu)=\int|x-m|^2\dd\mu$: $\frac{\delta V}{\delta\mu}=|y|^2-2m\cdot y$, so $\nabla_y\frac{\delta V}{\delta\mu}=2(y-m)$; \textup{(iv)} $V=\frac12\iint\mathcal W(x-x')\,\mu(\di x)\mu(\di x')$, $\mathcal W$ even, continuous, of quadratic growth: $\frac{\delta V}{\delta\mu}=\int\mathcal W(y-z)\,\mu(\di z)$.
\end{lemma}
\begin{proof}
(i) is immediate from linearity. (ii) With $m_s=m(\mu)+s(m(\nu)-m(\mu))$, $F(m(\nu))-F(m(\mu))=\int_0^1\nabla F(m_s)\cdot(m(\nu)-m(\mu))\dd s$, and $m(\nu)-m(\mu)=\int y\,(\nu-\mu)(\di y)$; note that $m(\mu+s(\nu-\mu))=m_s$. (iii) $\Var=\mu(|x|^2)-|m|^2$; apply (i) and (ii) with $F(m)=-|m|^2$. (iv) With $\mu_s=\mu+s(\nu-\mu)$, $\frac{\di}{\di s}V(\mu_s)=\frac12\iint\mathcal W(x-x')[(\nu-\mu)(\di x)\mu_s(\di x')+\mu_s(\di x)(\nu-\mu)(\di x')]=\iint\mathcal W(y-z)\,\mu_s(\di z)(\nu-\mu)(\di y)$ by evenness; integrate in $s$.
\end{proof}

\subsection{Mean-field control: verification}
Let $b:\R^d\times\cP_2\times U\to\R^d$ and $\sigma:\R^d\times\cP_2\to\R^{d\times m}$ be bounded and measurable, $a=\sigma\sigma^\T$, and let $\ell:\R^d\times\cP_2\times U\to\R$ and $g:\R^d\times\cP_2\to\R$ be bounded and measurable. A feedback is a measurable $\alpha:[t,T]\times\R^d\to U$; it is admissible from $(t,\mu)$ if the McKean--Vlasov equation
\[
\di x_s=b\bigl(x_s,\mu_s,\alpha(s,x_s)\bigr)\dd s+\sigma(x_s,\mu_s)\dd W_s,\qquad\mu_s=\Law(x_s),\quad\Law(x_t)=\mu,
\]
has a solution (weak solutions suffice). The state of the control problem is the deterministic flow $\mu_s$, the control at time $s$ is the function $\alpha(s,\cdot)$, and
\[
J(t,\mu;\alpha)=\int_t^T\!\!\int\ell\bigl(y,\mu_s,\alpha(s,y)\bigr)\,\mu_s(\di y)\dd s+\int g(y,\mu_T)\,\mu_T(\di y).
\]

\begin{theorem}[It\^o formula along flows of measures; Buckdahn--Li--Peng--Rainer \cite{BLPR}, Chassagneux--Crisan--Delarue \cite{CCD}; see {\cite[\S5.6]{CarmonaDelarue}}]\label{thm:itomeasures}
Let $\di x_s=\beta_s\dd s+\varsigma_s\dd W_s$ with bounded progressively measurable $\beta,\varsigma$ and $\mu_s=\Law(x_s)$. If $W:[0,T]\times\cP_2\to\R$ is such that $\partial_tW$, $\partial_\mu W(t,\mu)(y)$ and $\partial_y\partial_\mu W(t,\mu)(y)$ exist, are jointly continuous and bounded, then
\[
W(s,\mu_s)-W(t,\mu_t)=\int_t^s\Bigl(\partial_tW(r,\mu_r)+\E\Bigl[\beta_r\cdot\partial_\mu W(r,\mu_r)(x_r)+\tfrac12\tr\bigl(\varsigma_r\varsigma_r^\T\partial_y\partial_\mu W(r,\mu_r)(x_r)\bigr)\Bigr]\Bigr)\di r .
\]
\end{theorem}

\begin{theorem}[Verification for mean-field control]\label{thm:mfcverif}
Let $W$ satisfy the hypotheses of Theorem~\ref{thm:itomeasures}, $W(T,\mu)=\int g(\cdot,\mu)\dd\mu$, and for all $(s,\mu)$
\[
-\partial_tW(s,\mu)=\int\inf_{a\in U}\Bigl[\ell(y,\mu,a)+b(y,\mu,a)\cdot\partial_\mu W(s,\mu)(y)+\tfrac12\tr\bigl(a(y,\mu)\partial_y\partial_\mu W(s,\mu)(y)\bigr)\Bigr]\mu(\di y).
\]
Then $W(t,\mu)\le J(t,\mu;\alpha)$ for every admissible feedback. If $\hat a(s,y,\mu)$ is a measurable minimiser and $\alpha^*(s,y)=\hat a(s,y,\mu^*_s)$ is admissible with flow $\mu^*$, then $\alpha^*$ is optimal and $W(t,\mu)=\inf_\alpha J(t,\mu;\alpha)$.
\end{theorem}
\begin{proof}
Set
\[
G(s,\mu,\alpha)=\partial_tW(s,\mu)+\int\Bigl[b(y,\mu,\alpha(y))\cdot\partial_\mu W(s,\mu)(y)+\tfrac12\tr\bigl(a(y,\mu)\partial_y\partial_\mu W(s,\mu)(y)\bigr)\Bigr]\mu(\di y).
\]
Theorem~\ref{thm:itomeasures} with $\beta_r=b(x_r,\mu_r,\alpha(r,x_r))$ and $\varsigma_r=\sigma(x_r,\mu_r)$ shows that $(W,G)$ is a Dynkin pair for the deterministic system with state $\mu_s$ and control $\alpha(s,\cdot)$; the integrability holds since all quantities are bounded. For every feedback, pointwise in $y$, $\ell(y,\mu,\alpha(y))+b(y,\mu,\alpha(y))\cdot\partial_\mu W\ge\inf_a\{\cdots\}$, so the HJB equation implies $G(s,\mu,\alpha)+\int\ell(y,\mu,\alpha(y))\,\mu(\di y)\ge0$, with equality for $\alpha=\hat a(s,\cdot,\mu)$. Apply Theorem~\ref{thm:abstract}.
\end{proof}

Here the infimum is inside the integral: each individual can be steered differently, so the Hamiltonian is evaluated pointwise in the population.

\subsection{A linear--quadratic mean-field problem in closed form}
The mean-field analogue of Kalman's regulator (Example~\ref{ex:lqr}) can be solved completely, and it shows how a measure-valued costate splits into components. Let $d\ge1$, $\sigma\ge0$ and $q,\bar q,\gamma,\bar\gamma\ge0$. Consider $\di x_s=\alpha_s\dd s+\sigma\dd W_s$ on $[t,T]$ with $x_t\in L^2$ independent of $W$, $\Law(x_t)=\mu\in\cP_2(\R^d)$, and open-loop controls: $\R^d$-valued processes, progressively measurable with respect to the filtration generated by $x_t$ and $W$, with $\E\int_t^T|\alpha_s|^2\dd s<\infty$. Let $m_s=\E x_s$ and
\[
J(\alpha)=\E\int_t^T\Bigl[\tfrac12|\alpha_s|^2+\tfrac q2|x_s-m_s|^2+\tfrac{\bar q}2|m_s|^2\Bigr]\di s+\tfrac\gamma2\E|x_T-m_T|^2+\tfrac{\bar\gamma}2|m_T|^2 .
\]

For $q,\gamma\ge0$ the terminal value problem $\dot a=a^2-q$ on $[0,T]$, $a(T)=\gamma$, has a unique global solution with values between $\gamma$ and $\sqrt q$: in reversed time $\tau=T-s$ it reads $\frac{\di a}{\di\tau}=q-a^2$, the constant $\sqrt q$ is a solution that no other solution can cross, and $a$ moves monotonically towards it, so it stays bounded.

\begin{theorem}[Mean and fluctuation gains]\label{thm:lqmf}
Let $a,\bar a$ solve $\dot a=a^2-q$, $a(T)=\gamma$ and $\dot{\bar a}=\bar a^2-\bar q$, $\bar a(T)=\bar\gamma$, and $c(s)=\frac{d\sigma^2}2\int_s^Ta(r)\dd r$. Then for every admissible $\alpha$,
\[
J(\alpha)=\psi(t)+\frac12\int_t^T\E\bigl|\alpha_s+a(s)(x_s-m_s)+\bar a(s)m_s\bigr|^2\dd s,
\]
where $\psi(t)=\frac12a(t)\Var(\mu)+\frac12\bar a(t)|m(\mu)|^2+c(t)$. Consequently the value is $V(t,\mu)=\frac12a(t)\Var(\mu)+\frac12\bar a(t)|m(\mu)|^2+c(t)$, and the unique optimal control \textup{(}up to $\di s\otimes\di\PP$-null sets\textup{)} is the feedback $\alpha^*_s=-a(s)(x_s-m_s)-\bar a(s)m_s$, whose closed loop is well posed.
\end{theorem}
\begin{proof}
For admissible $\alpha$, $m_s=m(\mu)+\int_t^s\E\alpha_r\dd r$ is absolutely continuous with $\dot m=\E\alpha$. By It\^o's formula, $|x_s|^2=|x_t|^2+\int_t^s(2x_r\cdot\alpha_r+d\sigma^2)\dd r+2\sigma\int_t^sx_r\cdot\di W_r$; since $\E\sup_s|x_s|^2<\infty$ the stochastic integral is a martingale, so $\frac{\di}{\di s}\E|x_s|^2=2\E[x_s\cdot\alpha_s]+d\sigma^2$ a.e. With $v_s:=\Var(\Law x_s)=\E|x_s|^2-|m_s|^2$,
\[
\dot v_s=2\E[x_s\cdot\alpha_s]+d\sigma^2-2m_s\cdot\E\alpha_s=2\E[(x_s-m_s)\cdot\alpha_s]+d\sigma^2 .
\]
Let $\psi(s)=\frac12a(s)v_s+\frac12\bar a(s)|m_s|^2+c(s)$. Using the Riccati equations and $\dot c=-\frac{d\sigma^2}2a$,
\[
\dot\psi=\tfrac12(a^2-q)v+\tfrac12(\bar a^2-\bar q)|m|^2+a\,\E[(x-m)\cdot\alpha]+\bar a\,m\cdot\E\alpha .
\]
Adding the running cost $\E[\frac12|\alpha|^2]+\frac q2v+\frac{\bar q}2|m|^2$ gives
\[
\dot\psi+\E\Bigl[\tfrac12|\alpha|^2+\tfrac q2|x-m|^2+\tfrac{\bar q}2|m|^2\Bigr]=\tfrac12\E\bigl|\alpha+a(x-m)+\bar am\bigr|^2,
\]
because $\E|\alpha+a(x-m)+\bar am|^2=\E|\alpha|^2+2a\E[(x-m)\cdot\alpha]+2\bar am\cdot\E\alpha+a^2v+\bar a^2|m|^2$, the cross term $2a\bar a\,\E[(x-m)\cdot m]$ vanishing. Integrating over $[t,T]$ and using $\psi(T)=\frac\gamma2v_T+\frac{\bar\gamma}2|m_T|^2$ (the terminal cost) gives the identity for $J(\alpha)$, hence $J(\alpha)\ge\psi(t)$ with equality if and only if $\alpha_s=-a(s)(x_s-m_s)-\bar a(s)m_s$ a.e. For this feedback, taking expectations in $\di x=(-a(x-m)-\bar am)\dd s+\sigma\dd W$ gives $\dot m=-\bar am$, so $m_s=m(\mu)\exp(-\int_t^s\bar a)$ is determined; then $x$ solves a linear SDE with known deterministic coefficients, which has a unique strong solution with $\E x_s=m_s$. The resulting control is admissible, so it is optimal and $V(t,\mu)=\psi(t)$.
\end{proof}

\begin{remark}\label{rem:lqmf}
The optimal feedback controls the fluctuation $x-m$ with gain $a$ and the mean $m$ with gain $\bar a$; idiosyncratic noise contributes only the constant $c$. In Lions-derivative form, $\partial_\mu V(\mu)(y)=a(y-m)+\bar am$ and $\partial_y\partial_\mu V=a\,\Id$ (Lemma~\ref{lem:flatexamples}), and $V$ solves the master Bellman equation of Theorem~\ref{thm:mfcverif} with $\hat a=-\partial_\mu V$. Theorem~\ref{thm:lqmf} is proved directly, without appealing to Theorem~\ref{thm:itomeasures}, whose boundedness hypotheses fail for quadratic $V$; the proof is Carath\'eodory's completing-the-square argument on $\cP_2$. For general linear--quadratic McKean--Vlasov problems see \cite{Yong,Pham16}.
\end{remark}

\subsection{Nonlinear filtering and partially observed control}\label{subsec:filtering}
We return to the filtering model of Section~\ref{sec:hilbert}, now normalised. We keep Assumption~\ref{ass:filter} and the notation there, and set $\pi_s=\rho_s/\rho_s(1)$, the conditional law of $X_s$ given $\cY_s$ (Kallianpur--Striebel \cite{KallianpurStriebel}).

\begin{proposition}[Kushner--Stratonovich from Zakai]\label{prop:KS}
For $\varphi\in C^2_b(\R^n)$,
\[
\di\pi_s(\varphi)=\pi_s(\cL^{u_s}\varphi)\dd s+\sum_{k=1}^d\bigl(\pi_s(h_k\varphi)-\pi_s(h_k)\pi_s(\varphi)\bigr)\bigl(\di Y^k_s-\pi_s(h_k)\dd s\bigr).
\]
\end{proposition}
\begin{proof}
Let $N=\rho(1)>0$. By Theorem~\ref{thm:zakai}, $\di\rho(\varphi)=\rho(\cL\varphi)\dd s+\rho(h\varphi)\cdot\di Y$ and $\di N=\rho(h)\cdot\di Y$. It\^o's formula for $1/N$ gives $\di(1/N)=-N^{-2}\rho(h)\cdot\di Y+N^{-3}|\rho(h)|^2\dd s$. By the product rule,
\begin{align*}
\di\pi(\varphi)&=\frac{\di\rho(\varphi)}N+\rho(\varphi)\,\di\frac1N+\di\Bigl\langle\rho(\varphi),\frac1N\Bigr\rangle\\
&=\pi(\cL\varphi)\dd s+\pi(h\varphi)\cdot\di Y-\pi(\varphi)\pi(h)\cdot\di Y+\pi(\varphi)|\pi(h)|^2\dd s-\pi(h\varphi)\cdot\pi(h)\dd s,
\end{align*}
which equals the stated expression.
\end{proof}

\begin{theorem}[Fujisaki--Kallianpur--Kunita \cite{FKK}]\label{thm:FKK}
Under the original measure, the innovation $I_s=Y_s-\int_t^s\pi_r(h)\dd r$ is a $(\cY_s)$-Brownian motion.
\end{theorem}

We use the wide-sense formulation \cite{FlemingPardoux}: an admissible pair from $(t,\mu)$, $\mu\in\cP(\R^n)$, is a filtered probability space carrying a $d$-dimensional Brownian motion $I$, a progressively measurable $U$-valued $u$ and a continuous adapted $\cP(\R^n)$-valued $\pi$ with $\pi_t=\mu$ such that for all $\varphi\in C^2_b$
\begin{equation}\label{eq:widesense}
\di\pi_s(\varphi)=\pi_s(\cL^{u_s}\varphi)\dd s+\sum_k\pi_s(\tilde h^{\pi_s}_k\varphi)\dd I^k_s,\qquad\tilde h^\pi_k=h_k-\pi(h_k).
\end{equation}
By Proposition~\ref{prop:KS} and Theorem~\ref{thm:FKK}, the filter of every $\cY$-adapted control of the original problem (with $u$ taken $\cY$-progressive) is an admissible pair, with cost $\E\int\pi_s(\ell(\cdot,u_s))\dd s+\E\pi_T(\Phi)=\E\int\ell(X_s,u_s)\dd s+\E\Phi(X_T)$ by the tower property.

\begin{proposition}[It\^o formula for cylindrical functionals of the filter]\label{prop:itofilter}
Let $W(s,\pi)=F(s,\pi(\varphi_1),\dots,\pi(\varphi_J))$ with $\varphi_j\in C^2_b$ and $F\in C^{1,2}_b([0,T]\times\R^J)$, and define $\frac{\delta W}{\delta\pi}=\sum_j\partial_jF\,\varphi_j$, $\frac{\delta^2W}{\delta\pi^2}=\sum_{j,l}\partial^2_{jl}F\,\varphi_j\otimes\varphi_l$. For every admissible pair,
\[
\di W(s,\pi_s)=G(s,\pi_s,u_s)\dd s+\sum_{j,k}\partial_jF\,\pi_s(\tilde h_k\varphi_j)\dd I^k_s,
\]
\[
G(s,\pi,a)=\partial_sW+\int\cL^a\Bigl[\frac{\delta W}{\delta\pi}\Bigr]\di\pi+\frac12\sum_k\iint\frac{\delta^2W}{\delta\pi^2}(x,x')\,\tilde h^\pi_k(x)\tilde h^\pi_k(x')\,\pi(\di x)\pi(\di x').
\]
The second-order term does not depend on the additive normalisation of the flat derivatives, and $(W,G)$ is a Dynkin pair.
\end{proposition}
\begin{proof}
By \eqref{eq:widesense}, $Z^j=\pi(\varphi_j)$ are bounded continuous semimartingales with
\[
\di\ip{Z^j}{Z^l}=\sum_k\pi(\tilde h_k\varphi_j)\pi(\tilde h_k\varphi_l)\dd s=\sum_k\iint\varphi_j(x)\varphi_l(x')\tilde h_k(x)\tilde h_k(x')\,\pi(\di x)\pi(\di x')\dd s .
\]
It\^o's formula for $F(s,Z_s)$ gives the expansion. Adding to $\frac{\delta^2W}{\delta\pi^2}$ a function of the form $\psi(x)+\psi'(x')$ does not change the double integral because $\int\tilde h_k\dd\pi=0$. All integrands are bounded ($h$, $\varphi_j$ and the derivatives of $F$ are bounded), so the stochastic integral is a martingale and $\E\int|G|<\infty$.
\end{proof}

\begin{theorem}[Verification for partially observed control]\label{thm:POverif}
Let $W$ be as in Proposition~\ref{prop:itofilter} with $W(T,\pi)=\pi(\Phi)$, and suppose that for all $(s,\pi,a)\in[0,T]\times\cP(\R^n)\times U$
\[
\partial_sW+\int\Bigl(\ell(\cdot,a)+\cL^a\frac{\delta W}{\delta\pi}\Bigr)\di\pi+\frac12\sum_k\iint\frac{\delta^2W}{\delta\pi^2}\,\tilde h^\pi_k\otimes\tilde h^\pi_k\dd\pi\dd\pi\ \ge\ 0 .
\]
Then $W(t,\mu)\le\E\bigl[\int_t^T\ell(X_s,u_s)\dd s+\Phi(X_T)\bigr]$ for every $\cY$-adapted control of the original problem with prior $\mu$, and more generally for every wide-sense admissible pair. If a measurable $k(s,\pi)$ attains equality and the closed-loop system \eqref{eq:widesense} with $u_s=k(s,\pi_s)$ admits a wide-sense solution, then this solution is optimal in the wide sense, and $W(t,\mu)$ is the wide-sense value.
\end{theorem}
\begin{proof}
Apply Proposition~\ref{prop:itofilter} and Theorem~\ref{thm:abstract} with $S=\cP(\R^n)$, $\ell(\pi,a)=\pi(\ell(\cdot,a))$ and $\Phi(\pi)=\pi(\Phi)$; the statement about original controls follows from the remarks after \eqref{eq:widesense}.
\end{proof}

\begin{remark}[Structure of the HJB equation for filters]\label{rem:filterHJB}
The first-order part $\int\cL^a[\frac{\delta W}{\delta\pi}]\dd\pi$ is the prediction term; it contains $\nabla_x\frac{\delta W}{\delta\pi}$ and $\nabla_x^2\frac{\delta W}{\delta\pi}$, i.e.\ Lions derivatives, as in mean-field control. The second-order part is the data term: a non-local Hessian against the covariance $\tilde h^\pi\otimes\tilde h^\pi\,\pi$ of rank at most $d$, of ``common noise'' type. A rigorous viscosity theory is available in the Zakai form (Gozzi--\'Swi\k{e}ch \cite{GozziSwiech00}) and in the Wasserstein form without nondegeneracy (Bandini--Cosso--Fuhrman--Pham \cite{BCFP}); comparison principles for second-order Wasserstein equations with common noise are given in \cite{CheungTaiQiu}, and for the HJB equation of the Kushner--Stratonovich equation itself in \cite{WanXiong}. McKean--Vlasov dynamics under partial observation are treated in \cite{FuhrmanPhamRuda}. In the linear--Gaussian case the filter is the Kalman--Bucy filter and the separation principle reduces the problem to a fully observed one \cite{KalmanBucy,Wonham68}.
\end{remark}

\begin{remark}[Superprocesses]\label{rem:superprocess}
A third kind of measure-valued state is produced by branching. Let $E$ be a Polish space, $\mathsf A$ the generator of a Feller process on $E$, $\beta\in C_b(E)$ and $0\le\gamma\in C_b(E)$. A Dawson--Watanabe superprocess $Z_t\in\cM_+(E)$ is a continuous solution of the martingale problem: for $\varphi\in D(\mathsf A)$, $M_t(\varphi)=Z_t(\varphi)-Z_0(\varphi)-\int_0^tZ_s(\mathsf A\varphi+\beta\varphi)\dd s$ is a continuous martingale with quadratic variation $\int_0^tZ_s(\gamma\varphi^2)\dd s$ \cite{Watanabe68,Dawson,Etheridge,Li}. In flat-derivative form its generator on smooth cylindrical functionals is
\[
\cL\mathsf F(Z)=\int(\mathsf A+\beta)\Bigl[\frac{\delta\mathsf F}{\delta Z}(Z,\cdot)\Bigr](x)\,Z(\di x)+\frac12\int\gamma(x)\,\frac{\delta^2\mathsf F}{\delta Z^2}(Z;x,x)\,Z(\di x),
\]
whose second-order part is local ($\gamma(x)\delta_{x=x'}$), in contrast with the non-local filter term.

Its log-Laplace functional $\E_\mu e^{-Z_t(\varphi)}=e^{-\mu(v_t)}$ is governed by the semilinear equation $\partial_tv=\mathsf Av+\beta v-\frac12\gamma v^2$, $v_0=\varphi$ \cite[Ch.~4]{Dawson}, \cite{Li}, an equation of Hamilton--Jacobi type obtained by the exponential transformation of Proposition~\ref{prop:logtransform}. For controlled branching diffusions and superprocesses, dynamic programming principles, HJB equations on $\cM_+(E)$ and viscosity characterisations have been obtained by Claisse \cite{Claisse18}, Ocello \cite{Ocello23,Ocello26}, Kharroubi and Ocello \cite{KharroubiOcello}, Claisse, Kang, Lan and Tan \cite{CKLT}, and Ekren, He, Lan and Tan \cite{EHLT}.
\end{remark}

\begin{remark}[Self-attention dynamics]\label{rem:transformer}
Measure-valued control also arises in machine learning. In the continuous-depth limit a Transformer moves its tokens on the sphere $S^{d-1}$ by an interacting vector field $X_\theta[\mu]$ that depends on the token distribution $\mu$, so that $\mu$ solves a continuity equation and training becomes the control of $\mu$ by a parameter $\theta_t$ shared by all tokens \cite{GLPR,E17,EHanLi}. Theorem~\ref{thm:abstract} applies once a chain rule along the continuity equation is available; in contrast with Theorem~\ref{thm:mfcverif}, the minimum in the resulting HJB equation is taken outside the integral, because the control is common to all particles. Clustering and metastability of these dynamics are studied in \cite{GLPR,GKPR,BrunoPasqualottoAgazzi}, mean-field maximum principles in \cite{EHanLi,BCFH}, and controllability in \cite{GRRB,RuizBaletZuazua}.
\end{remark}

\section{Hamilton--Jacobi theory on state spaces of \texorpdfstring{$C^*$}{C*}-algebras}\label{sec:cstar}

We now pass from commutative to non-commutative spaces, using Gelfand--Naimark duality as a guide to what carries over. The state space of an algebra of observables replaces the space of probability measures; completely positive maps replace Markov kernels; conditional expectations onto subalgebras replace conditioning on $\sigma$-fields; and the Gorini--Kossakowski--Sudarshan--Lindblad generator replaces the generator of a Markov process. What does not carry over is the existence of points: a non-commutative algebra has too few characters to evaluate at, and measurement changes the state. Belavkin's non-demolition principle is what makes conditioning, and hence dynamic programming, possible.

\subsection{States}
A unital $C^*$-algebra $\cA$ is a Banach $*$-algebra with unit satisfying $\nrm{a^*a}=\nrm a^2$. A \emph{state} is a linear functional $\omega:\cA\to\C$ with $\omega(a^*a)\ge0$ and $\omega(1)=1$; $\cS(\cA)$ denotes the (convex, weak$^*$-compact) state space. The normal states on $B(\cH)$ are exactly the functionals $\omega(A)=\tr(\rho A)$ with $\rho$ a density operator \cite[Thm.~2.4.21]{BratteliRobinson}. For $\cH=\C^N$ we write $\cD_N=\{\rho\in M_N(\C):\rho=\rho^*\ge0,\ \tr\rho=1\}$.

\begin{proposition}[Measures are commutative states]\label{prop:commstates}
For a compact Hausdorff space $X$, $\cS(C(X))=\cP(X)$ \textup{(}Radon probability measures, via $\omega(f)=\int f\dd\mu$\textup{)}, and the extreme points are the Dirac masses.
\end{proposition}
\begin{proof}
A state is a positive linear functional ($f\ge0$ implies $f=(\sqrt f)^2$, so $\omega(f)\ge0$) with $\omega(1)=1$; by the Riesz--Markov theorem $\omega(f)=\int f\dd\mu$ for a unique positive Radon measure with $\mu(X)=1$. Conversely every $\mu\in\cP(X)$ defines a state. If $\mu$ is not a Dirac mass, its support contains two points, so there is a Borel set $B$ with $0<\mu(B)<1$ and $\mu=\mu(B)\mu_B+(1-\mu(B))\mu_{B^c}$ with $\mu_B=\mu(\cdot\cap B)/\mu(B)$, a nontrivial convex combination. A Dirac mass $\delta_x=s\mu_1+(1-s)\mu_2$ with $0<s<1$ forces $\mu_i(X\setminus\{x\})=0$, so $\delta_x$ is extreme.
\end{proof}

Thus the points of $X$ are recovered as the pure states of $C(X)$. For a non-commutative algebra the pure states still exist, but they are no longer the points of a space whose function algebra is $\cA$. The simplest example is the qubit.

\begin{proposition}[Bloch ball]\label{prop:bloch}
Every Hermitian $\rho\in M_2(\C)$ with $\tr\rho=1$ can be written uniquely as $\rho=\frac12(I+r\cdot\sigma)$, $r\in\R^3$, with $\tr(\rho\sigma_k)=r_k$. Moreover $\rho\ge0$ if and only if $|r|\le1$, and $\rho$ is a rank-one projection if and only if $|r|=1$.
\end{proposition}
\begin{proof}
$\{I,\sigma_x,\sigma_y,\sigma_z\}$ is a real basis of the Hermitian $2\times2$ matrices, orthogonal for $\ip AB=\tr(AB)$ with $\tr(\sigma_j\sigma_k)=2\delta_{jk}$ and $\tr\sigma_k=0$; this gives existence, uniqueness and $\tr(\rho\sigma_k)=r_k$. Since $(r\cdot\sigma)^2=|r|^2I$, the eigenvalues of $r\cdot\sigma$ are $\pm|r|$ and those of $\rho$ are $\frac{1\pm|r|}2$.
\end{proof}

\subsection{Completely positive maps and conditional expectations}
A linear map $\Phi:\cA\to\mathcal B$ is \emph{completely positive} (CP) if $\id_{M_k}\otimes\Phi$ is positive for all $k$. By Stinespring's theorem \cite{Stinespring}, a CP map $\Phi:\cA\to B(\mathcal K)$ has the form $\Phi(a)=V^*\pi(a)V$ for a $*$-representation $\pi$ on a Hilbert space $\cH$ and $V\in B(\mathcal K,\cH)$; $\Phi$ is unital if and only if $V^*V=I$. On matrix algebras the CP maps are exactly the Kraus maps $\Phi(a)=\sum_kK_kaK_k^*$ (Choi \cite{Choi}, Kraus \cite{Kraus}).

\begin{definition}\label{def:condexp}
For a unital $C^*$-subalgebra $\mathcal B\subset\cA$, a \emph{conditional expectation} is a positive unital linear map $\mathcal E:\cA\to\mathcal B$ with $\mathcal E(b)=b$ and $\mathcal E(b_1ab_2)=b_1\mathcal E(a)b_2$ for $b,b_1,b_2\in\mathcal B$, $a\in\cA$.
\end{definition}

For $\cA=L^\infty(\Omega,\cF,P)$ and $\mathcal B=L^\infty(\Omega,\mathcal G,P)$ this is $\E[\cdot\mid\mathcal G]$ \cite{Moy}. Norm-one projections are conditional expectations (Tomiyama \cite{Tomiyama}); on finite von Neumann algebras trace-preserving ones exist and are unique (Umegaki \cite{Umegaki}); and for a faithful normal state $\varphi$ a $\varphi$-preserving one onto $\mathcal N\subset\mathcal M$ exists if and only if $\mathcal N$ is invariant under the modular group of $\varphi$ (Takesaki \cite{Takesaki}). The following elementary case exhibits this obstruction explicitly.

\begin{proposition}[Conditioning onto the diagonal]\label{prop:diagonal}
Let $\mathbb D\subset M_n(\C)$ be the diagonal subalgebra, $E_{ij}$ the matrix units, and $\omega(a)=\tr(\rho a)$ with $\rho\in\cD_n$. \textup{(i)} The only conditional expectation $M_n\to\mathbb D$ is the pinching $\mathcal E(a)=\sum_iE_{ii}aE_{ii}$. \textup{(ii)} $\omega\circ\mathcal E=\omega$ if and only if $\rho$ is diagonal.
\end{proposition}
\begin{proof}
(i) Let $\mathcal E$ be a conditional expectation. Then $\mathcal E(E_{ii})=E_{ii}$. For $i\neq j$, $E_{ij}=E_{ii}E_{ij}E_{jj}$, so $\mathcal E(E_{ij})=E_{ii}\mathcal E(E_{ij})E_{jj}$, and $E_{ii}DE_{jj}=0$ for diagonal $D$. By linearity $\mathcal E(a)=\sum_ia_{ii}E_{ii}$, the pinching; and the pinching is indeed a conditional expectation (it is unital, CP as a Kraus map, idempotent onto $\mathbb D$, and $\mathbb D$-bimodular). (ii) $\omega(\mathcal E(a))=\tr(\rho\,\mathcal E(a))=\tr(\mathcal E(\rho)a)$ by the Kraus form, so $\omega\circ\mathcal E=\omega$ if and only if $\tr((\mathcal E(\rho)-\rho)a)=0$ for all $a$, i.e.\ $\mathcal E(\rho)=\rho$.
\end{proof}

In words: measuring in the basis $\{e_i\}$ and forgetting the outcome preserves the statistics of all observables only if the state was already diagonal. Conditioning causes no difficulty onto a commutative algebra that commutes with the quantities to be predicted; ensuring this is the role of Belavkin's non-demolition principle below.

\subsection{Open-system dynamics}

\begin{theorem}[Gorini--Kossakowski--Sudarshan \cite{GKS}, Lindblad \cite{Lindblad}]\label{thm:GKSL}
A bounded operator $\cL$ on $B(\cH)$ generates a norm-continuous semigroup of normal unital CP maps if and only if
\[
\cL(X)=i[H,X]+\sum_k\Bigl(L_k^*XL_k-\tfrac12\{L_k^*L_k,X\}\Bigr)
\]
with $H=H^*$ and bounded $L_k$, $\sum_kL_k^*L_k$ strongly convergent. The dual \textup{(}Schr\"odinger\textup{)} generator is $\cL_*(\rho)=-i[H,\rho]+\sum_k\bigl(L_k\rho L_k^*-\frac12\{L_k^*L_k,\rho\}\bigr)$, and $\tr(\cL_*(\rho))=0$.
\end{theorem}

The term $i[H,X]$ is the Heisenberg equation of Section~\ref{sec:history}, that is, Hamilton's equations with Dirac's commutator; the remaining terms are the non-commutative analogue of the second-order part of a diffusion generator.

\subsection{Quantum filtering}
On $\cH\otimes\mathcal F$, with $\mathcal F$ the symmetric Fock space over $L^2(\R_+)$, the Hudson--Parthasarathy equation $\di U_t=\{L\dd A_t^\dagger-L^*\dd A_t-(iH+\frac12L^*L)\dd t\}U_t$ has a unique unitary adapted solution \cite{HudsonParthasarathy,Parthasarathy}; $j_t(X)=U_t^*(X\otimes I)U_t$ dilates the GKSL semigroup with a single $L$. The homodyne output $Y_t=U_t^*(A_t+A_t^\dagger)U_t$ is self-commuting and satisfies the non-demolition property $[j_t(X),Y_s]=0$, $s\le t$. Hence the observation algebra $\cY_t$ is commutative and $\pi_t(X)=\E[j_t(X)\mid\cY_t]$ is well defined.

\begin{theorem}[Belavkin \cite{Belavkin80,Belavkin92}; Bouten--van Handel--James \cite{BvHJ}]\label{thm:belavkin}
With the innovation $\di I_t=\di Y_t-\pi_t(L+L^*)\dd t$, a classical Brownian motion,
\[
\di\pi_t(X)=\pi_t(\cL X)\dd t+\bigl(\pi_t(XL+L^*X)-\pi_t(L+L^*)\pi_t(X)\bigr)\di I_t .
\]
For $\dim\cH=N<\infty$, $\pi_t(X)=\tr(\rho_tX)$ with $\rho_t\in\cD_N$ solving the stochastic master equation \textup{(}SME\textup{)}
\begin{equation}\label{eq:SME}
\di\rho_t=\cL_*(\rho_t)\dd t+\Gamma(\rho_t)\dd I_t,\qquad \Gamma(\rho)=L\rho+\rho L^*-\tr\bigl((L+L^*)\rho\bigr)\rho .
\end{equation}
Equation \eqref{eq:SME} has a unique strong solution for every Brownian motion $I$ and $\rho_0\in\cD_N$, and it stays in $\cD_N$ \cite[Chs.~2--3]{BarchielliGregoratti}. The same holds when $H$ is replaced by $H(u_t)$ with a progressively measurable control.
\end{theorem}

The structural parallel with Proposition~\ref{prop:KS} is exact: the Kushner--Stratonovich equation is the case in which all observables commute. As in the classical case, the nonlinear filter is the normalisation of a linear one.

\begin{proposition}[Normalisation of the linear Belavkin--Zakai equation]\label{prop:belavkinzakai}
Let $\sigma_t$ solve $\di\sigma_t=\cL_*(\sigma_t)\dd t+(L\sigma_t+\sigma_tL^*)\dd Y_t$, with $Y$ a continuous semimartingale with $\di\ip YY_t=\di t$, and suppose $\tr\sigma_t>0$. Then $\rho_t=\sigma_t/\tr\sigma_t$ solves \eqref{eq:SME} with $\di I_t=\di Y_t-\tr[(L+L^*)\rho_t]\dd t$.
\end{proposition}
\begin{proof}
Let $n=\tr\sigma$ and $m=\tr((L+L^*)\sigma)$. Since $\tr\cL_*(\sigma)=0$, $\di n=m\dd Y$; hence $\di(1/n)=-\frac m{n^2}\dd Y+\frac{m^2}{n^3}\dd t$. With $\kappa=m/n=\tr((L+L^*)\rho)$, the product rule gives
\[
\di\rho=\frac{\di\sigma}n+\sigma\,\di\frac1n+\di\sigma\,\di\frac1n=\cL_*(\rho)\dd t+(L\rho+\rho L^*)\dd Y-\kappa\rho\dd Y+\kappa^2\rho\dd t-\kappa(L\rho+\rho L^*)\dd t .
\]
Substituting $\di Y=\di I+\kappa\dd t$, the $\di t$-terms $\kappa(L\rho+\rho L^*)-\kappa^2\rho+\kappa^2\rho-\kappa(L\rho+\rho L^*)$ cancel, leaving $\di\rho=\cL_*(\rho)\dd t+\Gamma(\rho)\dd I$.
\end{proof}

Continuous measurement of a non-commuting observable drives the state to an eigenstate. This is the dynamical form of von Neumann's projection postulate, and it is the main qualitative difference from classical filtering.

\begin{theorem}[Quantum state reduction under QND measurement]\label{thm:reduction}
Let $N=2$, $H=0$, $L=\sqrt\kappa\,\sigma_z$ $(\kappa>0)$, and let $\rho_t=\frac12(I+x_t\sigma_x+y_t\sigma_y+z_t\sigma_z)$ solve \eqref{eq:SME}. Then
\[
\di z_t=2\sqrt\kappa(1-z_t^2)\dd I_t,\qquad \di x_t=-2\kappa x_t\dd t-2\sqrt\kappa\,x_tz_t\dd I_t,\qquad \di y_t=-2\kappa y_t\dd t-2\sqrt\kappa\,y_tz_t\dd I_t,
\]
with $\di I_t=\di Y_t-2\sqrt\kappa\,z_t\dd t$. Moreover $z_t\to z_\infty\in\{-1,1\}$ almost surely, $\PP(z_\infty=\pm1)=\frac{1\pm z_0}2$, and $x_t,y_t\to0$ almost surely.
\end{theorem}
\begin{proof}
$\cL_*(\rho)=\kappa(\sigma_z\rho\sigma_z-\rho)$ because $\sigma_z^2=I$; as $\sigma_z\sigma_k\sigma_z=-\sigma_k$ for $k=x,y$, $\cL_*(\rho)=-\kappa(x\sigma_x+y\sigma_y)$. Since $\sigma_z$ anticommutes with $\sigma_x,\sigma_y$, $\sigma_z\rho+\rho\sigma_z=\sigma_z+zI$, and $\tr((L+L^*)\rho)=2\sqrt\kappa\,z$; thus
\[
\Gamma(\rho)=\sqrt\kappa\,(\sigma_z+zI-2z\rho)=\sqrt\kappa\bigl((1-z^2)\sigma_z-zx\sigma_x-zy\sigma_y\bigr).
\]
Comparing coefficients of $\frac12\sigma_k$ gives the system. Since $\rho_t\in\cD_2$, $|z_t|\le1$, so $z$ is a bounded martingale and converges a.s.\ and in $L^1$ to some $z_\infty$, with $\E z_\infty=z_0$. Moreover $\E\int_0^\infty4\kappa(1-z_t^2)^2\dd t=\E\ip zz_\infty\le\sup_t\E z_t^2\le1$, so $\int_0^\infty(1-z_t^2)^2\dd t<\infty$ a.s.; as $z_t\to z_\infty$, this forces $(1-z_\infty^2)^2=0$. Hence $z_\infty\in\{\pm1\}$, and $\PP(z_\infty=1)-\PP(z_\infty=-1)=z_0$ yields the probabilities. Finally $x_t^2+y_t^2\le1-z_t^2\to0$ by Proposition~\ref{prop:bloch}.
\end{proof}

\subsection{Feedback control of a monitored quantum system}
Let $\dim\cH=N$, $U$ a compact metric space, $H(a)=H_0+\sum_ja_jH_j$ with $a\in U\subset\R^p$, $\cL^a_*(\rho)=-i[H(a),\rho]+L\rho L^*-\frac12\{L^*L,\rho\}$, and $\ell:\cD_N\times U\to\R$, $\Phi:\cD_N\to\R$ continuous. In the separated (wide-sense) formulation an admissible pair is a filtered space with a Brownian motion $I$, a progressively measurable $U$-valued $u$, and the solution $\rho$ of $\di\rho=\cL^u_*(\rho)\dd t+\Gamma(\rho)\dd I$ (Theorem~\ref{thm:belavkin}). Let $\mathbb A=\{X\in M_N:X=X^*,\ \tr X=1\}$, an affine space of real dimension $N^2-1$ containing $\cD_N$, and let $O\supset\cD_N$ be open in $\mathbb A$. For $W\in C^{1,2}([0,T]\times O)$ the derivatives are $DW(\rho)[\varsigma]$ and $D^2W(\rho)[\varsigma,\varsigma]$ for traceless Hermitian $\varsigma$. We represent $DW(\rho)[\varsigma]=\tr(\varsigma\nabla W(\rho))$ with $\nabla W(\rho)$ Hermitian (defined modulo multiples of $I$). Thus the costate is an observable, the non-commutative counterpart of Hamilton's momentum.

\begin{theorem}[Verification for quantum feedback control]\label{thm:quantumverif}
Let $W\in C^{1,2}([0,T]\times O)$ with $W(T,\cdot)=\Phi$ on $\cD_N$ satisfy, for $(s,\rho)\in[0,T]\times\cD_N$,
\[
-\partial_tW(s,\rho)=\min_{a\in U}\Bigl\{\ell(\rho,a)+\tr\bigl(\cL^a_*(\rho)\nabla W(s,\rho)\bigr)\Bigr\}+\frac12D^2W(s,\rho)\bigl[\Gamma(\rho),\Gamma(\rho)\bigr].
\]
Then $W(t,\rho)\le\E\bigl[\int_t^T\ell(\rho_s,u_s)\dd s+\Phi(\rho_T)\bigr]$ for every admissible pair from $(t,\rho)$; if a measurable minimiser $k(s,\rho)$ yields an admissible closed loop $u_s=k(s,\rho_s)$, it is optimal and $W$ is the value function.
\end{theorem}
\begin{proof}
Note that $\cL^a_*(\rho)$ and $\Gamma(\rho)$ are traceless and Hermitian, so \eqref{eq:SME} is an SDE in $\mathbb A$, and $\rho_s\in\cD_N$. It\^o's formula in the finite-dimensional space $\mathbb A$ gives
\[
\di W(s,\rho_s)=\Bigl(\partial_tW+\tr\bigl(\cL^{u_s}_*(\rho_s)\nabla W\bigr)+\tfrac12D^2W[\Gamma,\Gamma]\Bigr)\di s+DW(s,\rho_s)[\Gamma(\rho_s)]\dd I_s .
\]
On the compact set $[0,T]\times\cD_N$ all coefficients and derivatives are bounded, so the stochastic integral is a martingale and the drift is integrable: $(W,G)$ with $G=\partial_tW+\tr(\cL^a_*\nabla W)+\frac12D^2W[\Gamma,\Gamma]$ is a Dynkin pair. The HJB equation is the inequality \eqref{eq:verifineq} with equality at the minimiser; apply Theorem~\ref{thm:abstract}.
\end{proof}

\begin{remark}\label{rem:quantumHJB}
The HJB equation is degenerate: the diffusion has rank one, and $\Gamma(\rho)=0$ at eigenstates of a Hermitian $L$. For cost functionals linear in the state, Gough, Belavkin and Smolyanov \cite{GBS} showed that it reduces to the traditional Bellman equations of quantum feedback; qubit Bellman equations are studied in \cite{BoutenEdwardsBelavkin}. Lyapunov (suboptimal) feedback stabilising eigenstates \cite{vHSM,MirrahimiVanHandel,LiangAminiMason} corresponds to control-Lyapunov functions $W$ with $\min_a\{\cL^aW\}\le0$. For linear quantum systems the conditional state is Gaussian and governed by a quantum Kalman filter, and certainty equivalence holds \cite{Belavkin80,DohertyJacobs,WisemanMilburnBook}; coherent (measurement-free) feedback is treated in \cite{JamesNurdinPetersen}. Quantum mean-field games and mean-field quantum filtering are developed in \cite{KolokoltsovDQG,KolokoltsovQMFG,ChalalAminiAminiLauriere}.
\end{remark}

\subsection{Gradient-flow structure}
Carlen and Maas \cite{CarlenMaas14,CarlenMaas17} constructed, for quantum Markov semigroups satisfying detailed balance with respect to a faithful invariant state $\sigma$, a Riemannian metric on the interior of $\cD_N$. It is a non-commutative analogue of $W_2$ built from derivations $\partial_jX=[V_j,X]$, for which $\dot\rho=\cL_*\rho$ is the gradient flow of the relative entropy $\tr\rho(\log\rho-\log\sigma)$; see also \cite{MittnenzweigMielke}. In this geometry tangent vectors are generated by observables through the derivations $\partial_j$, just as tangent vectors to $\cP_2$ are generated by gradients of functions in Otto's calculus. This structure underlies the correspondence of Proposition~\ref{prop:flatcostate} below.

\section{Commutative reductions}\label{sec:reductions}

The commutative theory is contained in the non-commutative one, and this section makes the inclusion precise in two ways. Dynamically, the classical filter is the restriction of the quantum filter to a commutative subalgebra. Infinitesimally, the costate on $\cP(X)$, the flat derivative, is the costate on $\cS(C(X))$, an observable.

\begin{proposition}[The Wonham filter is a Belavkin filter]\label{prop:wonham}
Let $Q=(q_{ij})$ be the rate matrix of a Markov chain on $\{1,\dots,n\}$ \textup{(}$q_{ij}\ge0$ for $i\neq j$, rows summing to zero\textup{)}, let $h\in\R^n$, and consider in $M_n$ the operators $L_{ij}=\sqrt{q_{ij}}\,\ket j\bra i$ $(i\neq j)$, $H=0$, and the measured operator $C=\frac12\diag(h)$. Let $\rho$ solve the SME
\begin{align*}
\di\rho=\sum_{i\neq j}\Bigl(L_{ij}\rho L_{ij}^*-\tfrac12\{L_{ij}^*L_{ij},\rho\}\Bigr)\di t&+\Bigl(C\rho C^*-\tfrac12\{C^*C,\rho\}\Bigr)\di t\\
&+\Bigl(C\rho+\rho C^*-\tr\bigl((C+C^*)\rho\bigr)\rho\Bigr)\di I .
\end{align*}
If $\rho_0=\diag(p_0)$ with $p_0$ a probability vector, then $\rho_t=\diag(p_t)$ for all $t$, where $p_t$ solves the Wonham filter \cite{Wonham65}
\[
\di p_t=Q^\T p_t\dd t+\bigl(\diag(h)-(h\cdot p_t)I\bigr)p_t\bigl(\di Y_t-(h\cdot p_t)\dd t\bigr),\qquad \di I_t=\di Y_t-(h\cdot p_t)\dd t .
\]
\end{proposition}
\begin{proof}
The Wonham equation is an SDE in $\R^n$ with locally Lipschitz coefficients; let $p$ be its unique strong solution up to its explosion time $\tau$ and set $\tilde\rho=\diag(p)$ on $[0,\tau)$. For diagonal $\tilde\rho$: $L_{ij}\tilde\rho L_{ij}^*=q_{ij}p_i\proj j$ and $L_{ij}^*L_{ij}=q_{ij}\proj i$, so the jump part equals $\diag\bigl(\sum_{i\neq j}q_{ij}p_i-p_j\sum_{k\neq j}q_{jk}\bigr)_j=\diag(Q^\T p)$, using $q_{jj}=-\sum_{k\neq j}q_{jk}$. Since $C$ is diagonal it commutes with $\tilde\rho$, so $C\tilde\rho C^*-\frac12\{C^*C,\tilde\rho\}=0$. Finally $C\tilde\rho+\tilde\rho C^*=\diag(hp)$ (componentwise product) and $\tr((C+C^*)\tilde\rho)=h\cdot p$, so the innovation term is $\diag\bigl((\diag(h)-h\cdot p)p\bigr)$. Hence $\tilde\rho$ solves the SME on $[0,\tau)$ with the same initial condition, and by pathwise uniqueness for SDEs with locally Lipschitz coefficients $\rho=\tilde\rho$ on $[0,\tau)$. Since $\rho_t\in\cD_n$ is bounded (Theorem~\ref{thm:belavkin}), $p$ cannot explode, so $\tau=\infty$; and $p_t$, the diagonal of $\rho_t\in\cD_n$, is a probability vector.
\end{proof}

Non-commutativity enters only when $[C,\rho]\neq0$ or $H$ has off-diagonal entries. Then the measurement dissipator $C\rho C^*-\frac12\{C^*C,\rho\}$, the back-action, is nonzero, and Theorem~\ref{thm:reduction} shows its qualitative effect.

\begin{proposition}[Flat derivatives are observable-valued costates]\label{prop:flatcostate}
Let $X$ be a compact metric space and $\cA=C(X)$, so that $\cS(\cA)=\cP(X)$ by Proposition~\ref{prop:commstates}. Let $V:\cP(X)\to\R$ and $\mu\in\cP(X)$, and suppose there is $f_\mu\in C(X)$ with
\[
\lim_{\varepsilon\downarrow0}\frac{V(\mu+\varepsilon(\nu-\mu))-V(\mu)}\varepsilon=(\nu-\mu)(f_\mu)\qquad\forall\nu\in\cP(X).
\]
Then $f_\mu$ is unique up to an additive constant, and if $V$ has a flat derivative in the sense of Definition~\ref{def:flat} \textup{(}with $X$ in place of $\R^d$ and continuity on $\cP(X)\times X$\textup{)}, then $f_\mu-\frac{\delta V}{\delta\mu}(\mu,\cdot)$ is constant.
\end{proposition}
\begin{proof}
If $f$ and $f'$ both represent the directional derivative, then $(\nu-\mu)(f-f')=0$ for all $\nu$; with $\nu=\delta_x$ this gives $f(x)-f'(x)=\mu(f-f')$ for all $x$, so $f-f'$ is constant. If $V$ has a flat derivative, then
\[
\varepsilon^{-1}\bigl(V(\mu+\varepsilon(\nu-\mu))-V(\mu)\bigr)=\int_0^1\!\!\int\frac{\delta V}{\delta\mu}\bigl(\mu+s\varepsilon(\nu-\mu),y\bigr)(\nu-\mu)(\di y)\dd s\to(\nu-\mu)\Bigl(\frac{\delta V}{\delta\mu}(\mu,\cdot)\Bigr)
\]
by joint continuity and compactness of $X$ (uniform continuity on $\cP(X)\times X$); so $\frac{\delta V}{\delta\mu}(\mu,\cdot)$ also represents the derivative, and the first part applies.
\end{proof}

Thus on $\cS(\cA)$ the derivative $D_\omega V$ of a value function is (when weak$^*$ continuous) represented by an element of $\cA$ modulo $\R1$, that is, by an observable. For $\cA=C(X)$ it is the flat derivative, and the Lions derivative is its gradient under the derivation $\nabla_x$. In the non-commutative case the Carlen--Maas derivations $[V_j,\cdot]$ play the role of $\nabla_x$. Transport-type dynamics (continuity equations, unitary conjugation) pair with the gradient of the costate, while reweighting-type dynamics (Bayes' rule, branching, measurement) pair with the costate itself. This is why filters and superprocesses are naturally written with flat derivatives, and mean-field control and Transformers with Lions derivatives. In each row of Table~\ref{tab:settings} the costate is therefore a representative of the same object, the differential of the value function with respect to the state, which in classical mechanics is Hamilton's momentum $p=\nabla S$.

Table~\ref{tab:status} summarises the status of the Hamilton--Jacobi--Bellman theory on the various information-state spaces.

\begin{table}[ht]
\centering\small
\renewcommand{\arraystretch}{1.25}
\begin{tabular}{@{}>{\raggedright\arraybackslash}p{2.5cm}>{\raggedright\arraybackslash}p{2.9cm}>{\raggedright\arraybackslash}p{2.9cm}>{\raggedright\arraybackslash}p{4.2cm}@{}}
\toprule
State space & Prediction & Data / noise term & Status\\
\midrule
compact $G$ & $\widetilde{\xi_0}V$ & $\frac12\sum\widetilde{\sigma_k}^{\,2}V$ & finite-dimensional theory; Thms.~\ref{thm:compactverif}, \ref{thm:attitude}\\
$H$ & $\ip{Ax+F}{DV}$ & $\frac12\tr(\Sigma\Sigma^*D^2V)$ & $B$-continuous viscosity \cite{FabbriGozziSwiech}; Navier--Stokes \cite{GSS02,GSS05}\\
$\cP_2(\R^d)$ (MFC) & $\int H(y,\mu,\partial_\mu V)\dd\mu$ & $\partial_y\partial_\mu$; $\partial^2_{\mu\mu}$ (common) & viscosity \cite{CGKPR,SonerYan,DaudinSeeger}; Thms.~\ref{thm:mfcverif}, \ref{thm:lqmf}\\
$\cP(\R^n)$ (filter) & $\int\cL^a\frac{\delta V}{\delta\pi}\dd\pi$ & non-local $\tilde h^\pi\otimes\tilde h^\pi$ & \cite{GozziSwiech00,BCFP,WanXiong}; Thm.~\ref{thm:POverif}\\
$\cM_+(E)$ & $\int(\mathsf A+\beta)\frac{\delta V}{\delta Z}\dd Z$ & local $\gamma\,\delta_{x=x'}$ & recent \cite{Ocello23,CKLT,EHLT}\\
$\cD_N$ & $\tr(\cL^a_*\rho\,\nabla V)$ & $\frac12D^2V[\Gamma,\Gamma]$ & Thm.~\ref{thm:quantumverif}; viscosity: degenerate, with boundary\\
$\cS(\cA)$, $\dim\cH=\infty$ & $D_\omega V[\cL^a_*\omega]$ & $\frac12D^2V[\Gamma,\Gamma]$ & open\\
\bottomrule
\end{tabular}
\caption{Status of dynamic programming on information-state spaces.}
\label{tab:status}
\end{table}

\section{Open problems}\label{sec:open}

The following problems are not claimed or used anywhere in the paper. In each of them the verification side of the theory is available but the corresponding weak-solution theory is not.

\begin{openproblem}[Filtering HJB on compact groups]\label{op:group}
For compact $G$ (e.g.\ $SO(3)$ or $SU(N)$), prove a comparison principle for viscosity solutions of the partially observed HJB equation on $\cP(G)$ of the type in Theorem~\ref{thm:POverif}, and construct $G$-equivariant feedback laws $u=\mathcal U(t,\pi)$.
\end{openproblem}

\begin{openproblem}[Navier--Stokes under partial observation]
Prove well-posedness of the HJB equation on $\cP(H)$ (or on unnormalised measures on $H$) for the partially observed control of the stochastic 2D Navier--Stokes equations with finite-dimensional observations, and synthesise filter-based feedback.
\end{openproblem}

\begin{openproblem}[Normalised filter HJB with unbounded observation]
Establish comparison for the normalised filter HJB equation with unbounded (e.g.\ linear) observation function and degenerate signal noise, together with enough regularity for an optimal feedback and a quantitative description of the dual effect.
\end{openproblem}

\begin{openproblem}[Superprocess control]
Obtain regularity of value functions on $\cM_+(E)$ sufficient for feedback synthesis for controlled superprocesses, beyond exponential-affine value functions.
\end{openproblem}

\begin{openproblem}[Infinite-dimensional quantum feedback]
Develop a viscosity theory for the HJB equation on normal states of $B(\cH)$, $\dim\cH=\infty$ (oscillators, fields), with unbounded GKSL generators; identify a non-commutative gauge function (for instance built from the Carlen--Maas metric) playing the role of the Borwein--Preiss gauge on $\cP_2$.
\end{openproblem}

\begin{openproblem}[Quantum mean-field control]
Prove comparison for the HJB equation on $\cP(\cD_N)$ with common (innovation) noise, and quantitative convergence of $N$-particle quantum feedback control to its mean-field limit.
\end{openproblem}

\begin{openproblem}[Abstract comparison principle]
Find hypotheses on an information-state space $S$ (a closed convex subset of a dual Banach space with a smooth gauge), on the dissipativity of the prediction part, and on the Lipschitz regularity of the noise part, under which comparison holds for the HJB equation of Remark~\ref{rem:HJBform}, so that the known results for $H$, $\cP_2$, $\cP(X)$, $\cM_+(E)$ and $\cD_N$ become special cases.
\end{openproblem}

\begin{openproblem}[Semiclassical limits of quantum dynamic programming]
Proposition~\ref{prop:madelung} links the Schr\"odinger equation to the classical Hamilton--Jacobi equation as $\hbar\to0$. Formulate and prove an analogous limit for the value functions of Theorem~\ref{thm:quantumverif} (for example for spin-$j$ systems as $j\to\infty$, or for coherent-state families of an oscillator), identifying the limiting classical partially observed control problem and its HJB equation on a space of measures.
\end{openproblem}

\section*{Epilogue}
Hamilton's characteristic function described a family of light rays by one function on configuration space. Bellman's value function describes a family of optimal decisions by one function on state space. In the cases studied here that state space is a space of states in the sense of operator algebras: probability measures when the observables commute, density operators when they do not. Carath\'eodory's verification argument is the same throughout; what changes is the meaning of the costate. It is Hamilton's momentum, then an element of the dual of a Lie algebra, then a vector in a Hilbert space, then a function on the underlying space of a measure, and finally an observable.

\section*{Use of Generative-AI tools declaration}
The author used an AI assistant (Claude, Anthropic) for language editing, formatting to the journal's requirements and checking of computations during the revision of this manuscript. All mathematical content was reviewed and verified by the author, who takes full responsibility for it.

\section*{Acknowledgements}
The author thanks the organisers and participants of CMMAI 2026 and VQBIC 2026, where parts of this work were presented.


\begin{thebibliography}{999}
\small

\bibitem{ABB} A.~Agrachev, D.~Barilari and U.~Boscain, \emph{A Comprehensive Introduction to Sub-Riemannian Geometry}, Cambridge Stud. Adv. Math. 181, Cambridge Univ. Press, 2020.

\bibitem{AgrachevSachkov} A.~A. Agrachev and Yu.~L. Sachkov, \emph{Control Theory from the Geometric Viewpoint}, Springer, Berlin, 2004.

\bibitem{AgrachevSarychev} A.~A. Agrachev and A.~V. Sarychev, Navier--Stokes equations: controllability by means of low modes forcing, \emph{J. Math. Fluid Mech.} \textbf{7} (2005), 108--152.

\bibitem{AGS} L.~Ambrosio, N.~Gigli and G.~Savar\'e, \emph{Gradient Flows in Metric Spaces and in the Space of Probability Measures}, 2nd ed., Birkh\"auser, Basel, 2008.

\bibitem{Arnold} V.~I. Arnold, \emph{Mathematical Methods of Classical Mechanics}, Springer, New York, 1978.

\bibitem{Astrom} K.~J. \AA str\"om, Optimal control of Markov processes with incomplete state information, \emph{J. Math. Anal. Appl.} \textbf{10} (1965), 174--205.

\bibitem{AzagraFerreraLopez} D.~Azagra, J.~Ferrera and F.~L\'opez-Mesas, Nonsmooth analysis and Hamilton--Jacobi equations on Riemannian manifolds, \emph{J. Funct. Anal.} \textbf{220} (2005), 304--361.

\bibitem{BainCrisan} A.~Bain and D.~Crisan, \emph{Fundamentals of Stochastic Filtering}, Springer, New York, 2009.

\bibitem{BCFP} E.~Bandini, A.~Cosso, M.~Fuhrman and H.~Pham, Randomized filtering and Bellman equation in Wasserstein space for partial observation control problem, \emph{Stochastic Process. Appl.} \textbf{129} (2019), 674--711.

\bibitem{BarbuSritharan98} V.~Barbu and S.~S. Sritharan, $H^\infty$-control theory of fluid dynamics, \emph{Proc. R. Soc. Lond. A} \textbf{454} (1998), 3009--3033.

\bibitem{BarbuSritharan01} V.~Barbu and S.~S. Sritharan, Flow invariance preserving feedback controllers for the Navier--Stokes equation, \emph{J. Math. Anal. Appl.} \textbf{255} (2001), 281--307.

\bibitem{BarchielliGregoratti} A.~Barchielli and M.~Gregoratti, \emph{Quantum Trajectories and Measurements in Continuous Time}, Lecture Notes in Phys. 782, Springer, Berlin, 2009.

\bibitem{BarrauBonnabel} A.~Barrau and S.~Bonnabel, The invariant extended Kalman filter as a stable observer, \emph{IEEE Trans. Automat. Control} \textbf{62} (2017), 1797--1812.

\bibitem{Belavkin80} V.~P. Belavkin, Quantum filtering of Markov signals with white quantum noise, \emph{Radiotekhnika i Elektronika} \textbf{25} (1980), 1445--1453.

\bibitem{Belavkin83} V.~P. Belavkin, Theory of the control of observable quantum systems, \emph{Automat. Remote Control} \textbf{44} (1983), 178--188.

\bibitem{Belavkin89} V.~P. Belavkin, Nondemolition measurements, nonlinear filtering and dynamic programming of quantum stochastic processes, in \emph{Modeling and Control of Systems}, Lecture Notes in Control and Inform. Sci. 121, Springer, Berlin, 1989, 245--265.

\bibitem{Belavkin92} V.~P. Belavkin, Quantum stochastic calculus and quantum nonlinear filtering, \emph{J. Multivariate Anal.} \textbf{42} (1992), 171--201.

\bibitem{Bellman52} R.~Bellman, On the theory of dynamic programming, \emph{Proc. Natl. Acad. Sci. USA} \textbf{38} (1952), 716--719.

\bibitem{Bellman57} R.~Bellman, \emph{Dynamic Programming}, Princeton Univ. Press, Princeton, NJ, 1957.

\bibitem{BenamouBrenier} J.-D. Benamou and Y.~Brenier, A computational fluid mechanics solution to the Monge--Kantorovich mass transfer problem, \emph{Numer. Math.} \textbf{84} (2000), 375--393.

\bibitem{Bensoussan92} A.~Bensoussan, \emph{Stochastic Control of Partially Observable Systems}, Cambridge Univ. Press, Cambridge, 1992.

\bibitem{BDDM} A.~Bensoussan, G.~Da Prato, M.~C. Delfour and S.~K. Mitter, \emph{Representation and Control of Infinite Dimensional Systems}, 2nd ed., Birkh\"auser, Boston, 2007.

\bibitem{Bieske} T.~Bieske, On infinite harmonic functions on the Heisenberg group, \emph{Comm. Partial Differential Equations} \textbf{27} (2002), 727--761.

\bibitem{BonnabelMartinRouchon} S.~Bonnabel, P.~Martin and P.~Rouchon, Symmetry-preserving observers, \emph{IEEE Trans. Automat. Control} \textbf{53} (2008), 2514--2526.

\bibitem{BCFH} B.~Bonnet, C.~Cipriani, M.~Fornasier and H.~Huang, A measure theoretical approach to the mean-field maximum principle for training NeurODEs, \emph{Nonlinear Anal.} \textbf{227} (2023), Paper No. 113161.

\bibitem{BoutenEdwardsBelavkin} L.~Bouten, S.~Edwards and V.~P. Belavkin, Bellman equations for optimal feedback control of qubit states, \emph{J. Phys. B} \textbf{38} (2005), 151--160.

\bibitem{BvHJ} L.~Bouten, R.~van Handel and M.~R. James, An introduction to quantum filtering, \emph{SIAM J. Control Optim.} \textbf{46} (2007), 2199--2241.

\bibitem{BratteliRobinson} O.~Bratteli and D.~W. Robinson, \emph{Operator Algebras and Quantum Statistical Mechanics 1}, 2nd ed., Springer, Berlin, 1987.

\bibitem{Brockett72} R.~W. Brockett, System theory on group manifolds and coset spaces, \emph{SIAM J. Control} \textbf{10} (1972), 265--284.

\bibitem{Brockett82} R.~W. Brockett, Control theory and singular Riemannian geometry, in \emph{New Directions in Applied Mathematics} (P.~J. Hilton and G.~S. Young, eds.), Springer, New York, 1982, 11--27.

\bibitem{Brockett83} R.~W. Brockett, Asymptotic stability and feedback stabilization, in \emph{Differential Geometric Control Theory}, Birkh\"auser, Boston, 1983, 181--191.

\bibitem{BrunoPasqualottoAgazzi} G.~Bruno, F.~Pasqualotto and A.~Agazzi, Emergence of meta-stable clustering in mean-field transformer models, in \emph{Proc. International Conference on Learning Representations (ICLR 2025)}; arXiv:2410.23228.

\bibitem{BLPR} R.~Buckdahn, J.~Li, S.~Peng and C.~Rainer, Mean-field stochastic differential equations and associated PDEs, \emph{Ann. Probab.} \textbf{45} (2017), 824--878.

\bibitem{BulloLewis} F.~Bullo and A.~D. Lewis, \emph{Geometric Control of Mechanical Systems}, Springer, New York, 2005.

\bibitem{CannarsaDaPrato} P.~Cannarsa and G.~Da Prato, Second-order Hamilton--Jacobi equations in infinite dimensions, \emph{SIAM J. Control Optim.} \textbf{29} (1991), 474--492.

\bibitem{Caratheodory} C.~Carath\'eodory, \emph{Variationsrechnung und partielle Differentialgleichungen erster Ordnung}, Teubner, Leipzig, 1935.

\bibitem{CardaliaguetNotes} P.~Cardaliaguet, Notes on mean field games (from P.-L. Lions' lectures at Coll\`ege de France), lecture notes, 2010, revised 2013.

\bibitem{CDLL} P.~Cardaliaguet, F.~Delarue, J.-M. Lasry and P.-L. Lions, \emph{The Master Equation and the Convergence Problem in Mean Field Games}, Ann. of Math. Stud. 201, Princeton Univ. Press, Princeton, NJ, 2019.

\bibitem{CarlenMaas14} E.~A. Carlen and J.~Maas, An analog of the 2-Wasserstein metric in non-commutative probability under which the fermionic Fokker--Planck equation is gradient flow for the entropy, \emph{Comm. Math. Phys.} \textbf{331} (2014), 887--926.

\bibitem{CarlenMaas17} E.~A. Carlen and J.~Maas, Gradient flow and entropy inequalities for quantum Markov semigroups with detailed balance, \emph{J. Funct. Anal.} \textbf{273} (2017), 1810--1869.

\bibitem{CarmonaDelarue} R.~Carmona and F.~Delarue, \emph{Probabilistic Theory of Mean Field Games with Applications I--II}, Springer, Cham, 2018.

\bibitem{ChalalAminiAminiLauriere} S.~Chalal, N.~H. Amini, H.~Amini and M.~Lauri\`ere, Dynamic programming principle and stabilization for mean-field quantum filtering systems, arXiv:2602.12472, 2026.

\bibitem{CCD} J.-F. Chassagneux, D.~Crisan and F.~Delarue, A probabilistic approach to classical solutions of the master equation for large population equilibria, \emph{Mem. Amer. Math. Soc.} \textbf{280} (2022), no.~1379.

\bibitem{CheungTaiQiu} H.~Cheung, H.~M. Tai and J.~Qiu, Viscosity solutions of a class of second order Hamilton--Jacobi--Bellman equations in the Wasserstein space, \emph{Appl. Math. Optim.} \textbf{91} (2025), Paper No. 23.

\bibitem{Choi} M.-D. Choi, Completely positive linear maps on complex matrices, \emph{Linear Algebra Appl.} \textbf{10} (1975), 285--290.

\bibitem{Chow} W.-L. Chow, \"Uber Systeme von linearen partiellen Differentialgleichungen erster Ordnung, \emph{Math. Ann.} \textbf{117} (1939), 98--105.

\bibitem{Claisse18} J.~Claisse, Optimal control of branching diffusion processes: a finite horizon problem, \emph{Ann. Appl. Probab.} \textbf{28} (2018), 1--34.

\bibitem{CKLT} J.~Claisse, J.~Kang, T.~Lan and X.~Tan, Optimal control of McKean--Vlasov branching diffusion processes, arXiv:2512.00633, 2025.

\bibitem{Cole} J.~D. Cole, On a quasi-linear parabolic equation occurring in aerodynamics, \emph{Quart. Appl. Math.} \textbf{9} (1951), 225--236.

\bibitem{Connes} A.~Connes, \emph{Noncommutative Geometry}, Academic Press, San Diego, 1994.

\bibitem{Coron} J.-M. Coron, \emph{Control and Nonlinearity}, Math. Surveys Monogr. 136, Amer. Math. Soc., Providence, RI, 2007.

\bibitem{CGKPR} A.~Cosso, F.~Gozzi, I.~Kharroubi, H.~Pham and M.~Rosestolato, Master Bellman equation in the Wasserstein space: uniqueness of viscosity solutions, \emph{Trans. Amer. Math. Soc.} \textbf{377} (2024), 31--83.

\bibitem{CEL84} M.~G. Crandall, L.~C. Evans and P.-L. Lions, Some properties of viscosity solutions of Hamilton--Jacobi equations, \emph{Trans. Amer. Math. Soc.} \textbf{282} (1984), 487--502.

\bibitem{CIL} M.~G. Crandall, H.~Ishii and P.-L. Lions, User's guide to viscosity solutions of second order partial differential equations, \emph{Bull. Amer. Math. Soc. (N.S.)} \textbf{27} (1992), 1--67.

\bibitem{CrandallLions83} M.~G. Crandall and P.-L. Lions, Viscosity solutions of Hamilton--Jacobi equations, \emph{Trans. Amer. Math. Soc.} \textbf{277} (1983), 1--42.

\bibitem{CrandallLionsI} M.~G. Crandall and P.-L. Lions, Hamilton--Jacobi equations in infinite dimensions. I. Uniqueness of viscosity solutions, \emph{J. Funct. Anal.} \textbf{62} (1985), 379--396.

\bibitem{CrandallLionsIV} M.~G. Crandall and P.-L. Lions, Hamilton--Jacobi equations in infinite dimensions. IV. Hamiltonians with unbounded linear terms, \emph{J. Funct. Anal.} \textbf{90} (1990), 237--283.

\bibitem{CrandallLionsVII} M.~G. Crandall and P.-L. Lions, Hamilton--Jacobi equations in infinite dimensions. VII. The HJB equation is not always satisfied, \emph{J. Funct. Anal.} \textbf{125} (1994), 111--148.

\bibitem{DAlessandro} D.~D'Alessandro, \emph{Introduction to Quantum Control and Dynamics}, 2nd ed., CRC Press, Boca Raton, FL, 2021.

\bibitem{DaPratoDebussche} G.~Da Prato and A.~Debussche, Dynamic programming for the stochastic Navier--Stokes equations, \emph{M2AN Math. Model. Numer. Anal.} \textbf{34} (2000), 459--475.

\bibitem{DaPratoZabczyk} G.~Da Prato and J.~Zabczyk, \emph{Stochastic Equations in Infinite Dimensions}, 2nd ed., Cambridge Univ. Press, Cambridge, 2014.

\bibitem{DaudinSeeger} S.~Daudin and B.~Seeger, A comparison principle for semilinear Hamilton--Jacobi--Bellman equations in the Wasserstein space, \emph{Calc. Var. Partial Differential Equations} \textbf{63} (2024), Paper No. 106.

\bibitem{Davies} E.~B. Davies, \emph{Quantum Theory of Open Systems}, Academic Press, London, 1976.

\bibitem{Dawson} D.~A. Dawson, Measure-valued Markov processes, in \emph{\'Ecole d'\'Et\'e de Probabilit\'es de Saint-Flour XXI---1991}, Lecture Notes in Math. 1541, Springer, Berlin, 1993, 1--260.

\bibitem{Dirac1925} P.~A.~M. Dirac, The fundamental equations of quantum mechanics, \emph{Proc. R. Soc. Lond. A} \textbf{109} (1925), 642--653.

\bibitem{Dirac1933} P.~A.~M. Dirac, The Lagrangian in quantum mechanics, \emph{Phys. Z. Sowjetunion} \textbf{3} (1933), 64--72.

\bibitem{DohertyJacobs} A.~C. Doherty and K.~Jacobs, Feedback control of quantum systems using continuous state estimation, \emph{Phys. Rev. A} \textbf{60} (1999), 2700--2711.

\bibitem{Dragoni} F.~Dragoni, Metric Hopf--Lax formula with semicontinuous data, \emph{Discrete Contin. Dyn. Syst.} \textbf{17} (2007), 713--729.

\bibitem{DuncanThesis} T.~E. Duncan, \emph{Probability Densities for Diffusion Processes with Applications to Nonlinear Filtering Theory and Detection Theory}, Ph.D. thesis, Stanford University, 1967.

\bibitem{Duncan77} T.~E. Duncan, Some filtering results in Riemann manifolds, \emph{Inform. and Control} \textbf{35} (1977), 182--195.

\bibitem{E17} W.~E, A proposal on machine learning via dynamical systems, \emph{Commun. Math. Stat.} \textbf{5} (2017), 1--11.

\bibitem{EHanLi} W.~E, J.~Han and Q.~Li, A mean-field optimal control formulation of deep learning, \emph{Res. Math. Sci.} \textbf{6} (2019), Paper No. 10.

\bibitem{EHLT} I.~Ekren, X.~He, T.~Lan and X.~Tan, Comparison of viscosity solutions for a class of non-linear PDEs on the space of finite nonnegative measures, arXiv:2601.10586, 2026.

\bibitem{Etheridge} A.~M. Etheridge, \emph{An Introduction to Superprocesses}, Univ. Lecture Ser. 20, Amer. Math. Soc., Providence, RI, 2000.

\bibitem{Evans} L.~C. Evans, \emph{Partial Differential Equations}, 2nd ed., Grad. Stud. Math. 19, Amer. Math. Soc., Providence, RI, 2010.

\bibitem{FabbriGozziSwiech} G.~Fabbri, F.~Gozzi and A.~\'Swi\k{e}ch, \emph{Stochastic Optimal Control in Infinite Dimension}, Springer, Cham, 2017.

\bibitem{FattoriniSritharan92} H.~O. Fattorini and S.~S. Sritharan, Existence of optimal controls for viscous flow problems, \emph{Proc. R. Soc. Lond. A} \textbf{439} (1992), 81--102.

\bibitem{FattoriniSritharan94} H.~O. Fattorini and S.~S. Sritharan, Necessary and sufficient conditions for optimal controls in viscous flow problems, \emph{Proc. Roy. Soc. Edinburgh Sect. A} \textbf{124} (1994), 211--251.

\bibitem{FernandoSritharan} B.~P.~W. Fernando and S.~S. Sritharan, Nonlinear filtering of stochastic Navier--Stokes equation with It\^o--L\'evy noise, \emph{Stoch. Anal. Appl.} \textbf{31} (2013), 381--426.

\bibitem{Feynman} R.~P. Feynman, Space-time approach to non-relativistic quantum mechanics, \emph{Rev. Modern Phys.} \textbf{20} (1948), 367--387.

\bibitem{Fleming78} W.~H. Fleming, Exit probabilities and optimal stochastic control, \emph{Appl. Math. Optim.} \textbf{4} (1978), 329--346.

\bibitem{FlemingMitter} W.~H. Fleming and S.~K. Mitter, Optimal control and nonlinear filtering for nondegenerate diffusion processes, \emph{Stochastics} \textbf{8} (1982), 63--77.

\bibitem{FlemingPardoux} W.~H. Fleming and E.~Pardoux, Optimal control for partially observed diffusions, \emph{SIAM J. Control Optim.} \textbf{20} (1982), 261--285.

\bibitem{FlemingRishel} W.~H. Fleming and R.~W. Rishel, \emph{Deterministic and Stochastic Optimal Control}, Springer, New York, 1975.

\bibitem{FlemingSoner} W.~H. Fleming and H.~M. Soner, \emph{Controlled Markov Processes and Viscosity Solutions}, 2nd ed., Springer, New York, 2006.

\bibitem{FuhrmanPhamRuda} M.~Fuhrman, H.~Pham and S.~Rud\`a, Optimal control of McKean--Vlasov systems under partial observation and hidden Markov switching, arXiv:2601.09311, 2026.

\bibitem{FuhrmanTessitore} M.~Fuhrman and G.~Tessitore, Nonlinear Kolmogorov equations in infinite dimensional spaces: the backward stochastic differential equations approach and applications to optimal control, \emph{Ann. Probab.} \textbf{30} (2002), 1397--1465.

\bibitem{FKK} M.~Fujisaki, G.~Kallianpur and H.~Kunita, Stochastic differential equations for the nonlinear filtering problem, \emph{Osaka J. Math.} \textbf{9} (1972), 19--40.

\bibitem{Gaveau} B.~Gaveau, Principe de moindre action, propagation de la chaleur et estim\'ees sous elliptiques sur certains groupes nilpotents, \emph{Acta Math.} \textbf{139} (1977), 95--153.

\bibitem{GelfandNaimark} I.~Gelfand and M.~Neumark, On the imbedding of normed rings into the ring of operators in Hilbert space, \emph{Rec. Math. [Mat. Sbornik] N.S.} \textbf{12(54)} (1943), 197--217.

\bibitem{GKPR} B.~Geshkovski, H.~Koubbi, Y.~Polyanskiy and P.~Rigollet, Dynamic metastability in the self-attention model, arXiv:2410.06833, 2024.

\bibitem{GLPR} B.~Geshkovski, C.~Letrouit, Y.~Polyanskiy and P.~Rigollet, A mathematical perspective on Transformers, \emph{Bull. Amer. Math. Soc. (N.S.)} \textbf{62} (2025), 427--479.

\bibitem{GRRB} B.~Geshkovski, P.~Rigollet and D.~Ruiz-Balet, Measure-to-measure interpolation using Transformers, arXiv:2411.04551, 2024.

\bibitem{Goldstine} H.~H. Goldstine, \emph{A History of the Calculus of Variations from the 17th through the 19th Century}, Springer, New York, 1980.

\bibitem{GKS} V.~Gorini, A.~Kossakowski and E.~C.~G. Sudarshan, Completely positive dynamical semigroups of $N$-level systems, \emph{J. Math. Phys.} \textbf{17} (1976), 821--825.

\bibitem{GBS} J.~Gough, V.~P. Belavkin and O.~G. Smolyanov, Hamilton--Jacobi--Bellman equations for quantum optimal feedback control, \emph{J. Opt. B Quantum Semiclass. Opt.} \textbf{7} (2005), S237--S244.

\bibitem{Gozzi95} F.~Gozzi, Regularity of solutions of a second order Hamilton--Jacobi equation and application to a control problem, \emph{Comm. Partial Differential Equations} \textbf{20} (1995), 775--826.

\bibitem{GSS02} F.~Gozzi, S.~S. Sritharan and A.~\'Swi\k{e}ch, Viscosity solutions of dynamic-programming equations for the optimal control of the two-dimensional Navier--Stokes equations, \emph{Arch. Ration. Mech. Anal.} \textbf{163} (2002), 295--327.

\bibitem{GSS05} F.~Gozzi, S.~S. Sritharan and A.~\'Swi\k{e}ch, Bellman equations associated to the optimal feedback control of stochastic Navier--Stokes equations, \emph{Comm. Pure Appl. Math.} \textbf{58} (2005), 671--700.

\bibitem{GozziSwiech00} F.~Gozzi and A.~\'Swi\k{e}ch, Hamilton--Jacobi--Bellman equations for the optimal control of the Duncan--Mortensen--Zakai equation, \emph{J. Funct. Anal.} \textbf{172} (2000), 466--510.

\bibitem{HairerMattingly} M.~Hairer and J.~C. Mattingly, Ergodicity of the 2D Navier--Stokes equations with degenerate stochastic forcing, \emph{Ann. of Math. (2)} \textbf{164} (2006), 993--1032.

\bibitem{Hamilton1828} W.~R. Hamilton, Theory of systems of rays, \emph{Trans. Roy. Irish Acad.} \textbf{15} (1828), 69--174.

\bibitem{Hamilton1834} W.~R. Hamilton, On a general method in dynamics, \emph{Philos. Trans. Roy. Soc. London} \textbf{124} (1834), 247--308.

\bibitem{Hamilton1835} W.~R. Hamilton, Second essay on a general method in dynamics, \emph{Philos. Trans. Roy. Soc. London} \textbf{125} (1835), 95--144.

\bibitem{Hopf50} E.~Hopf, The partial differential equation $u_t+uu_x=\mu u_{xx}$, \emph{Comm. Pure Appl. Math.} \textbf{3} (1950), 201--230.

\bibitem{Hopf65} E.~Hopf, Generalized solutions of non-linear equations of first order, \emph{J. Math. Mech.} \textbf{14} (1965), 951--973.

\bibitem{Hsu} E.~P. Hsu, \emph{Stochastic Analysis on Manifolds}, Grad. Stud. Math. 38, Amer. Math. Soc., Providence, RI, 2002.

\bibitem{HMC} M.~Huang, R.~P. Malham\'e and P.~E. Caines, Large population stochastic dynamic games: closed-loop McKean--Vlasov systems and the Nash certainty equivalence principle, \emph{Commun. Inf. Syst.} \textbf{6} (2006), 221--252.

\bibitem{HudsonParthasarathy} R.~L. Hudson and K.~R. Parthasarathy, Quantum It\^o's formula and stochastic evolutions, \emph{Comm. Math. Phys.} \textbf{93} (1984), 301--323.

\bibitem{IkedaWatanabe} N.~Ikeda and S.~Watanabe, \emph{Stochastic Differential Equations and Diffusion Processes}, 2nd ed., North-Holland, Amsterdam, 1989.

\bibitem{Isaacs} R.~Isaacs, \emph{Differential Games}, Wiley, New York, 1965.

\bibitem{Ishii87} H.~Ishii, Perron's method for Hamilton--Jacobi equations, \emph{Duke Math. J.} \textbf{55} (1987), 369--384.

\bibitem{Jacobi1837a} C.~G.~J. Jacobi, Zur Theorie der Variations-Rechnung und der Differential-Gleichungen, \emph{J. Reine Angew. Math.} \textbf{17} (1837), 68--82.

\bibitem{Jacobi1837b} C.~G.~J. Jacobi, \"Uber die Reduction der Integration der partiellen Differentialgleichungen erster Ordnung zwischen irgend einer Zahl Variabeln auf die Integration eines einzigen Systemes gew\"ohnlicher Differentialgleichungen, \emph{J. Reine Angew. Math.} \textbf{17} (1837), 97--162.

\bibitem{JacobiVorlesungen} C.~G.~J. Jacobi, \emph{Vorlesungen \"uber Dynamik}, ed. A.~Clebsch, Reimer, Berlin, 1866.

\bibitem{JamesNurdinPetersen} M.~R. James, H.~I. Nurdin and I.~R. Petersen, $H^\infty$ control of linear quantum stochastic systems, \emph{IEEE Trans. Automat. Control} \textbf{53} (2008), 1787--1803.

\bibitem{Jensen88} R.~Jensen, The maximum principle for viscosity solutions of fully nonlinear second order partial differential equations, \emph{Arch. Ration. Mech. Anal.} \textbf{101} (1988), 1--27.

\bibitem{JKO} R.~Jordan, D.~Kinderlehrer and F.~Otto, The variational formulation of the Fokker--Planck equation, \emph{SIAM J. Math. Anal.} \textbf{29} (1998), 1--17.

\bibitem{Jurdjevic} V.~Jurdjevic, \emph{Geometric Control Theory}, Cambridge Univ. Press, Cambridge, 1997.

\bibitem{JurdjevicSussmann} V.~Jurdjevic and H.~J. Sussmann, Control systems on Lie groups, \emph{J. Differential Equations} \textbf{12} (1972), 313--329.

\bibitem{KallianpurStriebel} G.~Kallianpur and C.~Striebel, Estimation of stochastic systems: arbitrary system process with additive white noise observation errors, \emph{Ann. Math. Statist.} \textbf{39} (1968), 785--801.

\bibitem{Kalman60} R.~E. Kalman, Contributions to the theory of optimal control, \emph{Bol. Soc. Mat. Mexicana (2)} \textbf{5} (1960), 102--119.

\bibitem{KalmanBucy} R.~E. Kalman and R.~S. Bucy, New results in linear filtering and prediction theory, \emph{J. Basic Eng.} \textbf{83} (1961), 95--108.

\bibitem{KhanejaBrockettGlaser} N.~Khaneja, R.~Brockett and S.~J. Glaser, Time optimal control in spin systems, \emph{Phys. Rev. A} \textbf{63} (2001), 032308.

\bibitem{KharroubiOcello} I.~Kharroubi and A.~Ocello, Optimal stopping of branching diffusion processes, arXiv:2401.12811, 2024.

\bibitem{KolokoltsovDQG} V.~N. Kolokoltsov, Dynamic quantum games, \emph{Dyn. Games Appl.} \textbf{12} (2022), 552--573.

\bibitem{KolokoltsovQMFG} V.~N. Kolokoltsov, Quantum mean-field games, \emph{Ann. Appl. Probab.} \textbf{32} (2022), 2254--2288.

\bibitem{Kraus} K.~Kraus, \emph{States, Effects, and Operations}, Lecture Notes in Phys. 190, Springer, Berlin, 1983.

\bibitem{Krylov} N.~V. Krylov, \emph{Controlled Diffusion Processes}, Springer, New York, 1980.

\bibitem{KurtzOcone} T.~G. Kurtz and D.~L. Ocone, Unique characterization of conditional distributions in nonlinear filtering, \emph{Ann. Probab.} \textbf{16} (1988), 80--107.

\bibitem{Kushner64} H.~J. Kushner, On the differential equations satisfied by conditional probability densities of Markov processes, with applications, \emph{SIAM J. Control} \textbf{2} (1964), 106--119.

\bibitem{Lanczos} C.~Lanczos, \emph{The Variational Principles of Mechanics}, Univ. of Toronto Press, Toronto, 1949.

\bibitem{LasryLions} J.-M. Lasry and P.-L. Lions, Mean field games, \emph{Japan. J. Math.} \textbf{2} (2007), 229--260.

\bibitem{Lax57} P.~D. Lax, Hyperbolic systems of conservation laws II, \emph{Comm. Pure Appl. Math.} \textbf{10} (1957), 537--566.

\bibitem{Li} Z.~Li, \emph{Measure-Valued Branching Markov Processes}, Springer, Heidelberg, 2011.

\bibitem{LiangAminiMason} W.~Liang, N.~H. Amini and P.~Mason, On exponential stabilization of $N$-level quantum angular momentum systems, \emph{SIAM J. Control Optim.} \textbf{57} (2019), 3939--3960.

\bibitem{Lindblad} G.~Lindblad, On the generators of quantum dynamical semigroups, \emph{Comm. Math. Phys.} \textbf{48} (1976), 119--130.

\bibitem{LionsPitman} P.-L. Lions, \emph{Generalized Solutions of Hamilton--Jacobi Equations}, Research Notes in Math. 69, Pitman, Boston, 1982.

\bibitem{LionsCPDE83} P.-L. Lions, Optimal control of diffusion processes and Hamilton--Jacobi--Bellman equations, Parts I--II, \emph{Comm. Partial Differential Equations} \textbf{8} (1983), 1101--1174 and 1229--1276.

\bibitem{LionsZakai} P.-L. Lions, Viscosity solutions of fully nonlinear second order equations and optimal stochastic control in infinite dimensions. Part II: optimal control of Zakai's equation, in \emph{Stochastic Partial Differential Equations and Applications II}, Lecture Notes in Math. 1390, Springer, Berlin, 1989, 147--170.

\bibitem{LionsCdF} P.-L. Lions, Th\'eorie des jeux de champ moyen et applications, Cours au Coll\`ege de France, 2006--2012.

\bibitem{Madelung} E.~Madelung, Quantentheorie in hydrodynamischer Form, \emph{Z. Phys.} \textbf{40} (1927), 322--326.

\bibitem{MahonyHamelPflimlin} R.~Mahony, T.~Hamel and J.-M. Pflimlin, Nonlinear complementary filters on the special orthogonal group, \emph{IEEE Trans. Automat. Control} \textbf{53} (2008), 1203--1218.

\bibitem{Manca} L.~Manca, On the dynamic programming approach for the 3D Navier--Stokes equations, \emph{Appl. Math. Optim.} \textbf{57} (2008), 329--348.

\bibitem{MenaldiSritharan} J.-L. Menaldi and S.~S. Sritharan, Stochastic 2-D Navier--Stokes equation, \emph{Appl. Math. Optim.} \textbf{46} (2002), 31--53.

\bibitem{MirrahimiVanHandel} M.~Mirrahimi and R.~van Handel, Stabilizing feedback controls for quantum systems, \emph{SIAM J. Control Optim.} \textbf{46} (2007), 445--467.

\bibitem{MittnenzweigMielke} M.~Mittnenzweig and A.~Mielke, An entropic gradient structure for Lindblad equations and couplings of quantum systems to macroscopic models, \emph{J. Stat. Phys.} \textbf{167} (2017), 205--233.

\bibitem{Montgomery} R.~Montgomery, \emph{A Tour of Subriemannian Geometries, Their Geodesics and Applications}, Math. Surveys Monogr. 91, Amer. Math. Soc., Providence, RI, 2002.

\bibitem{Mortensen} R.~E. Mortensen, \emph{Optimal Control of Continuous-Time Stochastic Systems}, Ph.D. thesis, University of California, Berkeley, 1966.

\bibitem{Moy} S.-T.~C. Moy, Characterizations of conditional expectation as a transformation on function spaces, \emph{Pacific J. Math.} \textbf{4} (1954), 47--63.

\bibitem{MLS} R.~M. Murray, Z.~Li and S.~S. Sastry, \emph{A Mathematical Introduction to Robotic Manipulation}, CRC Press, Boca Raton, FL, 1994.

\bibitem{NakaneFraser} M.~Nakane and C.~G. Fraser, The early history of Hamilton--Jacobi dynamics 1834--1837, \emph{Centaurus} \textbf{44} (2002), 161--227.

\bibitem{Ocello23} A.~Ocello, Controlled superprocesses and HJB equation in the space of finite measures, arXiv:2306.15962, 2023.

\bibitem{Ocello26} A.~Ocello, Controlled interacting branching diffusion processes: a viscosity approach, arXiv:2601.11294, 2026.

\bibitem{Otto} F.~Otto, The geometry of dissipative evolution equations: the porous medium equation, \emph{Comm. Partial Differential Equations} \textbf{26} (2001), 101--174.

\bibitem{Parthasarathy} K.~R. Parthasarathy, \emph{An Introduction to Quantum Stochastic Calculus}, Birkh\"auser, Basel, 1992.

\bibitem{PeschPlail} H.~J. Pesch and M.~Plail, The maximum principle of optimal control: a history of ingenious ideas and missed opportunities, \emph{Control Cybernet.} \textbf{38} (2009), 973--995.

\bibitem{Pham16} H.~Pham, Linear quadratic optimal control of conditional McKean--Vlasov equation with random coefficients and applications, \emph{Probab. Uncertain. Quant. Risk} \textbf{1} (2016), Paper No. 7.

\bibitem{Pontryagin} L.~S. Pontryagin, V.~G. Boltyanskii, R.~V. Gamkrelidze and E.~F. Mishchenko, \emph{The Mathematical Theory of Optimal Processes}, Interscience, New York, 1962.

\bibitem{Rashevskii} P.~K. Rashevskii, Any two points of a totally nonholonomic space may be connected by an admissible line, \emph{Uch. Zap. Ped. Inst. im. Liebknechta, Ser. Phys. Math.} \textbf{2} (1938), 83--94 (in Russian).

\bibitem{RuizBaletZuazua} D.~Ruiz-Balet and E.~Zuazua, Neural ODE control for classification, approximation, and transport, \emph{SIAM Rev.} \textbf{65} (2023), 735--773.

\bibitem{Rund} H.~Rund, \emph{The Hamilton--Jacobi Theory in the Calculus of Variations}, Van Nostrand, London, 1966.

\bibitem{Schrodinger} E.~Schr\"odinger, Quantisierung als Eigenwertproblem (Zweite Mitteilung), \emph{Ann. Phys.} \textbf{79} (1926), 489--527.

\bibitem{Segal} I.~E. Segal, Irreducible representations of operator algebras, \emph{Bull. Amer. Math. Soc.} \textbf{53} (1947), 73--88.

\bibitem{SonerYan} H.~M. Soner and Q.~Yan, Viscosity solutions for McKean--Vlasov control on a torus, \emph{SIAM J. Control Optim.} \textbf{62} (2024), 903--923.

\bibitem{Sritharan91} S.~S. Sritharan, Dynamic programming of the Navier--Stokes equations, \emph{Systems Control Lett.} \textbf{16} (1991), 299--307.

\bibitem{Sritharan98} S.~S. Sritharan (ed.), \emph{Optimal Control of Viscous Flow}, SIAM, Philadelphia, 1998.

\bibitem{SritharanSundar} S.~S. Sritharan and P.~Sundar, Large deviations for the two-dimensional Navier--Stokes equations with multiplicative noise, \emph{Stochastic Process. Appl.} \textbf{116} (2006), 1636--1659.

\bibitem{Stinespring} W.~F. Stinespring, Positive functions on $C^*$-algebras, \emph{Proc. Amer. Math. Soc.} \textbf{6} (1955), 211--216.

\bibitem{Stratonovich} R.~L. Stratonovich, Conditional Markov processes, \emph{Theory Probab. Appl.} \textbf{5} (1960), 156--178.

\bibitem{Swiech94} A.~\'Swi\k{e}ch, ``Unbounded'' second order partial differential equations in infinite-dimensional Hilbert spaces, \emph{Comm. Partial Differential Equations} \textbf{19} (1994), 1999--2036.

\bibitem{Takesaki} M.~Takesaki, Conditional expectations in von Neumann algebras, \emph{J. Funct. Anal.} \textbf{9} (1972), 306--321.

\bibitem{Tomiyama} J.~Tomiyama, On the projection of norm one in $W^*$-algebras, \emph{Proc. Japan Acad.} \textbf{33} (1957), 608--612.

\bibitem{Umegaki} H.~Umegaki, Conditional expectation in an operator algebra, \emph{T\^ohoku Math. J. (2)} \textbf{6} (1954), 177--181.

\bibitem{vHSM} R.~van Handel, J.~K. Stockton and H.~Mabuchi, Feedback control of quantum state reduction, \emph{IEEE Trans. Automat. Control} \textbf{50} (2005), 768--780.

\bibitem{Villani} C.~Villani, \emph{Optimal Transport, Old and New}, Grundlehren Math. Wiss. 338, Springer, Berlin, 2009.

\bibitem{vonNeumann} J.~von Neumann, \emph{Mathematische Grundlagen der Quantenmechanik}, Springer, Berlin, 1932.

\bibitem{WanXiong} H.~Wan and J.~Xiong, Hamilton--Jacobi--Bellman equations in the Wasserstein space for the optimal control of the Kushner--Stratonovich equation, arXiv:2503.02654, 2025.

\bibitem{Watanabe68} S.~Watanabe, A limit theorem of branching processes and continuous state branching processes, \emph{J. Math. Kyoto Univ.} \textbf{8} (1968), 141--167.

\bibitem{WisemanMilburn93} H.~M. Wiseman and G.~J. Milburn, Quantum theory of optical feedback via homodyne detection, \emph{Phys. Rev. Lett.} \textbf{70} (1993), 548--551.

\bibitem{WisemanMilburnBook} H.~M. Wiseman and G.~J. Milburn, \emph{Quantum Measurement and Control}, Cambridge Univ. Press, Cambridge, 2010.

\bibitem{Wonham65} W.~M. Wonham, Some applications of stochastic differential equations to optimal nonlinear filtering, \emph{SIAM J. Control} \textbf{2} (1965), 347--369.

\bibitem{Wonham68} W.~M. Wonham, On the separation theorem of stochastic control, \emph{SIAM J. Control} \textbf{6} (1968), 312--326.

\bibitem{YangMehtaMeyn} T.~Yang, P.~G. Mehta and S.~P. Meyn, Feedback particle filter, \emph{IEEE Trans. Automat. Control} \textbf{58} (2013), 2465--2480.

\bibitem{Yong} J.~Yong, Linear-quadratic optimal control problems for mean-field stochastic differential equations, \emph{SIAM J. Control Optim.} \textbf{51} (2013), 2809--2838.

\bibitem{Zakai} M.~Zakai, On the optimal filtering of diffusion processes, \emph{Z. Wahrsch. Verw. Gebiete} \textbf{11} (1969), 230--243.

\bibitem{ZhangTaghvaeiMehta} C.~Zhang, A.~Taghvaei and P.~G. Mehta, Feedback particle filter on matrix Lie groups, in \emph{Proc. American Control Conference}, 2016, 2723--2728.

\end{thebibliography}
\end{document}